\documentclass[reqno,a4paper,11pt]{amsart}
\usepackage{amsmath,amsthm,amssymb,mathrsfs}
\usepackage[
left = 2cm,
right = 2cm,
top = 2.2 cm,
bottom = 2.2 cm
]{geometry}
\usepackage{graphicx,xcolor,tikz,mathtools}
\usepackage{bm,stmaryrd}
\usepackage{enumitem}
\usepackage[toc,page]{appendix}
\usepackage[
pdfencoding=auto,
colorlinks = true,
citecolor = blue,
linkcolor = blue,
anchorcolor = blue,
urlcolor = blue, 
filecolor=blue,
pdfkeywords={}
]{hyperref}
\usepackage{esint} 

\usepackage{cite}

\usepackage[]{empheq} 

\usepackage{amsthm}
\newtheorem*{theorem*}{Theorem} 
\def\epsi{\varepsilon}

\theoremstyle{plain}
\newtheorem{theorem}{Theorem}[section]

\newtheorem{definition}[theorem]{Definition}
\newtheorem{lemma}[theorem]{Lemma}
\newtheorem{proposition}[theorem]{Proposition}
\newtheorem{remark}[theorem]{Remark}
\theoremstyle{definition}

\numberwithin{equation}{section}

\newcommand{\bb}[1]{\mathbb{#1}}
\newcommand{\bbr}{\bb{R}}

\newcommand{\bbn}{\bb{N}}

\newcommand{\ba}{\mathbf{a}}

\newcommand{\bu}{\mathbf{u}}
\newcommand{\bv}{\mathbf{v}}
\newcommand{\bw}{\mathbf{w}}
\newcommand{\bn}{\mathbf{n}}
\newcommand{\bc}{\mathbf{c}}

\newcommand{\bH}{\mathbf{H}}
\newcommand{\bI}{\mathbf{I}}

\newcommand{\bP}{\mathbf{P}}

\newcommand{\bV}{\mathbf{V}}
\newcommand{\bM}{\mathbf{M}}
\newcommand{\bW}{\mathbf{W}}

\newcommand{\bL}{\mathbf{L}}

\def\ptt{\partial_{tt}}

\newcommand{\cF}{\mathcal{F}}
\newcommand{\cT}{\mathcal{T}}

\newcommand{\cI}{\mathcal{I}}

\newcommand{\cK}{\mathcal{K}}

\newcommand{\cM}{\mathcal{M}}
\newcommand{\cX}{\mathcal{X}}
\newcommand{\cY}{\mathcal{Y}}

\newcommand{\sF}{\mathscr{F}}

\newcommand{\sA}{\mathscr{A}}

\newcommand{\sX}{\mathscr{X}}
\newcommand{\sY}{\mathscr{Y}}

\newcommand{\vr}{\varrho}

\renewcommand{\d}{\mathrm{d}}
\newcommand{\sd}{\,\d}

\newcommand{\dt}{\,\d t}

\newcommand{\ddt}{\frac{\d}{\d t}}

\newcommand{\ptial}[1]{ \partial_{#1} }
\newcommand{\pt}{\ptial{t}}
\newcommand{\onehalf}{\frac{1}{2}}

\newcommand{\tr}{\mathrm{tr}}

\newcommand{\abs}[1]{\left\vert #1 \right\vert}
\newcommand{\absm}[1]{\vert #1 \vert}
\newcommand{\norm}[1]{\left\Vert #1 \right \Vert}
\newcommand{\normm}[1]{\Vert #1 \Vert}
\newcommand{\normmm}[1]{\left\vert #1 \right\vert}

\newcommand{\inner}[2]{\left\langle #1 , #2 \right\rangle}

\newcommand{\eps}{\varepsilon}
\newcommand{\R}{\mathbb{R}}

\newcommand{\LSigma}{L_\Sigma}

\def\Div{\mathrm{div}\,}

\def\ovh{{\bar{h}}}
\def\ptns{\pt\nabla_\Sigma}
\def\ns{\nabla_\Sigma}
\def\ovv{\overline{\bV}}
\def\nh{\nabla_{\ovh}}
\def\Sig{(\Sigma)}

\def\wtilde{\widetilde}
\allowdisplaybreaks[4]

\begin{document}
	
	\title[fluidic elastic membranes]{Local well-posedness of a model for \\ 
		fluidic elastic membranes}

	\author[H. Abels, Y. Liu, and A. Poiatti]{
		\small
		Helmut Abels, 
		Yadong Liu, and 
		Andrea Poiatti
	}
	
	\address{
		Fakult\"at f\"ur Mathematik,
		Universit\"at Regensburg,
		93053 Regensburg, Germany
	}
	\email{helmut.abels@ur.de}
	
	\address{
		School of Mathematical Sciences, 
		and Ministry of Education Key Laboratory of NSLSCS, 
		and Key Laboratory of Jiangsu Provincial Universities of FDMTA, 
		Nanjing Normal University, 
		Nanjing 210023, 
		P. R. China
	}
	\email{ydliu@njnu.edu.cn}

	\address{
		Dipartimento di Scienze Matematiche, Fisiche e Informatiche, Università degli Studi di Parma, 43124 Parma, Italy
	}
	\email{andrea.poiatti@unipr.it}

	\date{\today}
	

	\begin{abstract}
		We investigate a system describing inextensible elastic membranes exhibiting lateral fluidity. It consists of a surface incompressible Navier--Stokes system on a free evolving hypersurface with elastic bending forces, which is governed through the Canham--Helfrich free energy for the curvature of the hypersurface. We prove well-posedness of the system locally in time in a strong sense, i.e., in suitable $L^2$-Sobolev spaces of sufficiently high order. To this end, the hyperbolic-parabolic system is linearized at sufficiently regular solutions after a suitable parametrization of the evolving surfaces. Using solvability and regularity results for the linearization, the nonlinear system is solved with the aid of a contraction mapping argument in a suitable closed bounded set in higher-order Sobolev spaces, equipped with a metric using lower-order norms. Moreover, suitable Lipschitz estimates for the nonlinear terms are obtained.    
	\end{abstract}
	
	\maketitle
	

	\section{Introduction and main result}
	\label{sec:introduction}
	
	Fluidic elastic membranes are fundamental models for a variety of biological and engineering systems in which a viscous fluid flows flows on an elastic, deformable surface. In this work, we study a surface Navier-Stokes system posed on an elastic surface whose geometry evolves in time according to the fluid motion and elastic restoring forces. Neglecting interactions with the surrounding bulk medium, the model captures the intrinsic interplay between surface hydrodynamics and membrane elasticity. 
	More precisely, we consider the following surface Navier-Stokes system 
	\begin{subequations}
		\begin{align}
			\label{eq:SNS}
			\rho \dot{\bu}  - 
			2 \mu \Div_\Gamma(\bP_{\Gamma} \mathcal{E}_S\bu \bP_\Gamma) + \nabla_\Gamma \pi - \pi \kappa \bn_\Gamma
			&= \mathbf{b}, \\
			\Div_\Gamma \bu &= 0, \\
			V_\Gamma &= \bu \cdot \bn_\Gamma
		\end{align}
	\end{subequations}
	on an inextendible evolving surface $\Gamma= (\Gamma_t)_{t\in [0,T_0]}\subseteq \R^{d+1}$, $d=1,2$, with normal $\bn_\Gamma$,  normal velocity $V_\Gamma$, Gaussian curvature $K$ if $d=2$, $K=0$ if $d=1$, and mean curvature $\kappa$, where we use the sign convention such that $\kappa= \Div \bn_\Gamma$.  
	Here $\bu\colon \Gamma \to \R^{d+1}$ is the velocity of an incompressible fluid on $\Gamma$, $\rho>0$ is its constant density, $\mu>0$ its viscosity, and
	\begin{equation*}
		\mathbf{b} = C_\kappa(\Delta_\Gamma \kappa
		+ \kappa(\kappa^2/2 - 2K)
		+ \kappa_0(2K - \kappa \kappa_0/2)) \bn_\Gamma
	\end{equation*}
	is  the first variation of the \textit{Canham--Helfrich} energy
	\begin{equation}
		\label{eq:Canham-Helfrich}
		E_{CH} = \tfrac{C_\kappa}{2} \int_\Gamma (\kappa - \kappa_0)^2 \sd\sigma 
		+ C_K \int_\Gamma K \sd\sigma
		,
	\end{equation}
	where $C_\kappa, C_K > 0$ are the bending stiffness constants and $\kappa_0$ represents the spontaneous (mean) curvature, a quantitative measure of effective lipid shape. In practice, $\kappa_0$ can be time-dependent, accounting for the different materials on the membrane. For simplicity we assume that $\rho\equiv 1$, $C_\kappa = 1$, but the results hold true for general positive constants $\rho, C_\kappa$.

	Moreover, $\dot{\bw}= \partial_t \bw + (\bu\cdot \nabla)\bw$ is the material time derivative (with respect to $\bu$), the matrix $\mathcal{E}_S$ is the symmetric part of the tangential gradient $\nabla_\Gamma$, $\Div_\Gamma$ is the surface divergence, $\bP_\Gamma$ is the projection onto the tangent space $T\Gamma$ in each point of $\Gamma$. 
	A derivation of the system in curvilinear coordinates was done by 
	Hu, Zhang, and E~\cite{HuZhangE}. It can be viewed as a simplified variant of the models studied by Arroyo and DeSimone~\cite{ArroyoDeSimone} and Barrett, Garcke and N\"urnberg~\cite{BGNNumMath}. We refer to Reuther, Nitschke, and Voigt~\cite{RNV2020} and Garcke and N\"urnberg~\cite{garcke2025parametric} for further reference to the modeling background and numerical results. In Brandner, Reusken, and Schwering~\cite{BrandnerReuskenSchwering} an overview on
	five different derivations of surface Navier-Stokes equations can be found. Derivations and numerical simulations of similar systems with a fluid bulk interaction are presented in Bachini et al.~\cite{BachiniKV,BachiniKNVoigt}.  	
	In the following we use the splitting $ \bu = \bv + w \bn_\Gamma $, with $ \bv \in T \Gamma $ and a scalar $ w $. With this we split the equation into its part in tangential direction and normal direction, cf.\ Jankuhn, Olshanskii, and Reusken \cite{JOR18} with $\rho = C_\kappa$, and obtain
	\begin{subequations}
		\label{eq:NS}
		\begin{empheq}{alignat=2}
			\bP_\Gamma \dot{\bv}
			- \mu \Delta_\Gamma \bv         + \nabla_\Gamma \pi 
			&= \mu \left( K\bv+\nabla_\Gamma (w \kappa)- 2 (\kappa \bP_\Gamma - \mathbf{H}) \nabla_\Gamma w
			\right) 
			- w \dot{\bn}_\Gamma , \\
			\dot{w} - \Delta_\Gamma \kappa	- \pi \kappa &= - 2 \mu (\tr(\mathbf{H} \nabla_\Gamma \bv) + w \tr(\mathbf{H}^2))
			+  \dot{\bn}_\Gamma \cdot \bv 
			+ \tfrac{\kappa^3}2 + 2(\kappa_0-\kappa)K
			- \kappa \tfrac{\kappa_0^2}2 \\
			\Div_\Gamma \bv + w \kappa &= 0, \\
			\label{eq:VGamma}
			V_\Gamma &= \bu \cdot \bn_\Gamma = w,
		\end{empheq}
	\end{subequations}
	where $\mathbf{H} = \nabla \bn_\Gamma$ and we used the relations
	\begin{align*}
		2\bP_\Gamma \Div_\Gamma(\bP_\Gamma\mathcal E_S(\bu)\bP_\Gamma)&=\Delta_\Gamma \bv
		+ (\tr (\mathbf{H}) \mathbf H -\mathbf H^2) \bv- \nabla_\Gamma (\Div_\Gamma \bv) - 2(\kappa \bP_\Gamma - \mathbf{H}) \nabla_\Gamma w\\
		\bn_\Gamma\cdot \Div(\bP_\Gamma\mathcal E_S(\bu)\bP_\Gamma) &= - \tr(\mathbf{H} \nabla_\Gamma \bv)- w \tr (\mathbf{H}^2),
	\end{align*}
	cf.\ \cite[equations (3.14), (2.13)]{JOR18}. Here $\Delta_\Gamma$ is Laplace-Beltrami operator, if applied to scalar functions, and the Bochner-Laplacian defined by $P_\Gamma \Div_\Gamma (P_\Gamma\nabla_\Gamma \bv)$ if applied to vector-valued functions $\bv$, where $(\nabla_\Gamma \bv)_{ij}=(\nabla_\Gamma \bv_i)_j$. We refer to \cite{JOR18} for more details.
	It is the goal of this contribution to address the well-posedness of \eqref{eq:NS} locally in time.
		
	To obtain a suitable PDE system, we use that if one calculates the evolution of the mean curvature via \eqref{eq:VGamma} with $\kappa = \Div_\Gamma \bn_\Gamma$, it follows
	\begin{align}
		\pt^\bullet \kappa
		=  - \Delta_\Gamma w - w \tr(\bH^2) + \bv \cdot \nabla_\Gamma \kappa,\label{actual}
	\end{align} 
	cf.\ e.g., \cite[Lemma 3.5.1]{BDGP2023} (with opposite sign of curvature) or \cite[Appendix A]{Olshanskii}. 
	Moreover, we note that (see \cite[Lemma~2.2]{JOR18})
	$$
	\dot{\mathbf{n}}=\mathbf H\bv-\nabla_\Gamma w.
	$$
	Then we rewrite the full system on $\Gamma_t$, $t \in [0,T]$, including the evolution of the mean curvature as
	\begin{subequations}
		\label{eq:full}
		\begin{empheq}{alignat=2}
				\pt^\bullet \bv 
			- \mu 
			\Delta_\Gamma \bv + \nabla_\Gamma \pi 
			&=  \mu K \bv
			+ \nabla_\Gamma (w \kappa)
			- 2 (\kappa \bP - \mathbf{H}) \nabla_\Gamma w
			\label{eq:full-v}
				- w \bH\bv + w\nabla_\Gamma w, \\
			\label{eq:full-div}
			\Div_\Gamma \bv+ w \kappa &=0, \\
			\pt^\bullet w + \bv\cdot \nabla_\Gamma w - \Delta_\Gamma \kappa 	- \pi \kappa &= - 2 \mu (\tr(\mathbf{H} \nabla_\Gamma \bv) + w \tr(\mathbf{H}^2))
			+ \bv\cdot\bH\bv
			\label{eq:full-w}
				- \kappa \tfrac{\kappa_0^2}2,\\
			\label{eq:full-k}
			\pt^\bullet \kappa - \bv \cdot \nabla_\Gamma \kappa + \Delta_\Gamma w
			&=   - w \tr(\bH^2).
		\end{empheq}
	\end{subequations}
	The main result of this contribution is on existence of strong solutions to \eqref{eq:full} (after a suitable parametrization) locally in time for sufficiently regular intial data, cf.\ Theorem~\ref{thm:main} for the details. 
	So far there are only a couple of results on existence of solutions for similar models. First, for the planar curve obtained by cylindrical reduction, Hu, Song and Zhang established local existence and uniqueness for the resulting wave and elliptic equations \cite{HSZ2010}. Then, Wang, Zhang, and Zhang~\cite{WZZ2012} 
    showed the local-in-time existence of strong solutions to problem \eqref{eq:full-v}-\eqref{eq:full-k} with $d=2$ for initial surfaces that are diffeomorphic to a torus, by reformulating the model into a new
	system in the isothermal coordinates. In \cite[Section~5.5]{WZZ2012}, some comments on how this could be extended to general initial surfaces are generally given without details. In contrast, the method presented in our contribution works, in dimensions $d=1,2$, directly for general initial surfaces sufficiently close to a smooth reference surface and uses a more natural parametrization. Moreover, we note that in their work the initial parametrization of the surface is assumed to be at least in $H^7$, while we assume it to be in $H^5$. The initial velocity $\bv_0$ is assumed to be in $H^5$, while we will require it to just belong to $H^3$ in the following. We also note that here we restrict our attention to the physically relevant cases $d=1,2$, but our arguments can be extended, without apparent obstructions, to general dimensions $d>2$, by modifying the functional spaces and some geometric definitions accordingly.

    To be more precise, our result informally reads as follows, where for definitions and notations we refer to the next Section \ref{sec:prelim} (cf. Theorem \ref{thm:main}).
    	\begin{theorem*}[Local well-posedness of strong solutions for $d=1,2$]
			\label{thm:mainintro}
            Let $\Sigma$ be a fixed smooth compact connected oriented  reference hypersurface without boundary. We parametrize the evolving hypersurfaces $\Gamma=\{\Gamma_t\}_{t\geq 0}$ as
            \begin{equation}
		\Gamma_t = \left\{\Psi_h(x,t):=x + h(x,t) \bn_\Sigma(x) \in \bbr^{d+1}: x \in \Sigma
		\right\},\label{Gammat_intro}
	\end{equation}
    so that $\Gamma_0$ is the initial hypersurface corresponding to the initial normal displacement $h_0\in H^5(\Sigma)$. Let also $\kappa_0=\kappa_0(h_0)\in H^3(\Sigma)$ be the corresponding mean curvature of $\Gamma_0$, and let $\bv_0\circ \Psi_h(\cdot,0)\in \mathbf H^3(\Sigma)$ and $w_0\circ \Psi_h(\cdot,0)\in H^3(\Sigma)$ be the (tangential and normal to $\Gamma_0$, respectively) initial pullback velocities, assuming that these initial data satisfy suitable compatibility conditions (cf. Definition \ref{compatibility}).\\ Then there exist $\varepsilon>0$ and $T > 0$, sufficiently small, such that, if $\norm{h_0}_{H^4(\Sigma)} \leq \varepsilon$, then problem \eqref{eq:full-v}-\eqref{eq:full-k} admits a unique (local) solution $(\bv\circ \Psi_h, \pi\circ \Psi_h, w\circ \Psi_h,\kappa\circ \Psi_h,h)$ in suitable functional spaces (cf. Section \ref{sec:transformed}).
		\end{theorem*}
    
	So far analytically the surface Navier-Stokes equations were mainly studied either on time independent surfaces or evolving surfaces with a prescribed evolution. For time independent surfaces, the
	surface stationary Stokes equation has been studied in \cite{JOR18}, whereas the surface evolutionary Navier–Stokes equations have been studied in Pr\"uss, Simonett, and Wilke~\cite{PSW} and found to be locally well-posed in time. Moreover, solutions on two dimensional surfaces, departing from a sufficiently regular divergence-free initial datum, have been shown to exist also globally by Simonett and Wilke~\cite{PSW2}. Then Poiatti and Stefanelli~\cite{PoiattiStefanelli} analyze the long-time behavior of solutions to the surface Navier-Stokes equations with inhomogeneous forcing term, namely proving as main result the existence and properties of the $\sigma$-global attractor, in the case of bounded trajectories, and of the so-called unbounded attractor, for unbounded trajectories.
	For prescribed evolving surfaces, the surface Navier-Stokes equations were studied by Olshanskii, Reusken, and Zhiliakov~\cite{ORZ2022}. For surface Cahn-Hilliard-Navier-Stokes models existence of weak solutions were shown by Elliott and Sales~\cite{ES} and strong well-posedness by Abels, Garcke, and Poiatti~\cite{AGG1,AGG2} in the case of a sufficiently smooth known surface evolution.  
	
	The structure of the manuscript is as follows: first, in Section~\ref{sec:prelim}, we summarize some notation and preliminaries, transform the system \eqref{eq:NS} into an equivalent system on a reference manifold with the aid of a suitable parametrization, and rigorously state our main result on local-in-time existence of strong solutions. This result is shown with the aid of the contraction mapping principle. Since the transformed system is a quasilinear parabolic-hyperbolic system, it is important (for the hyperbolic part) to work with different norms in the spirit of the principle ``boundedness in high norms -- contraction in low norms''. Here we use an approach similar to the one by Dafermos and Hrusa~\cite{DH1985} using a fixed-point argument in a suitable closed set in a higher-order Sobolev space equipped with a metric involving lower order norms. Using suitable auxiliary results on boundedness and contraction of the fixed point map, the  main result is shown in Section \ref{sec:construction-proof}. In order to show the auxiliary results, it is important to ascertain the solvability of the linearized system in $L^2$-Sobolev spaces, which is done in Section~\ref{sec:linear}. Finally, in Section~\ref{sec:contraction} the nonlinear terms are estimated and the auxiliary results are proven.
	
        \section{Preliminaries and Main Result}\label{sec:prelim}

	\subsection{Notation and conventions}
	\label{sec:notation}
	
	Throughout the paper, $\Sigma$ denotes a fixed smooth compact connected oriented hypersurface without boundary introduced in the next subsection, and all functions are defined on $\Sigma$, or on $\Sigma \times (0,T)$ whenever a time variable occurs. Since the underlying manifold is always the same, we do not repeat it in the subscripts of the norms, and we write the norms involving the time variable in their vector-valued form. More precisely, we adopt the following conventions.
	
	\smallskip
	
	\noindent
	\emph{Spatial norms.} If a norm involves no time variable, it is a purely spatial norm and we omit $\Sigma$, writing for instance
	\begin{equation*}
		\norm{\cdot}_{L^q},\qquad \norm{\cdot}_{H^s},\qquad \norm{\cdot}_{W^{m,p}},\qquad \norm{\cdot}_{C^k}
	\end{equation*}
	in place of $\norm{\cdot}_{L^q(\Sigma)}$, $\norm{\cdot}_{H^s(\Sigma)}$, $\norm{\cdot}_{W^{m,p}(\Sigma)}$, and $\norm{\cdot}_{C^k(\Sigma)}$, respectively. The same convention is used for the corresponding spaces $\bL^q$, $\bH^s$, $\bW^{m,p}$ of vector-valued functions.
	
	\smallskip
	
	\noindent
	\emph{Time--space norms.} If a norm involves the time variable, we keep the time interval and write the norm in vector-valued form, namely $L^p(0,T;X)$, $H^s(0,T;X)$ or $W^{s,p}(0,T;X)$, where $X$ is one of the Sobolev spaces with $\Sigma$ omitted, e.g.
	\begin{equation*}
		\norm{\cdot}_{L^2(0,T;H^4)},\qquad \norm{\cdot}_{L^\infty(0,T;L^2)},\qquad \norm{\cdot}_{H^1(0,T;H^2)},\qquad \norm{\cdot}_{W^{1,p}(0,T;H^{-1})}.
	\end{equation*}
	If a function depends on the time variable only, we write accordingly $\norm{\cdot}_{L^p(0,T)}$ or $\norm{\cdot}_{C([0,T])}$.
	
	\smallskip
	
	Norms of elements of the solution spaces $\sX_T$, $\sX_{T,\ell}$, $\sY_T$ and $\sY_{T,\ell}$ introduced below are denoted by $\norm{\cdot}_{\sX_T}$, $\norm{\cdot}_{\sX_{T,\ell}}$, $\norm{\cdot}_{\sY_T}$ and $\norm{\cdot}_{\sY_{T,\ell}}$, respectively, and we use the notation $C_w([0,T];X)$ for the space of weakly continuous functions with values in a Banach space $X$ as defined below.
	
	\subsection{General parametric setting} 
	\label{sec:parametrization}
	Suppose that $ \Sigma $ is a fixed smooth compact connected oriented hypersurface without boundary embedded in $ \bbr^{d+1} $, $d=1,2$. 
	The vector $ \bn_\Sigma : \Sigma \to \bbr^{d+1} $ denotes a corresponding unit normal vector of $ \Sigma $. In the case $d=1$, we will assume the convention that the Gaussian curvature is zero.
	Let $h: \Sigma \times [0,\infty) \to \bbr$ be a scalar function sufficiently smooth. Then following e.g. \cite[Section 4]{BDGP2023}, \cite[Section 5]{LSS2020}, \cite[Section 2.2]{PS2016}, one may define a flow map $\Psi_t(x) \coloneqq \Psi(x,t) = x + h(x,t) \bn_\Sigma(x)$ for $x \in \Sigma$ and $t > 0$. We then parametrize the evolving hypersurface $\Gamma = \Gamma_t$ such that $ \Gamma_t = \Psi_t(\Sigma) $ with $ \Gamma_0 = \Psi_0(\Sigma) $, namely,
	\begin{equation}
		\Gamma_t = \left\{x + h(x,t) \bn_\Sigma(x) \in \bbr^{d+1}: x \in \Sigma
		\right\}.\label{Gammat}
	\end{equation}
	To obtain a well-defined sufficiently smooth parametrization, we assume that
        \begin{align}\label{h0}
          \norm{h(t)}_{C^1}\leq 2\varepsilon_0
        \end{align} 
	for some $\varepsilon_0>0$ small enough.
	Then one can compute the associated geometric quantities of $\Gamma$ in terms of $h$. Namely, we define
	\begin{equation*}
		\bn_h \coloneqq \bn_\Gamma \circ \Psi_h = \beta(h)(\bn_\Sigma - \ba(h)),
	\end{equation*}
	where $\ba(h) = M_0(h) \nabla_\Sigma h$, $M_0(h) = (\bI - h\bH_\Sigma)^{-1}$, and $\beta(h) = \tfrac{1}{\sqrt{1 + \absm{\ba(h)}^2}}$. Here $\bH_\Sigma=\nabla_\Sigma \bn_\Sigma$ denotes the fixed \textit{Weingartern map} of $\Sigma$. The normal velocity $ V_\Gamma = \bu \cdot \bn_\Gamma $ is written as
	\begin{equation}
		\label{eq:dt-h}
		\beta(h) \pt h = w \circ \Psi_h.
	\end{equation}
	
	It is of importance to have a representation for the surface gradient on $\Gamma$ in terms of $\Sigma$. For this purpose we define the tangential projection of $\Gamma$, denoted by $\bP_h$, as
	\begin{align*}
		\bP_h \coloneqq \bI - \bn_h\otimes \bn_h
		&= \bI - \beta^2(h) M_0^T(h) M_0(h) \nabla_\Sigma h \otimes \nabla_\Sigma h\\
		&\quad + \beta^2(h) M_0(h) \nabla_\Sigma h \otimes \bn_\Sigma
		+ \beta^2(h) M_0(h) \bn_\Sigma \otimes \nabla_\Sigma h
		- \beta^2(h) \bn_\Sigma \otimes \bn_\Sigma.
	\end{align*}
	Then for a differentiable scalar function $f\colon \Gamma \to \bbr$, the surface gradient can be formulated as 
	\begin{equation*}
		\nabla_\Gamma f
		= \bP_h \nabla \widetilde{f}
		= \bP_h M_0(h) \nabla_\Sigma {f}_*
	\end{equation*}
	with $\widetilde{f}$ an extension of $f$ to a tubular neighborhood $\Gamma(\delta)$ of $\Gamma$, and ${f}_* \coloneqq f \circ \Psi_h$. For a differentiable vector field $\mathbf f\colon \Gamma \to \R^{d+1}$, we define the surface gradient as 
	$$
	\nabla_\Gamma \mathbf f:=\begin{bmatrix}
		\nabla_\Gamma^\top f_1\\\vdots\\ \nabla_\Gamma^\top f_d
	\end{bmatrix},
	$$	
	whereas the covariant derivative of $\mathbf f$ is given by $\bP_h\nabla_\Gamma\mathbf f$.
	Now we give the representation of the \textit{Weingartern map} and the \textit{mean curvature}, respectively, as
	\begin{equation*}
		(\nabla_\Gamma \bn_\Gamma) \circ \Psi_h
		= \bP_h  \nabla_\Sigma \big(\beta(h)(\bn_\Sigma - \ba(h))\big) M_0(h)\bP_h
	\end{equation*}
	and
	\begin{align}
		\label{eq:kappa}
		\kappa \circ \Psi_h
		& = (\tr \nabla_\Gamma \bn_\Gamma) \circ \Psi_h
		= \bP_h M_0(h) : \nabla_\Sigma \big(\beta(h)(\bn_\Sigma - \ba(h))\big) 
		\\\nonumber
		& = - \beta(h) M_0(h) \bP_h M_0(h) : \nabla_\Sigma^2 h
		- \bP_h M_0(h) \nabla_\Sigma \big( \beta(h) M_0(h) \big) \cdot \nabla_\Sigma h 
		+ \bP_h M_0(h) : \nabla_\Sigma \big( \beta(h) \bn_\Sigma\big).
	\end{align}
	
	\begin{remark}
		In \cite{WZZ2012}, the tangential motion of material points on the surface (with tangential velocity of the surface differing from fluid velocity) was considered, whereas in our case only the geometric evolution ($ V_\Gamma = w $) is considered. The authors of \cite{WZZ2012} mention that the tangential velocity only serves as the reparameterization of the surface, by which they solved the tangential surface velocity by elliptic problems corresponding to the normal velocity.
	\end{remark}

	\subsection{Divergence form of Laplace--Beltrami operator}
	Exploiting the analysis of the previous section, we aim at rewriting the highest-order operators (Laplace--Beltrami) in divergence form.
	In particular, we pass to local coordinates. Letting $\varphi:\Theta\subset \mathbb R^{d}\to U\subset \Sigma$ be a local parametrization of the manifold $\Sigma$, we consider the local parametrization of $\Gamma$ as to be $\Psi_h\circ\varphi:\Theta\to \Psi_h(U)\subset \Gamma$. Thus we define tangent vectors as
	$$
	\tau_i^\Gamma:=\partial_i(\Psi_h \circ \varphi)\qquad \text{for } i=1,\ldots, d,
	$$
	where as usual we have that this means locally: $\partial_i\Psi_h(\cdot):=\tfrac{\partial\Psi_h(\varphi(\cdot))}{\partial\theta_i}$ on $\Theta$. From \cite[Section 2.2.2]{PS2016}, we then have
	$$
	\sqrt{g^\Gamma}=\sqrt{g^\Sigma}\alpha(h)\mu(h),
	$$
	where $\alpha(h):=\det(I-h\mathbf L_\Sigma)$ and $\mu(h):=(1+((I - h\mathbf L_\Sigma)
	^{-1}\nabla_\Sigma h,(I -h\mathbf L_\Sigma)^{-1}\nabla_\Gamma h))^{1/2}=\tfrac 1 {\beta(h)}$.
	Furthermore, in the notation of the section above,
	$$
	g^{\Gamma,ij}=[M_0(h)(I-\beta^2(h)\ba(h)\otimes \ba(h))M_0(h)]^{ij},
	$$
	and, clearly, setting $f_*:=f\circ \Psi_h$ for a scalar function $f : \Gamma \times (0,T) \to \bbr$, recalling the local parametrization we chose on $\Sigma$, it holds
	$ 
	\partial_i f=\partial_if_*.
	$
	Moreover, we have
	$$
	\tau^{\Gamma,j}=\bP_h M_0(h)\tau^{\Sigma,j}\quad \text{for all } j=1,\ldots,d.
	$$
	Now we exploit the following local definition
	\begin{align*}
		(\Delta_\Gamma f) \circ \Psi_h
		& \coloneqq \tfrac{1}{\sqrt{g}^\Gamma}\partial_i(\sqrt{g^\Gamma}g^{\Gamma,ij}\partial_j f) \\
		& =\tfrac{1}{\sqrt{g^\Sigma}\alpha(h)\mu(h)}\partial_i(\sqrt{g^\Sigma}\alpha(h)\mu(h)[M_0(h)(1-\beta^2(h)\ba(h)\otimes \ba(h))M_0(h)]^{ij}\partial_j f_*).
	\end{align*}
	Another local definition, equivalent to the one above is given, in intrinsic form, by
	\begin{equation*}
		(\Delta_\Gamma {f}) \circ \Psi_h
		= \bP_h M_0(h) : \nabla_\Sigma (\bP_h M_0(h) \nabla_\Sigma {f}_*).
	\end{equation*}
	Moreover, 
	\begin{align}
		\nonumber-\int_\Gamma \Delta_\Gamma f^A\ f^B \sd\sigma 
		&= \nonumber-\int_\Sigma (\Delta_\Gamma f^A\ f^B) \circ \Psi_h \alpha(h) \mu(h) \sd\sigma 
		\\\label{M_0}
		&=
		\int_\Sigma \bP_h M_0(h) \nabla_\Sigma f_*^A \cdot \bP_h M_0(h) \nabla_\Sigma f_*^B \alpha(h) \mu(h) \sd\sigma 
	\end{align}
	for sufficently smooth $ f^A,f^B : \Gamma \times (0,T) \to \bbr $. 
	Indeed, working locally with a parametrization $\varphi \colon \Theta\subseteq \R^d\to U\subseteq \Sigma$ as before, we have 
	\begin{align}
		\nonumber-\int_{U\cap \Gamma}\Delta_\Gamma f^A \ f^B \sd \sigma\nonumber
		&=\int_\Theta \sqrt{g^\Sigma}\alpha(h)\mu(h)\bP_h M_0(h)\nabla_\Sigma f^A_*\cdot \bP_h M_0(h)\nabla_\Sigma f_*^B \sd x\nonumber
		\\&
		=\int_{U\cap \Gamma} \bP_h M_0(h)\nabla_\Sigma f^A_*(\Psi_h^{-1}(\cdot))\cdot \bP_h M_0(h)\nabla_\Sigma f_*^B (\Psi_h^{-1}(\cdot))\sd \sigma 
	\end{align}
	and thus pulling back the last integral into $ \Sigma $ implies \eqref{M_0}.
	We can now define a self-adjoint operator on $\Sigma$, simply by setting, for $f$ sufficently regular defined on $\Sigma$,
	\begin{equation}
		\label{eq:Delta_h}
		\Delta_h f:=\tfrac{\alpha(h)}{\beta(h)}\Delta_\Gamma (f\circ \Psi_h^{-1})\circ \Psi_h=\tfrac{\alpha(h)}{\beta(h)}\bP_h M_0(h) : \nabla_\Sigma (\bP_h M_0(h) \nabla_\Sigma {f}),
	\end{equation}
	where clearly in the last identity by $\bP_h$ we mean $\bP_h\circ \Psi_h$, which is defined in the previous section.
	Indeed, for what was observed above, we have
	\begin{align*}
		\int_\Sigma \Delta_h f g\sd\sigma=\int_\Sigma f \Delta_h g\sd\sigma
	\end{align*}
	for sufficiently smooth $ f,g \colon \Sigma \times (0,T) \to \bbr $. 
	Now, from \eqref{M_0}, the weak formulation of the operator reads
	$$
	-\langle\Delta_h f,g\rangle_{H^1(\Sigma)', H^1(\Sigma)}=\int_\Sigma \tfrac{\alpha(h)}{\beta(h)}\bP_h M_0(h)\nabla_\Sigma f\cdot \bP_h M_0(h)\nabla_\Sigma g \sd\sigma
	$$
	for $ f,g \in H^1(\Sigma) $.
	
	For further use we also introduce the operators $\nabla_h:=\mathbf M(h)\nabla_\Sigma$ and $\text{div}_h:=\tr\nabla _h$, with $\mathbf M(h):=\bP_h M_0(h)$, so that the definition above can be rewritten as 
	\begin{align}
		-\langle\Delta_h f,g\rangle_{H^1(\Sigma)', H^1(\Sigma)}=\int_\Sigma \gamma(h)\nabla_h f\cdot \nabla_h g \sd\sigma,\quad \gamma(h):=\tfrac{\alpha(h)}{\beta(h)}.
		\label{self}
	\end{align}
	Also, we have the following integration by parts formula:
	\begin{align}
		&\int_\Sigma \gamma(h)f\cdot \nabla_h g \sd\sigma=-\int_\Sigma \gamma(h)g\Div_h{f}\sd\sigma+\int_\Sigma \gamma(h)\beta(h)\cK gf\cdot(\bn_\Sigma-\ba(h))\sd\sigma.
		\label{byparts}
	\end{align}
		
	\subsection{Transformed system}
	\label{sec:transformed}
	With the parametrization of $\Gamma_t$ by $\Sigma$ as in \eqref{sec:parametrization}, we define transformed quantities as
	\begin{equation*}
		\bV \coloneqq \bv \circ \Psi_h, \quad
		W \coloneqq w \circ \Psi_h, \quad
		\Pi \coloneqq \pi \circ \Psi_h, \quad
		\cK \coloneqq \kappa \circ \Psi_h.
	\end{equation*}
	Note that we have
	$$
	\pt^\bullet \bu \circ \Psi_h = \pt(\bu \circ \Psi_h) + \bV \cdot (\nabla_h (\bu \circ \Psi_h))
	$$
	for differentiable $ \bu \colon \bigcup_{t\in (0,T)} \Gamma_t \times \{t\} \to \bbr^{d+1} $, as $ \bV_\Gamma = V_\Gamma \bn_\Gamma = w \bn_\Gamma $.
	Then in view of \eqref{eq:full}, \eqref{eq:kappa}, and the operator $ \Delta_h $ as in \eqref{eq:Delta_h}, respectively, we have the evolution system for $ (\bV,\Pi,W,\cK) $ on $ \Sigma \times (0,T) $:
	\begin{subequations}
		\label{eq:transformed}
		\begin{align}
			\nonumber
			\pt \bV  
			- \mu B_h \bV + \nabla_h \Pi=& \mu (K_h \bV + \nabla_h(W \cK))- 2 \mu (\cK \bP_h - \bH_{\Gamma,h}) \nabla_h W \\
			&  
			\label{eq:transformed-v}
			-  \bV \cdot \nabla_h \bV- W\bH_{\Gamma,h}\bV+W\nabla_h W 
			,\\
			\bM(h):\nabla_\Sigma \bV+ W \cK =&0,
			\label{eq:transformed-div}
			\\\nonumber
			\pt W + 2\bV \cdot \nabla_h W
			- \tfrac 1{\gamma(h)} \Delta_h \cK
			- \Pi \cK       =& 
			\big(\cK (\cK^2/2 - 2K_h)
			+ \kappa_0(2K_h - \cK \kappa_0/2) \big) \\
			\label{eq:transformed-W}
			&   
			- 2 \mu \bH_{\Gamma,h} : \Big(
			(\nabla_h \bV)
			+ \bH_{\Gamma,h}^\top W
			\Big) 
			+\bH_{\Gamma,h}\normmm{\bV}^2,\\
			\label{eq:transformed-K}
			\pt \cK 
			+ \tfrac1{\gamma(h)} \Delta_h W
			=& - W \normmm{\bH_{\Gamma,h}}^2, \\
			\label{eq:transformed-h}
			\beta(h) M_0(h) \bM(h) : \nabla_\Sigma^2 h  + \cK 
			=& - \nabla_h \big( \beta(h) M_0(h) \big) \cdot \nabla_\Sigma h 
			+\bM(h)  : \nabla_\Sigma \big( \beta(h) \bn_\Sigma\big).
		\end{align}
	\end{subequations}
	Here we have used the transformed Bochner Laplacian as
		\begin{align}\label{eq:B-h}
			B_h \bV \coloneqq (\Delta_\Gamma \bv) \circ \Psi_h
			= \bP_h\Div_h(\bP_h\nabla_h\mathbf V)
		\end{align}
		for suitable vector fields $\bV = \bv \circ \Psi_h$.
	Moreover, the transformed Weingarten map and the transformed Gaussian curvature are given by
	\begin{align}
		\bH_{\Gamma,h}&:=\bH_{\Gamma}\circ \Psi_h
		= (\nabla_\Gamma \bn_\Gamma) \circ \Psi_h
		=  \nabla_h \big(\beta(h)(\bn_\Sigma - \ba(h))\big) \bP_h, \\
		K_h & :=K\circ \Psi_h = \det\bH_{\Gamma,h}, \label{explicit}
	\end{align}
	respectivly.
	It is noted that for $d = 1$ we simply have $K=0$ and $K_h =0$.
	To guarantee the solvability of the curvature equation, we rewrite it as in \cite[Section 2.2.5]{PS2016}, i.e., 
		\begin{align}
			\cK=-\bc(h,\nabla_\Sigma h):\nabla_\Sigma^2 h+g(h,\nabla_\Sigma h),
			\label{curvature}
		\end{align}
		where 
		\begin{align*}
			\bc^{ij}(h,\nabla_\Sigma h)= \beta(h)\left[M_0^2(h)^{ij}-\beta(h)^2[M_0(h)^2\nabla_\Sigma h]^i[M_0(h)^2\nabla_\Sigma h]^j\right],
		\end{align*}
		and $g$ is a suitable residual function which is smooth with respect to its arguments.
	\subsection{Rearrangement of the system and compatibility conditions}
	
	In order to find the compatibility conditions on the initial data, given $h_0$ sufficiently regular, we compute the initial mean curvature $\cK_0$ as 
	\begin{align}
		\nonumber & \cK_0=-\beta(h_0) M_0(h_0) \bM(h_0) : \nabla_\Sigma^2 h_0
		- \bM(h_0) \nabla_\Sigma \big( \beta(h_0) M_0(h_0) \big) \cdot \nabla_\Sigma h_0 
		\\&\quad \quad\quad +\bM(h_0)  : \nabla_\Sigma \big( \beta(h_0) \bn_\Sigma\big).
		\label{K0}
	\end{align}
	We then linearize the Stokes equation \eqref{eq:transformed-v} and rearrange the whole system with $ \gamma(h) \coloneqq \tfrac{\alpha(h)}{\beta(h)} $.
	\begin{subequations}
		\label{eq:linear}
		\begin{align}
			\label{eq:V}
			\pt \bV - \mu \LSigma \bV + \nabla_\Sigma \Pi
			&= F^1(\bV, \Pi, W, \cK, h), \\
			\label{eq:divV}
			\Div_\Sigma \bV+{\cK_0}{\gamma(h_0)}W &= F^2(\bV, \Pi, W, \cK, h), \\
			\label{eq:W}
			\gamma(h) (\pt W + 2\bV\cdot \nabla_h W)
			- \Delta_h \cK - \gamma(h_0)\Pi \cK_0
			&= F^3(\bV, \Pi, W, \cK, h), \\
			\label{eq:cK}
			\gamma(h) \pt \cK + \Delta_h W
			&= F^4(\bV, \Pi, W, \cK, h), \\
			\label{eq:h}
			\cK+ \bc(h_0,\nabla_\Sigma h_0): \nabla_\Sigma^2 h-D_{h,\nabla_\Sigma h}g(h_0,\nabla_\Sigma h_0)\cdot (h,\nabla_\Sigma h)-\lambda h &=F^5(\bV,\Pi,W,\cK,h),
		\end{align}	 			
	\end{subequations}
	where $L_\Sigma \bV \coloneqq \Div_\Sigma (\nabla_\Sigma \bV)$, and
	\begin{subequations}
		\label{eq:Fi}
		\begin{align}
			\nonumber
			& F^1(\bV, \Pi, W, \cK, h) \coloneqq - \bV \cdot \nabla_h \bV + (\bP_\Sigma - \bM(h)) \nabla_\Sigma \Pi 
			- \mu (L_\Sigma \bV - B_h \bV) \\
			& \phantom{F^1(\bV, \Pi, W, \cK, h) \coloneqq}
			+ \mu (K_h \bV + \nabla_h(W \cK))  
			- 2 \mu (\cK \bP_h - \bH_{\Gamma,h}) \nabla_h W 
			\label{eq:F1}
			- W\bH_{\Gamma,h}\bV+W\nabla_h W, \\
			\label{eq:F2}
			& F^2(\bV, \Pi, W, \cK, h) \coloneqq -(\bM(h) - \bP_\Sigma):\nabla_\Sigma \bV  {+\color{black}W ({\cK_0}{\gamma(h_0)}-\cK)}, \\
			\nonumber
			& F^3(\bV, \Pi, W, \cK, h) \coloneqq \gamma(h) \big(\cK (\cK^2/2 - 2K_h))
			+ \gamma(h) \kappa_0(2K_h - \cK \kappa_0/2) \big) 
			+\Pi \left(\gamma(h) \cK - \gamma(h_0)\cK_0\right) \\
			\label{eq:F3}
			& \phantom{F^3(\bV, \Pi, W, \cK, h) \coloneqq} 
			- 2 \mu \gamma(h) \bH_{\Gamma,h} : \Big(
			(\nabla_h \bV)
			+ \bH_{\Gamma,h}^\top W
			\Big)
			+ \gamma(h) \bH_{\Gamma,h}\bV\cdot\bV,\\
			\label{eq:F4}
			& F^4(\bV, \Pi, W, \cK, h) \coloneqq -\gamma(h) W \bH_{\Gamma,h} : \bH_{\Gamma,h}^\top, \\
			\nonumber
			& F^5(\bV, \Pi, W, \cK, h) \coloneqq  
			(\bc(h_0,\nabla_\Sigma h_0)-\bc(h,\nabla_\Sigma h)): \nabla_\Sigma^2 h+g(h,\nabla_\Sigma h)\\ 
			\label{eq:F5}
			& \phantom{F^5(\bV, \Pi, W, \cK, h) \coloneqq}-D_{h,\nabla_\Sigma h}g(h_0,\nabla_\Sigma h_0)\cdot (h,\nabla_\Sigma h)-\lambda\left(\int_0^t \tfrac W {\beta(h)}\d s
			+h_0\right)
		\end{align}
	\end{subequations}
	with $\lambda>0$ a sufficiently large constant to be chosen later on, depending on the $H^4(\Sigma)$ norm of $h_0$.

	Before stating the main theorem, we denote the regularity space $ \sX_T \coloneqq \prod_{i = 1}^{5} \sX_T^i $ with 
	\begin{align*}
		\sX_T^1 & \coloneqq L^2(0,T; \bH^{4}(\Sigma)) \cap H^1(0,T; \bH^{2}(\Sigma))
		\cap H^2(0,T; \bL^2(\Sigma)),
		\\
		\sX_T^2 & \coloneqq L^2(0,T; {H}^{3}(\Sigma))
		\cap H^1(0,T; {H}^1(\Sigma)),
		\\
		\sX_T^3 & \coloneqq C_w([0,T]; H^{3}(\Sigma)) \cap C^1_w([0,T]; H^{1}(\Sigma))
		\cap H^2(0,T; H^{-1}(\Sigma)),
		\\
		\sX_T^4 & \coloneqq C_w([0,T]; H^{3}(\Sigma)) \cap C^1_w([0,T]; H^{1}(\Sigma))
		\cap {\color{black}W^{2,p}(0,T; H^{-1}(\Sigma)),\quad \text{ for some } p> 2,}
		\\
		\sX_T^5 & \coloneqq C_w([0,T]; H^{5}(\Sigma)) \cap C^1_w([0,T]; H^{3}(\Sigma))
		\cap {\color{black}W^{2,p}(0,T; H^1(\Sigma))},
	\end{align*}
	endowed with the following norms for $\cX=(\bV,\Pi,W,\cK,h)$
	\begin{align*}
		\norm{\cX}_{\sX_T}&=\norm{\bV}_{\sX_T^1}+\norm{\Pi}_{\sX_T^2}+\norm{W}_{\sX_T^3}+\norm{\cK}_{\sX_T^4}+\norm{h}_{\sX_T^5}\\
		\norm{\bV}_{\sX_T^1}&=\norm{\bV}_{L^2(0,T; \bH^{4})}+\norm{\bV}_{H^1(0,T; \bH^{2})}+\norm{\bV}_{H^2(0,T; \bL^2)}+\norm{\bV(0)}_{H^3}+\norm{\pt \bV(0)}_{H^1},
		\\
		\norm{\Pi}_{\sX_T^2}&=\norm{\Pi}_{L^2(0,T;  H^{3})}+\norm{\Pi}_{H^1(0,T;  H^{1})}+\norm{\Pi(0)}_{H^2},\\
		\norm{W}_{\sX_T^3}&=\norm{W}_{C_w([0,T]; H^{3})}+\norm{\pt W}_{C_w([0,T]; H^{1})}+\norm{W}_{H^2(0,T; H^{-1})},\\
		\norm{\cK}_{\sX_T^4}&=\norm{\cK}_{C_w([0,T]; H^{3})}+\norm{\pt \cK}_{C_w([0,T]; H^{1})}+\norm{\cK}_{W^{2,p}(0,T; H^{-1})},\\
		\norm{h}_{\sX_T^5}&=\norm{h}_{C_w([0,T]; H^{5})}+\norm{\pt h}_{C_w([0,T]; H^{3})}+\norm{h}_{W^{2,p}(0,T; H^{1})},
	\end{align*}
	where $\norm{\cdot }_{C_w([0,T];X)}:=\sup_{t\in[0,T]}\norm{\cdot(t)}_{X}$, for a generic Banach space $X$.
	Note that with these norms we can ensure that, having fixed a time horizon $T_0$, all the embeddings in time-continuous spaces have constants independent of $T\leq T_0$, which only depend on $T_0$. We can fix $T_0=1$ and omit this dependence in the sequel, having implicitly assumed $T\leq 1$. 
	
	Furthermore, we introduce the lower-order Banach space $\sX_{T,\ell} = \prod_{i = 1}^5 \sX_{T,\ell}^i$ defined by 
	\begin{align*}
		\sX_{T,\ell}^1 & \coloneqq 
		L^2(0,T;\bH^1(\Sigma)) 
		\cap H^1(0,T;\bH^{-1}(\Sigma)), \quad\sX_{T,\ell}^2  \coloneqq L^2(0,T;L^2(\Sigma)), \\
		\sX_{T,\ell}^3 & \coloneqq C_w([0,T];L^2(\Sigma)) \cap H^1(0,T;H^{-2}(\Sigma)), \quad
		\sX_{T,\ell}^4  \coloneqq C_w([0,T];L^2(\Sigma)) \cap W^{1,p}(0,T;H^{-2}(\Sigma)), \\
		\sX_{T,\ell}^5 & \coloneqq C_w([0,T];H^2(\Sigma)) \cap W^{1,p}(0,T;L^2(\Sigma)), 
	\end{align*}
	with $p>2$ as in  the definition of $\sX_T^4$, endowed with the following norms for $\cX=(\bV,\Pi,W,\cK,h)$ 
	\begin{align*}
		\norm{\cX}_{\ell}&=\norm{\bV}_{\sX_{T,\ell}^1} + \norm{\Pi}_{\sX_{T,\ell}^2} + \norm{W}_{\sX_{T,\ell}^3} + \norm{\cK}_{\sX_{T,\ell}^4} + \norm{h}_{\sX_{T,\ell}^5}\\
		\norm{\bV}_{\sX_{T,\ell}^1}&=
		\norm{\bV}_{L^2(0,T; \bH^1)}+\norm{\bV}_{H^1(0,T; \bH^{-1})}+\norm{\bV(0)}_{\bL^2},
		\quad
		\norm{\Pi}_{\sX_{T,\ell}^2}=\norm{\Pi}_{C_w([0,T];  L^2)},\\
		\norm{W}_{\sX_{T,\ell}^3}&=\norm{W}_{C_w([0,T]; L^2)}+\norm{W}_{H^{1}(0,T; H^{-2})},
		\quad \norm{\cK}_{\sX_{T,\ell}^4}=\norm{\cK}_{C_w([0,T]; L^2)}+\norm{\cK}_{W^{1,p}(0,T; H^{-2})},\\
		\norm{h}_{\sX_{T,\ell}^5}&=\norm{h}_{C_w([0,T]; H^{2})}+\norm{h}_{W^{1,p}(0,T;L^2)}.
	\end{align*}
	Clearly $\sX_T\hookrightarrow \sX_{T,\ell}$.
	We also define the target space $ \widetilde{\sY}_T \coloneqq \prod_{i = 1}^{5} \sY_T^i $ as
	\begin{align*}
		\widetilde{\sY}_T^1 & \coloneqq L^2(0,T;\bH^2(\Sigma))
		\cap H^1(0,T; \bL^2(\Sigma)),
		\\
		\widetilde{\sY}_T^2 & \coloneqq L^2(0,T; H^{3}(\Sigma)) \cap H^1(0,T; {H}^{1}(\Sigma))
		\cap H^2(0,T; {H}^{-1}(\Sigma)),
		\\
		\widetilde{\sY}_T^3 & \coloneqq 
		W^{1,1}(0,T; H^{1}(\Sigma)) \cap H^1(0,T; H^{-1}(\Sigma)),
		\\
		\widetilde{\sY}_T^4 & \coloneqq  W^{1,1}(0,T; H^{1}(\Sigma))\cap W^{1,p}(0,T; H^{-1}(\Sigma)),\quad \text{ for some }p>2, 
		\\
		\widetilde{\sY}_T^5 & \coloneqq C_w([0,T]; H^{3}(\Sigma)) \cap C_w^1([0,T]; H^{1}(\Sigma))
		\cap {\color{black}W^{2,p}(0,T; H^{-1}(\Sigma))},
	\end{align*}
	endowed with the norms for $\mathbf{F}= (\mathbf{f_1},f_2,f_3,f_4,f_5)$
	\begin{align*}
		\norm{\mathbf{F}}_{\widetilde{\sY}_T} &= \norm{\mathbf{f}_1}_{\sY_T^1}+ \norm{f_2}_{\sY_T^2}+ \norm{f_3}_{\sY_T^3}+ \norm{f_4}_{\sY_T^4}+ \norm{f_5}_{\sY_T^5}\\
		\norm{\mathbf{f}_1}_{\wtilde{\sY}_T^1}&=\norm{\mathbf{f}_1}_{L^2(0,T; H^{2})}+\norm{\mathbf{f}_1}_{H^1(0,T; L^{2})}+\norm{\mathbf{f}_1(0)}_{H^1},
		\\
		\norm{f_2}_{\wtilde{\sY}_T^2}&=\norm{f_2}_{L^2(0,T;  H^{3})}+\norm{f_2}_{H^1(0,T;  H^{1})}+\norm{f_2}_{H^2(0,T;  H^{-1})}+\norm{f_2(0)}_{\bH^2}+\norm{\pt f_2(0)}_{\bL^2},\\
		\norm{f_3}_{\wtilde{\sY}_T^3}&=\norm{f_3}_{H^1(0,T; H^{1})}+\norm{f_3(0)}_{H^1},\\
		\norm{f_4}_{\wtilde{\sY}_T^4}&=\norm{f_4}_{H^1(0,T; H^{1})}+\norm{f_4}_{W^{1,p}(0,T; H^{-1})}+{\norm{f_4(0)}_ {H^{1}}},\\
		\norm{f_5}_{\wtilde{\sY}_T^5}&=\norm{f_5}_{C_w([0,T]; H^{3})}+\norm{\pt f_5}_{C_w([0,T]; H^{1})}+\norm{f_5}_{W^{2,p}(0,T; H^{-1})},
	\end{align*}
	and we construct then ${\sY_T}$ as 
	\begin{align*}
		\sY_T:=&\{(f_1,f_2,f_3,f_4,f_5,\widetilde{\bV}_0,\widetilde{W}_0,\widetilde{\cK}_0)\in \widetilde{\sY}_T\times \bH^3(\Sigma)\times H^3(\Sigma)\times H^3(\Sigma): 
			\eqref{comp0} \text{ holds}\},
		\end{align*}
		where we have the compatibility condition 
		\begin{align}
			\label{comp0}	
			& \Div \wtilde{\bV}_0 + \cK_0 \gamma(h_0)\widetilde{W}_0 = f_2|_{t=0} 
		\end{align}
		
		Then, we give the following
		\begin{definition}[Compatibility of the initial data for nonlinear system]
			\label{compatibility}~\\
			An initial datum
                        $$
                        (\bV_0,W_0,h_0)\in \bH^3(\Sigma)\times H^3(\Sigma)\times  H^5(\Sigma)$$ together with the corresponding $\cK_0=\cK_0(h_0)\in H^3(\Sigma)$ (see \eqref{K0}), is compatible if \eqref{comp0} hold for $(\widetilde \bV_0,\widetilde W_0)=(\bV_0,W_0)$, $f_2|_{t=0}= -(\bM(h_0) - \bP_\Sigma):\nabla_\Sigma \bV_0  +W_0 ({\cK_0}{\gamma(h_0)}-\cK_0)$ (i.e., the right-hand side \eqref{eq:F2} for $t=0$), and $\bV_0\cdot  \bn_{h_0}=0$.
		\end{definition}
		
		We then equip $\sY_T$ with the following norm for $\cY= (f_1,\ldots,f_5,\wtilde{\bV}_0,\wtilde W_0, \wtilde\cK_0) $
		\begin{align}
			\norm{\cY}_{\sY_T} \coloneqq \sum_{i=1}^5\norm{f_i}_{\wtilde{\sY}_T^i} & + \norm{(\wtilde{\bV}_0,\wtilde W_0,\wtilde\cK_0)}_{\bH^3\times H^3\times H^3} + \norm{(\wtilde{\bV}_1,\wtilde W_1,\wtilde\cK_1)}_{\bH^1\times H^1\times H^1}.
			\label{norm}
		\end{align}
		Finally, we define the lower-order target space $\wtilde{\sY}_{T,\ell}:=\prod_{i=1}^5\sY_{T,\ell}^i$ as
		\begin{align*} 
			\wtilde{\sY}_{T,\ell}^1 & \coloneqq L^2(0,T;\bH^{-1}(\Sigma)),
			\quad
			\wtilde{\sY}_{T,\ell}^2  \coloneqq L^2(0,T; L^2(\Sigma)) \cap H^1(0,T; {H}^{-2}(\Sigma)),
			\\
			\wtilde{\sY}_{T,\ell}^3 & \coloneqq L^1(0,T; L^2(\Sigma))\cap L^2(0,T;H^{-2}(\Sigma)) ,
			\quad	\wtilde{\sY}_{T,\ell}^4  \coloneqq L^1(0,T; L^2(\Sigma))\cap L^p(0,T;H^{-2}(\Sigma)),
			\\
			\wtilde{\sY}_{T,\ell}^5 & \coloneqq C_w([0,T]; L^2(\Sigma))\cap W^{1,p}(0,T;H^{-2}(\Sigma)).
		\end{align*}
		for $p>2$ as in $\sX_T^4$, endowed with the norms        
		\begin{align*}
			&\norm{f_1}_{\wtilde{\sY}_{T,\ell}^1}=\norm{f_1}_{L^2(0,T; \bH^{-1})},
			\quad
			\norm{f_2}_{\wtilde{\sY}_{T,\ell}^2}=\norm{f_2}_{L^2(0,T;  L^2)}+\norm{f_2}_{H^1(0,T;  H^{-2})}+\norm{f_2(0)}_{\bH^{-1}},\\&
			\norm{f_3}_{\wtilde{\sY}_{T,\ell}^3}=\norm{f_3}_{L^1(0,T; L^2)}
			+ \norm{f_3}_{L^2(0,T;H^{-2})},\quad
			\norm{f_4}_{\wtilde{\sY}_{T,\ell}^4}=\norm{f_4}_{L^1(0,T; L^2)}
			+ \norm{f_4}_{L^p(0,T;H^{-2})},\\&
			\norm{f_5}_{\wtilde{\sY}_{T,\ell}^5}=\norm{f_5}_{C_w([0,T]; L^2)}+\norm{f_5}_{W^{1,p}(0,T; H^{-2})}.
		\end{align*}
		Then we set 
		$$
		\sY_{T,\ell}:=\{(f_1,\ldots,f_5,\wtilde{\bV}_0,\wtilde{W}_0,\wtilde{\cK}_0)\in \wtilde{\sY}_{T,\ell}\times L^2(\Sigma)^{d+3}: \Div_\Sigma \wtilde{\bV}_0+\gamma(h_0)\cK_0\wtilde{W}_0=f_2|_{t=0}\text{ in }H^{-1}(\Sigma)\},
		$$
		and endow $\sY_{T,\ell}$ with the following norm
		\begin{align}
			\norm{\cY}_{\sY_{T,\ell}}&:=\sum_{i=1}^5\norm{\cY_i}_{\wtilde{\sY}_{T,\ell}^i}+\norm{(\wtilde{\bV}_0,\wtilde W_0,\wtilde\cK_0)}_{\bL^2\times L^2\times L^2}.
			\label{norm2}
		\end{align}
		Note that, clearly, $\sY_T\hookrightarrow \sY_{T,\ell}$.

		We can now state our main result:
		
		\begin{theorem}[Local well-posedness of strong solutions for $d=1,2$]
			\label{thm:main}
			Let $(\bV_0,W_0,\cK_0, h_0)$ be the  initial data satisfying the compatibility conditions as in Definition \ref{compatibility}. Then there exist $\varepsilon>0$ and $T > 0$, sufficiently small, such that, if $\norm{h_0}_{H^4} \leq \varepsilon$, then  \eqref{eq:transformed} admits a unique (local) solution $\cX = (\bV, \Pi, W, \cK,h) \in \sX_T$.
			
		\end{theorem}
		\begin{remark}[Consitency of the solution]
			Strictly speaking, in the proof of Theorem \ref{thm:main} we show the existence of a unique local solution to \eqref{eq:V}-\eqref{eq:h} for $\lambda>0$ sufficiently large. On the other hand, this solution also solves the original system \eqref{eq:transformed-v}-\eqref{eq:transformed-h}. This is shown in Section \ref{consistency} below.  
		\end{remark}
		\begin{remark}
			We note that in Definition \ref{compatibility} we assume $h_0\in H^5\Sig$; but the smallness condition is enough for its $H^4\Sig$-norm.   
		\end{remark}
		
		\subsection{Analytical tools}
		In this part, we recall some well known results analogously to the case of Euclidean spaces, which are extensively used along the proofs. 
		We first recall that the multiplication property for negative Sobolev spaces holds ({see for example, \cite[Theorem 8.1]{BH2021}}), via a suitable localization argument
		\begin{lemma}
			\label{lem:multiplication-negative}
			Let $ \Sigma $ be a compact smooth $d$-dimensional manifold, $d\geq1$, $ s > \tfrac d2 $, and $s \geq k$ with $k\in \mathbb N\cup \{0\}$. Then there is some $C>0$ such that  
			for all $ f \in H^s(\Sigma) $  and $ g \in H^{-k}(\Sigma)$, it holds
			\begin{align}
				\label{eq:multiplication-negative}
				\norm{fg}_{H^{-k}}
				\leq C \norm{f}_{H^s} \norm{g}_{H^{-k}}.
			\end{align}
		\end{lemma}
		
		For Sobolev functions on smooth compact manifold, we have
		\begin{lemma}[Multiplication of Sobolev functions]
			\label{lem:multiplication}
			Let $ \Sigma $ be a compact smooth $d$-dimensional manifold and $ s > \max\{d/2,1\} $. Then there is some $C>0$ such that for all $ f \in H^s(\Sigma) $ and $ g \in H^1(\Sigma) $ we have
			\begin{equation}
				\label{eq:H1}
				\norm{fg}_{H^1}
				\leq C \norm{f}_{H^s} \norm{g}_{H^1}.
			\end{equation}
			Moreover, for $ f,g \in H^k(\Sigma) $ with $ k > d/2 $ we have
			\begin{equation}
				\label{eq:Hk}
				\norm{fg}_{H^k}
				\leq C \norm{f}_{H^k} \norm{g}_{H^k}
                              \end{equation}
                              for some $C$ independent of $f,g$.
		\end{lemma}
		Finally, the following holds, again by the localization of the Euclidean version, referred to as \cite[Lemma 2.5]{AL2023ANONA}, that
		\begin{lemma}[Composition of Sobolev functions]
			\label{lem:Composition}
			Let $ \Sigma $ be a $ d $-dimensional smooth compact manifold, $ m,N \in \bbn $ and let $ 1 \leq p < \infty $ such that $ m-d/p > 0 $. Then, for every $ F \in C^m(\bbr^N) $ and every $ R > 0 $ there exists a constant $ C > 0 $ such that for all $ \bu \in \mathbf{W}^{m,p}(\Sigma) $ with $ \norm{\bu}_{W^{m,p}} \leq R $, we have $ F(\bu) \in W^{m,p}(\Sigma) $ and $ \norm{F(\bu)}_{W^{m,p}} \leq C $. Moreover, if $ F \in C^{m+1}(\bbr^N) $, then for all $ R > 0 $ there exists a constant $ L > 0 $ such that
			\begin{align*}
				\norm{F(\bu) - F(\bV)}_{W^{m,p}}
				\leq L \norm{\bu - \bV}_{W^{m,p}}
			\end{align*}
			for all $ \bu,\bV \in \mathbf{W}^{m,p}(\Sigma) $ with $ \norm{\bu}_{W^{m,p}}, \norm{\bV}_{W^{m,p}} \leq R $.
		\end{lemma}

		\begin{lemma}
			\label{lem:Lipschitz-L2}
			Let $ \Sigma $ be a $ d $-dimensional smooth compact manifold, $ N \in \bbn $. Let $ F : \bbr^N \to \bbr $ be locally Lipschitz. Then for every $ R > 0 $ there exists a constant $ C(R) > 0 $ such that
			\begin{align*}
				\norm{F(\bu) - F(\bV)}_{L^2}
				\leq C(R) \norm{\bu - \bV}_{L^2}
			\end{align*}
			for all $ \bu,\bV \colon \Sigma \to \bbr^N $ measurable and uniformly bounded by $R > 0$.
		\end{lemma}
		\subsection{Non-tangential Stokes equation}
		
		We consider the generalized Stokes equations
		\begin{alignat}{2}
			\label{eq:Stokes1} -\mu\LSigma \bV +\nabla_\Sigma \Pi&= \mathbf{f}&\qquad & \text{in } \Sigma,\\
			\Div_\Sigma \bV&=g&\qquad & \text{in } \Sigma,\label{eq:Stokes2}
		\end{alignat}
		for given $\mathbf{f}\in \bL^2(\Sigma), g\in H^1_{(0)}(\Sigma)$ and a solution  $\bV \in \bH^2(\Sigma)$, $\Pi \in H^1_{(0)}(\Sigma)$. Here $\bV\colon \Sigma\to \R^{d+1}$ is not necessarily tangential to $\Sigma$. It is important for the following that $\Pi$ solves an elliptic equation, which is coupled to $\bV$ only by a lower order term, since $\Sigma$ does not have a boundary. More precisely, we use that
		\begin{equation}
			\label{eq:IntByPart}
			\int_\Sigma \LSigma \bV \cdot\nabla_\Sigma \varphi \sd\sigma =   \int_\Sigma \nabla_\Sigma \Div_\Sigma \bV \cdot\nabla_\Sigma \varphi \sd\sigma + \sum_{j,k,l=1}^{d+1} \int_\Sigma a_{j,k,l}(\nabla_\Sigma \bV)_{i,j} (\nabla_\Sigma\varphi)_k\sd\sigma,
		\end{equation}
		for all $\varphi\in H^2(\Sigma)$ and some smooth $a_{j,k,l}\colon \Sigma \to \R$ related to the curvature and normal of $\Sigma$.
		Hence
		testing \eqref{eq:Stokes1} by $\nabla_\Sigma \varphi$  and integrating by parts yields
		\begin{align}
			\int_\Sigma \nabla_\Sigma \Pi \cdot \nabla_\Sigma \varphi\sd\sigma &=  \sum_{j,k,l=1}^{d+1} \int_\Sigma a_{j,k,l}(\nabla_\Sigma \bV)_{i,j} (\nabla_\Sigma\varphi)_k\sd\sigma \label{eq:Pressure}
			+\int_\Sigma \mathbf{f} \cdot \nabla_\Sigma \varphi\sd\sigma + \mu \int_\Sigma \nabla_\Sigma g\cdot \nabla_\Sigma \varphi \sd\sigma 
		\end{align}
		for all $\varphi\in H^2(\Sigma)$. As a consequence we obtain:
		\begin{proposition}\label{prop:StokesRegularity}
			Let $\mathbf f\in \bL^2(\Sigma)$,  $g\in  H^1_{(0)}(\Sigma)$, $\Pi\in H^1_{(0)}(\Sigma)$, and $\bV\in \bH^2(\Sigma)$ solve \eqref{eq:Stokes1}-\eqref{eq:Stokes2}. Then $\Pi$ is a solution to \eqref{eq:Pressure}  and there is some $C>0$, independent of $\bV, \Pi, \mathbf{f}, g$ such that
			\begin{equation}\label{eq:H2Stokes}
				\|\bV \|_{H^2}+\|\Pi\|_{H^1}\leq C\left(\|\bV\|_{H^1}+ \|\mathbf f\|_{L^2}+ \|g\|_{H^1}\right).
			\end{equation}
			Moreover, if even $\mathbf{f}\in H^2(\Sigma)$ and $g\in H^3(\Sigma)$, then $\bV \in \bH^4(\Sigma)$, $\Pi \in H^2(\Sigma)$ and
			\begin{equation}\label{eq:H4Stokes}
				\|\bV \|_{H^4}+\|\Pi\|_{H^3}\leq C\left(\|\bV\|_{H^1}+ \|\mathbf f\|_{H^2}+ \|g\|_{H^3}\right).
			\end{equation}
		\end{proposition}
		\begin{proof}
			That $\Pi\in H^1_{(0)}(\Sigma)$ solves \eqref{eq:Pressure} follows from the previous observations and  its estimate in \eqref{eq:H2Stokes} follows easily from the Lemma of Lax-Milgram. Then $\bV\in \bH^2(\Sigma)$ and its estimate in \eqref{eq:H2Stokes} follows from standard elliptic regularity theory. Finally, \eqref{eq:H4Stokes} follows in the same manner from elliptic regularity theory for the Laplace equation.
		\end{proof}
		
		Since the transformed full system is established with the Bochner Laplacian $B_h$ as in \eqref{eq:B-h}, we introduce the following result which will be useful later on for the nonlinear estimates regarding $B_h - L_\Sigma$.
		\begin{proposition}\label{prop:Bh-LSigma}
				Let $\Psi_h:\Sigma\to\Gamma$ be a smooth normal graph parametrization as in Section \ref{sec:parametrization}, and set 
				\begin{gather*}
					\bn_h \coloneqq \bn_\Sigma\circ\Psi_h, \quad
					\bP_h \coloneqq I-\bn_h\otimes\bn_h, \quad
					\bH_{\Gamma,h} \coloneqq \nabla_h\bn_h =(\nabla_\Gamma\bn_\Gamma)\circ\Psi_h, \\
					L_h\bV \coloneqq \Div_h(\nabla_h\bV), \quad
					L_\Sigma\bV \coloneqq \Div_\Sigma(\nabla_\Sigma\bV),
                                      \end{gather*}
                                      where $\Div_h \mathbf f = \tr \mathbf{M}(h) \nabla_\Sigma \mathbf f)$ and $\Div_h(\nabla_h\bV)=(\Div_h(\nabla_h\bV_j))_{j=1,\ldots, d+1}$.
				Let $B_h$ be the transformed Bochner Laplacian as in \eqref{eq:B-h}. Then 
				for every sufficiently smooth $\bV\colon\Sigma\to\mathbb{R}^{d+1}$ with $\bV\cdot\bn_h=0$ (i.e., tangential to $\Gamma$ up to a pullback), it holds
				\begin{align}\label{eq:Bh-Lh}
					B_h\bV-L_h\bV
					= \bH_{\Gamma,h}^2\bV 
					+\bn_h\left[
					2\bH_{\Gamma,h}:\nabla_h\bV
					+(\Div_h\bH_{\Gamma,h})\cdot\bV
					\right].
				\end{align}
				Moreover, 
				\begin{align}\label{eq:Bh-LSig}
					B_h \bV - L_\Sigma\bV
					=(L_h-L_\Sigma)\bV
					+\bH_{\Gamma,h}^2\bV
					+\bn_h\left[
					2\bH_{\Gamma,h}:\nabla_h\bV
					+
					(\Div_h\bH_{\Gamma,h})\cdot\bV
					\right],
				\end{align}
			\end{proposition}
			\begin{proof}
				For $\bV \cdot \bn_h = 0$, since $\bH_{\Gamma,h}^\top=\bH_{\Gamma,h}$, differentiation of the tangency constraint gives
				\begin{align*}
					0=\nabla_h(\bV\cdot \bn_h)
					=(\nabla_h\bV)^\top\bn_h
					+(\nabla_h \bn_h)^\top\bV
					=(\nabla_h\bV)^\top\bn_h
					+\bH_{\Gamma,h}\bV.
				\end{align*}
				Consequently,
				\begin{align*}
					\bP_h\nabla_h\bV-\nabla_h\bV
					&=-(\bn_h\otimes \bn_h)\nabla_h\bV
					=-\bn_h\otimes\bigl((\nabla_h\bV)^\top\bn_h\bigr)
					=\bn_h\otimes(\bH_{\Gamma,h}\bV).
				\end{align*}
				For the divergence, the product rule reads
				\begin{align*}
					\Div_h(\bn_h\otimes\mathbf a)
					&=(\nabla_h \bn_h)\mathbf a
					+\bn_h\operatorname{div}_h\mathbf a
					=\bH_{\Gamma,h}\mathbf a
					+\bn_h\operatorname{div}_h\mathbf a.
				\end{align*}
				Applying this identity with $\mathbf a=\bH_{\Gamma,h}\bV$ and using $\bP_h\bn_h=0$ and $\bP_h\bH_{\Gamma,h}=\bH_{\Gamma,h}$, we obtain
				\begin{align*}
					\bP_h\Div_h
					\bigl(\bP_h\nabla_h\bV-\nabla_h\bV\bigr)
					=\bP_h\Div_h
					\bigl(\bn_h\otimes(\bH_{\Gamma,h}\bV)\bigr)=\bP_h\Bigl(
					\bH_{\Gamma,h}^2\bV
					+\bn_h\operatorname{div}_h(\bH_{\Gamma,h}\bV)
					\Bigr)=\bH_{\Gamma,h}^2\bV.
				\end{align*}
				Thus,
				\begin{align*}
					B_h \bV = \bP_h L_h \bV + \bH_{\Gamma,h}^2 \bV.
				\end{align*}
				Moreover, we note that
				\begin{align*}
					(\bP_h-\bI) L_h\mathbf V = \bn_h\left[ 2\bH_{\Gamma,h}:\nabla_h\bV + (\Div_h\bH_{\Gamma,h})\cdot\bV\right].
				\end{align*}
				Combining the identities above yields the desired statements.
			\end{proof}
			\begin{remark}
				The tangency condition in Proposition \ref{prop:Bh-LSigma} is $\bV\cdot\bn_h=0$, which follows from $\bv\cdot\bn_\Gamma=0$ under composition with $\Psi_h$. It does not require $\bV$ to be tangential to the reference surface $\Sigma$.
				
				For $h=0$, we have $\Psi_0=\mathrm{id}_\Sigma$ and $L_0=L_\Sigma$. The curvature terms in Proposition \ref{prop:Bh-LSigma} generally remain nonzero, so $B_0$ and $L_\Sigma$ need not to agree on tangential vector fields.
		\end{remark}
		\section{Proof of the Main Theorem}
		\label{sec:construction-proof}
		\subsection{Linearization of the principal part}
		
		We prove the existence of a unique strong solution $\cX \in \sX_{T}$ for small $T > 0$ and small $H^4$ norm of $h_0$,
		where the space $\sX_T$ is defined in Section \ref{sec:transformed}. The idea for the proof is to linearize the highest-order terms in the equations at the initial data and then to split the	equations in a linear part (given by an operator $\sA_{\cX}$) and a nonlinear part (given by a vector-valued function $\sF$)  such that
		$$\mathscr{A}_\cX (\cX) = \sF(\cX),$$
		where $\cX \coloneqq (\bV, \Pi, W, \cK, h) $.
		
		Let us fix $R>0$ and also fix $h_0$  sufficiently small in $H^4(\Sigma)$ (this will be specified during the proof).
		Now we construct a map $ \cT: {{\mathcal{M}^T_R}}\to {{\mathcal{M}^T_R}}$ such that $ \cY=\cT(\cX) $ is the solution to the abstract equation
		\begin{equation}
			\mathscr{A}_\cX (\cY) = \sF(\cX),\label{T}
		\end{equation} 
		where, for $\overline \cX\coloneqq (\overline\bV, \overline\Pi, \overline W, \overline\cK, \overline h) \in \sX_T$, we set  $\mathscr{A}_{\overline{\cX}}:= \tilde{\mathscr{A}}_{\ovv,\ovh,h_0}$ and
		\begin{equation}
			\tilde{\mathscr{A}}_{\ovv,\ovh,h_0}(\cX)
			\coloneqq
			\left(
			\begin{gathered}
				\pt \bV - \mu \LSigma \bV + \nabla_\Sigma \Pi \\
				\Div_\Sigma \bV+{\color{black}\gamma({h}_0)}{\color{black}\cK_0 W}  \\
				{\gamma(\bar{h})} (\pt W + 2 \overline{\bV} \cdot \bM(\bar{h}) \nabla_\Sigma W)
				- \Delta_{\bar{h}} \cK
				- {\color{black}{\gamma({h}_0)}} \cK_0 \Pi \\
				{\gamma(\bar{h})} \pt \cK + \Delta_{\bar{h}} W \\
				\bc(h_0,\nabla_\Sigma h_0):\nabla_\Sigma^2 h+{\cK}-D_{h,\nabla_\Sigma h}g(h_0,\nabla_\Sigma h_0)\cdot (h,\nabla_\Sigma h)-\lambda h\\
				\bV(0)\\
				W(0)\\
				\cK(0)
			\end{gathered}
			\right),\label{Aeq}
		\end{equation}
		and
		\begin{equation*}
			{\mathscr{F}}(\cX)
			\coloneqq
			\left(\begin{gathered}
				\wtilde{\sF}(\cX)\\
				\bV_0\\
				W_0\\
				\cK_0
			\end{gathered}\right),\quad \wtilde{\sF}(\cX)=(F^i(\bV, \Pi, W, \cK, h))_{i=1,\ldots, 5} .
		\end{equation*}
		Moreover, we define
		\begin{align*}
			\bV_1&:= F^1(\bV_0, \Pi_0, W_0, \cK_0,h_0)+\mu L_\Sigma \bV_0-\nabla_\Sigma \Pi_0,
		\end{align*}
		where $\Pi_0$ is the solution to
		\begin{equation}\label{Pisol}
			\begin{aligned}
				-\Delta_\Sigma {\Pi}_0+{\cK_0^2}{\gamma(h_0)}{\Pi}_0&=-{\cK_0}f_3-\cK_0\Delta_{h_0}{\cK}_0+{2\cK_0}{\gamma(h_0)}\bV_0\cdot \nabla_{h_0} {W}_0 +\mu \Delta_\Sigma \left({\cK_0}{\gamma(h_0)} {W}_0\right)\\
				&\quad +\mu[L_\Sigma,\Div_\Sigma]{\bV}_0-\Div_\Sigma\left(f_1(0)\right)+\pt f_2(0)-\mu\Delta_\Sigma f_2(0),
			\end{aligned}
		\end{equation}
		which is uniquely solvable, since $\gamma^*\geq \gamma(h_0)\geq \gamma_*>0$ and we can assume without loss of generality that $\cK_0^2\geq \cK_*^2>0$ over a set $E\subset \Sigma$ of positive measure. Indeed, by the well known Alexandrov Soap Bubble Theorem \cite{Alex}, spheres are the only connected closed embedded $C^2$-hypersurfaces in the Euclidean space with constant (clearly nonzero) mean curvature. Therefore, there are no surfaces $\Sigma$ in this setting with constant zero mean curvature $\cK_0$.
		
		Then, we have, by a generalized version of Poincaré's inequality (see, e.g., \cite[Theorem 10.9]{NovoFe}, easily extended to manifolds), that
		\begin{align}
			\norm{f}_{H^1}^2\leq C(\vert E\vert)\left(\norm{\nabla_\Sigma f}^2+\int_E \tfrac{1}{\cK_*^2\gamma_*}{\cK_0^2\gamma(h_0)}f^2\right)\leq  C(\vert E\vert)\left(\norm{\nabla_\Sigma f}^2+\int_\Sigma {\cK_0^2}{\gamma(h_0)}f^2\right) \label{estimatepi2},
		\end{align}
		and thus there exists a unique solution $\widetilde \Pi_0$ to \eqref{Pisol}.
                Here and in the following we assume that $\lambda>0$ is so large that for any $f\in L^2(\Sigma)$
                \begin{align}  \label{eq:resolvEq}
			&-\lambda u + c(h_0,\nabla_\Sigma h_0):\nabla_\Sigma^2 u+ (\partial_t c(h,\nabla_\Sigma h))|_{t=0}:\nabla_\Sigma^2 u -D_{h,\nabla_\Sigma h}g(h_0,\nabla_\Sigma h_0)\cdot (u,\nabla_\Sigma u)= f
		\end{align}
                has a unique solution $u\in H^2(\Sigma)$. Then by elliptic regularity $u\in H^{2+k}(\Sigma)$ if $f\in H^k(\Sigma)$ for some $k\in\mathbb{N}$.
                
		Furthermore,
		$h_1\in H^3(\Sigma)$ is defined as solution to
		\begin{align*}
			&-\lambda h_1 + c(h_0,\nabla_\Sigma h_0):\nabla_\Sigma^2 h_1+ (\partial_t c(h,\nabla_\Sigma h))|_{t=0}:\nabla_\Sigma^2 h_0\\
			&\qquad -D_{h,\nabla_\Sigma h}g(h_0,\nabla_\Sigma h_0)\cdot (h_1,\nabla_\Sigma h_1)=- \cK_1-\lambda \frac{W_0}{\beta(h_0)},
		\end{align*}
		where
		\begin{align*}
			(\partial_t c(h,\nabla_\Sigma h))|_{t=0} &= D_{h,\nabla_\Sigma h} c(h_0,\nabla_\Sigma h_0)(h_1,\nabla_\Sigma h_1),\\
			\cK_1 &:= \gamma(h_0)^{-1} (F_4(\bV_0, \Pi_0, W_0,\cK_0,h_0)-\Delta_{h_0}W_0).
		\end{align*}
		
		Now, for any $R>0$, 
		\begin{align*}{{\mathcal{M}^T_R}}\coloneqq &\left\{\cX = (\bV, \Pi, W, \cK, h) \in \sX_T: \bV(0)=\bV_0,W(0)=W_0,\cK(0)=\cK_0, h(0)=h_0,\right.\\&\left.\ \pt \bV(0)=\bV_1, \pt h(0)= h_1,\quad \  \norm{\cX}_{\sX_T} \leq R\right\} \end{align*}
		is a closed subset (complete metric space) of $\sX_T$, where we assumed $T>0$. For further technical use, we also define, for $R,R'>0$,
		\begin{align*}
			\mathcal{M}^T_{R,R'}
			\coloneqq &
			\Big\{
			\cX = (\bV, \Pi, W, \cK, h) \in \sX_T: \bV(0)=\bV_0,W(0)=W_0,\cK(0)=\cK_0, h(0)=h_0,\\&\quad \norm{h}_{C([0,T];H^5)\cap C^1([0,T];H^3)} \leq R, \,\norm{h}_{C([0,T];H^4)\cap C^1([0,T];W^{2,4})}\leq R',\\&\quad \norm{\bV}_{C([0,T];\bW^{2,4})\cap C^1([0,T];\bL^4)\cap H^1(0,T;\bW^{1,4})}\leq R'\Big\}.\end{align*}
		Also, we assume once and for all that 
		$$
		\norm{h_0}_{C^1}\leq C\norm{h_0}_{H^4}\leq \varepsilon_0
		$$
		for $\varepsilon_0>0$ sufficiently small such that the parametrization in Section \ref{sec:parametrization} is well defined (cf. \eqref{h0}) and that $T=T(R,\varepsilon_0)>0$ is sufficiently small such that, also,
		\begin{align}\norm{h}_{C([0,T];C^1)}\leq 2\varepsilon_0,\label{eps0}\end{align}
		for any $\cX\in M^T_{R}$ and $\cX\in M^T_{R,R'}.$ 
		This is, of course, possible since $\norm{\pt h}_{C([0,T];H^3)}\leq R$ and we have the embedding $C([0,T];H^3(\Sigma))\hookrightarrow C([0,T];C^1(\Sigma))$.
		
		We will see below that the map $\cT$ is well defined. 
		Note that, by the definition of $\sF(\cX)$ and the compatibility conditions \eqref{comp0}, we have 
		\begin{align}
			\norm{\sF(\cX)}_{\sY_T}\leq \norm{\wtilde\sF(\cX)}_{   \wtilde\sY_T}+C_0 ,\quad \forall\, \cX\in {\mathcal{M}^T_R},\label{datanorm}
		\end{align}
		where $C_0>0$ only depends on suitable initial data norms, but not on $R$.
		
		In general, the strategy would be investigating the existence of $\sA_{\overline{\cX}}^{-1}\colon \sY_T \to \sX_{T}$ and the Lipschitz continuity of $\sF\colon \sX_{T} \to \sY_{T}$ with arbitrarily small Lipschitz constant for sufficiently small $T > 0$ and sufficiently small $H^4$-norm of $h_0$. However, it does not apply in our case, as the evolution equation for the normal velocity is of hyperbolic type, which prevents us from gaining maximal regularity and that $\sA_{\overline{\cX}}\colon \sX_T \to \sY_T$ is an isomorhism. To overcome the issue, we use an alternative approach, taking some inspiration from Dafermos--Hrusa \cite[Section 4]{DH1985}, (see also \cite{HR1988}). We shall construct a bounded invertible map in a fixed ball of the regularity space $\sX_T$ (i.e., ${\mathcal{M}^T_R}$ above), and show the contraction in the same space, but equipped with a complete lower-order metric.
		To be more precise, we establish the following theorems, which are based on some auxiliary results whose proofs are postponed to Sections \ref{sec:boundedness} and \ref{sec:contraction}, respectively. 
		\begin{theorem}[$\cT\colon \mathcal M^T_R\to \mathcal M^T_R$ is a bounded operator]
			\label{thm:Boundedness}
			Let $\sA_{\cX}$, $\sF$ be defined as above. Then there exist $R>0$, $\varepsilon\in(0,\varepsilon_0)$  and a time   horizon $T > 0$,   sufficiently small, such that, if $\norm{h_0}_{H^4}\leq \varepsilon$, then the map $\sA^{-1}_{\overline \cX}\sF : {{\mathcal{M}^T_R}}\to {\mathcal{M}^T_R}$ is well defined for any $\overline\cX\in\mathcal M^T_R$. Namely, it holds
			\begin{equation*}
				\norm{\sA^{-1}_{\overline \cX}\sF(\cX)}_{\sX_T}< R,\quad \forall\, \overline \cX,\cX\in \mathcal M^T_R.
			\end{equation*}
			As a consequence, setting $\overline \cX=\cX\in \mathcal M^T_R$ in the above inequality, the operator $\cT$ defined in \eqref{T} is bounded from $\mathcal M^T_R$ to itself. 
		\end{theorem}
The proof of the theorem will be shown in Section~\ref{sec:nonlinear} below.		
		
		Then, to show that $\cT$ is a contraction, we need to endow the ball ${\mathcal{M}^T_R}$ with a weaker metric, namely for $\cX_i = (\bV_i,\Pi_i,W_i,\cK_i,h_i) \in {\mathcal{M}^T_R}$, we equip $ {{\mathcal{M}^T_R}}$ with the complete metric $ \vr $ defined by
		\begin{align}
			\nonumber
			&\vr(\cX_1, \cX_2)
			\coloneqq 
			\norm{\bV_1 - \bV_2}_{L^\infty(0,T;L^2)\cap L^2(0,T;H^1)}
			+ \norm{\pt \bV_1 - \pt \bV_2}_{L^\infty(0,T;H^{-1})}
			+ \norm{ \Pi_1 -  \Pi_2}_{L^2(0,T;L^2)} \\
			& \nonumber\quad 
			+ {\norm{(W_1,\cK_1) - (W_2,\cK_2)}_{C_w([0,T];L^2)}}  + {\norm{\pt W_1 - \pt W_2}_{L^2(0,T;H^{-2})}} 
			+ {\norm{\pt \cK_1 - \pt \cK_2)}_{L^p(0,T;H^{-2})}}\\
			& \quad + {\norm{h_1 - h_2}_{C_w([0,T];H^2)}
				+ \norm{\pt h_1 - \pt h_2}_{{L^p(0,T;L^2)}}},\label{norminduced}
		\end{align}			for the same $p>2$ already used in the definition of $\sX_T^4$. This metric is induced by the norm $\normm{\cX_1 - \cX_2}_\ell$. Let us denote the metric space ${\mathcal M}^T_{R,\ell}$ the space corresponding to the ball ${\mathcal{M}^T_R}$ endowed with the metric induced by $\norm{\cdot}_\ell$. Using results on weak(-$\ast$) compactness of bounded sets in suitable Banach space and the compact embedding $\cX_T\hookrightarrow \cX_{T,\ell}$, one can verify the completness of ${\mathcal M}^T_{R,\ell}$ in a straight forward manner. Then we can state the following 
		\begin{theorem}[$\cT$ is a contraction mapping]
			\label{thm:Contraction}
			Let $\sA_{\cX}$, $\sF$ and ${\mathcal{M}^T_R}$ be defined as above, with $R>0$ as in Theorem \ref{thm:Boundedness}. Then there is $\varepsilon\in(0,\varepsilon_0)$  and a time   horizon $T > 0$,   sufficiently small, such that, if $\norm{h_0}_{H^4}\leq \varepsilon$, then the map $\cT :  {\mathcal{M}^T_R} \to  {\mathcal{M}^T_R}$ constructed above is contractive in $\cM^T_{R,\ell}$. More precisely,  it holds
			\begin{equation*}
				\norm{\cT(\cX_1) - \cT(\cX_2)}_\vr \leq \frac12 \norm{\cX_1 - \cX_2}_\vr,\quad \forall\, \cX_1,\cX_2\in \mathcal M^T_R.
			\end{equation*}
			
		\end{theorem}
                This result will be proven in Section~\ref{sec:nonlinear-L} below.
                
		\subsection{Proof of Theorem \ref{thm:main}.}
		From Theorem \ref{thm:Boundedness} we know that $\cT$ maps ${\mathcal{M}^T_R}$ into itself if $R$ is sufficiently large and $T$, $\norm{h_0}_{H^4}$ are sufficiently small relative to $R$. We then consider $\cM^T_{R,\ell}$, recalling the complete metric $\vr$ defined by \eqref{norminduced}.
		By Theorem \ref{thm:Contraction}, the map $\cT$ is a strict contraction if $T$ and $\norm{h_0}_{H^4}$ are sufficiently small. The contraction mapping principle thus implies that $\cT$ has a unique fixed point which is obviously a solution to \eqref{eq:linear}. 
		
		It remains to show the uniqueness of the solution in $\sX_T$. To this end,  let $\cX_1, \cX_2 \in \sX_T$ be two different solutions to \eqref{eq:linear}, where $\cX_1$ is as constructed above. Then $\|\cX_1\|_{\sX_T}= \|\sA_{\cX_1}^{-1}\sF(\cX_1)\|_{\sX_T}< R$. Since $\cX_2$ has the same initial values as $\cX_1$, there is some $T'\in (0,T]$ such that $\|\cX_2\|_{\sX_{T'}}\leq R$. Let $T'$ be maximal with this property. But then Theorem~\ref{thm:Boundedness} yields $\|\cX_2\|_{\sX_T}= \|\sA_{\cX_1}^{-1}\sF(\cX_2)\|_{\sX_T}< R$. Hence $T'=T$ by the maximality. Since $\cX_1,\cX_2\in \mathcal{M}^T_R$ and the fixed point is unique, we obtain $\cX_1=\cX_2$.
		This completes the proof.
		\qed
		
		\subsection{Consistency of the solution given in Theorem \ref{thm:main}}
		\label{consistency}
		We aim to show here that the solution to \eqref{K0}-\eqref{eq:h} is indeed a solution to the original system \eqref{eq:transformed-v}-\eqref{eq:transformed-h}, where in particular $h$ satisfies \eqref{eq:dt-h}. Giving a closer look to \eqref{K0}-\eqref{eq:h}, this consistency check only requires to verify that $h$ satisfies \eqref{eq:dt-h} and that $\cK$ is indeed the mean curvature of the surface $\Gamma_t$ constructed as in \eqref{Gammat}. All the other equations can then be easily verified be consistent. 
		
		Now, given $h$ as part of the solution to \eqref{K0}-\eqref{eq:h}, we can construct a surface $\Gamma_t$ as in \eqref{Gammat}. Then the mean curvature of $\Gamma_t$, or better its pullback onto $\Sigma$, denoted by $\widetilde \cK$, is given by \eqref{eq:kappa}, namely we set 
		\begin{align}
			\nonumber
			\widetilde \cK
			&:=  \tr \bH_{\Gamma,h}
			=  \bP_h M_0(h) : \nabla_\Sigma \big(\beta(h)(\bn_\Sigma - \ba(h))\big) \\
			\nonumber
			& = -\bP_h M_0(h) : \nabla_\Sigma \big( \beta(h) M_0(h) \nabla_\Sigma h\big)
			+\bP_h M_0(h) : \nabla_\Sigma \big( \beta(h) \bn_\Sigma\big) \\
			\nonumber
			& = -\beta(h) M_0(h) \bP_h M_0(h) : \nabla_\Sigma^2 h
			- \bP_h M_0(h) \nabla_\Sigma \big( \beta(h) M_0(h) \big) \cdot \nabla_\Sigma h \\
			\label{eq:kappa1}
			& \quad
			+\bP_h M_0(h) : \nabla_\Sigma \big( \beta(h) \bn_\Sigma\big).
		\end{align}
		Let us now consider equation \eqref{eq:h}, which then reads, after differentiating in time,
		\begin{align}
			-\lambda \pt h+\pt \cK-\pt\widetilde \cK=-\lambda \tfrac{W}{\beta(h)}.
			\label{WW0}
		\end{align}
		Moreover, since $\widetilde \cK$ is the actual mean curvature of $\Gamma_t$ by construction, \eqref{actual} holds (cf. \cite[Lemma 3.5.1]{BDGP2023}), leading to 
		\begin{align}
			\pt\widetilde \cK+\tfrac{1}{\gamma(h)}\Delta_h \widetilde W=-\widetilde W\abs{\bH_{\Gamma,h}}^2,
			\label{ptilde}
		\end{align}
		where we set $\widetilde W:=\beta(h)\pt h$. Plugging \eqref{ptilde} into \eqref{WW0}, and also using \eqref{eq:transformed-K} we get
		\begin{align*}
			-\frac{\lambda}{\beta(h)} \widetilde W -\tfrac{1}{\gamma(h)}\Delta_h(W-\widetilde W)=-\lambda \tfrac{W}{\beta(h)}+(W-\widetilde W)\abs{\bH_{\Gamma,h}}^2,
		\end{align*}
		entailing, rearranging the terms and multiplying by $\gamma(h)\geq \gamma_*>0$,
		\begin{align}
			\label{eq:elliptic-W-tW}
			\gamma(h)\left(\tfrac{\lambda}{\beta(h)}-\abs{\bH_{\Gamma,h}}^2\right)(W-\widetilde W)-\Delta_h(W- \widetilde W)=0,
		\end{align}
		which admits zero as the unique solution if  $\lambda$ is sufficiently large. 
		Indeed, testing \eqref{eq:elliptic-W-tW} with $ \widetilde{W} - W $ yields 
		\begin{align*}
			0 = \int_{\Sigma} \gamma(h) \left(\tfrac{\lambda}{\beta(h)}+\abs{\bH_{\Gamma,h}}^2\right) \absm{\widetilde{W} - W}^2 \,\d \sigma
			- \int_{\Sigma} \gamma(h) \absm{\nabla_h (\widetilde{W} - W)}^2 \,\d \sigma.
		\end{align*}
		As a consequence, we get $W=\widetilde W$, i.e.,
		\begin{align*}
			&W=\beta(h)\pt h,
		\end{align*}
		which is the desired \eqref{eq:dt-h}. We are left to verify that $\cK$ is the mean curvature of $\Gamma_t$, which is immediately seen from \eqref{ptilde}, which guarantees, recalling \eqref{eq:cK}, that $\pt \widetilde \cK=\pt\cK$. Making use of the definition of the initial value of $\cK$ in \eqref{K0}, we then see that $\cK(0)=\cK_0=\widetilde \cK(0)$, so that we finally conclude $\cK=\widetilde \cK$.
		
		Therefore, the solution to \eqref{K0}-\eqref{eq:h} is indeed a solution to the original system \eqref{eq:transformed-v}-\eqref{eq:transformed-h}, where $h$ satisfies \eqref{eq:dt-h} and $\cK$ is the mean curvature associated to the surface $\Gamma_t$.
		\section{Linear Analysis}\label{sec:linear}
		\label{sec:boundedness}
		
		First, we recall that in the definition of $\sY_T,  \sY_{T,\ell}$, without relabeling, we also include the initial data, in the sense that 
		$
		\cF\in \sY_{T,\ell},\text{ or }\cF\in \sY_{T},
		$
		is defined as $$\cF:=(\mathbf{f}_1,f_2,f_3,f_4,f_5, \bV_0,\Pi_0,\cK_0,W_0).$$
		We consider the following linear system. Let $\overline{\cX}\in {\mathcal{M}^T_R}$. Find $\cX:=(\bV,\Pi,W,\cK,h) \in \sX_{T,\ell}$ if $\cF\in \sY_{T,\ell}$, or $\cX \in \sX_{T}$ if $\cF\in \sY_{T}$, such that 
		\begin{equation}
			\mathscr{A}_{\overline{\cX}}(\cX)
			=\cF.
			\label{A}
		\end{equation}
		\subsection{Existence of solutions to an approximation of \eqref{A}}
		\label{sec:approx}
		We first prove the existence and uniqueness of a solution to an approximation of \eqref{A}, without considering the equation for $h$ (which we will solve later on). We slightly regularize the problem to make it fully parabolic. Namely, for $\varepsilon\in (0,1)$ fixed, we add $-\varepsilon \Delta_{\bar h}  W$ and $-\varepsilon \Delta_{\bar h}  \cK$ to the third and fourth line, respectively. The system now reads:
		\begin{align}
			\left(
			\begin{gathered}
				\pt \bV- \mu L_\Sigma \bV + \nabla_\Sigma {\Pi} \\
				\Div_\Sigma \bV+{{\gamma({h}_0)}}{\cK_0 W}  \\
				{\gamma(\bar{h})} (\pt W + 2 \overline{\bV} \cdot \nabla_{\ovh} W)
				-\varepsilon \Delta_{\bar h}  W- \Delta_{\bar{h}} \cK
				- {\color{black}{\gamma({h}_0)}} \cK_0 \Pi 
				\\ {\gamma(\bar{h})} \pt \cK-\varepsilon\Delta_{\ovh}\cK + \Delta_{\bar{h}} W 
			\end{gathered}
			\right)&=\left(   \begin{gathered}
				\mathbf f_1\\
				f_2\\
				f_3\\
				f_4
			\end{gathered}\right),
			\label{A1}\\
			({\bV}, W, {\cK})|_{t=0} &=          (\wtilde \bV_0,\wtilde{W}_0,\wtilde{\cK}_0)\label{A1-IV}
		\end{align}
		for some smooth $(\mathbf f_1,f_2,f_3, f_4,\wtilde \bV_0,\wtilde{W}_0,\wtilde{\cK}_0)$ satisfying \eqref{comp0}.
		We will show existence of solutions using results from abstract linear parabolic evolution equations in Gelfand triples. To this end, we eliminate the pressure $\Pi$ and the divergence equation \eqref{A1}$_{2}$  by solving an elliptic equation coming from the intrinsic structure of tangential velocity and normal velocity.
		Indeed testing \eqref{A1} with $\nabla_\Sigma \varphi$ and using integration by parts and $\mathbf n_\Sigma\cdot (\partial_t \bV -\mu L_\Sigma \bV)= \mathbf n_\Sigma \cdot \mathbf f_1$, we obtain
		\begin{align*}
			&\int_\Sigma \nabla_\Sigma \Pi \cdot \nabla_\Sigma \varphi \sd\sigma = -\int_{\Sigma} (\partial_t \Div_\Sigma \bV) \varphi\sd\sigma+ \mu\int_\Omega\nabla_\Sigma \Div_\Sigma \bV \cdot \nabla_\Sigma \varphi\sd\sigma -\int_\Sigma (\Div_\Sigma \mathbf{f}_1)\varphi\sd\sigma+r(\bV,\varphi)\\
			&\quad = \int_{\Sigma} (\partial_t f_2 - \gamma(h_0) \cK_0 \partial_t W) \varphi\sd\sigma+ \mu\int_\Omega\nabla_\Sigma (f_2-\gamma(h_0)\cK_0 W) \cdot \nabla_\Sigma \varphi\sd\sigma-\int_\Sigma (\Div_\Sigma \mathbf{f}_1) \varphi\sd\sigma +r(\bV,\varphi)
		\end{align*}
		for all $\varphi \in H^2(\Sigma)$, where
		\begin{align*}
			r(\bV,\varphi)&:= \mu \int_\Sigma L_\Sigma \bV\cdot \mathbf n_\Sigma H_\Sigma \varphi\sd\sigma + \mu\int_\Sigma L_\Sigma \bV \cdot\nabla_\Sigma \varphi \sd\sigma -   \mu\int_\Sigma \nabla_\Sigma \Div_\Sigma \bV \cdot\nabla_\Sigma \varphi \sd\sigma\\
			&=-\mu \sum_{j=1}^{d+1}\int_\Sigma \nabla_\Sigma \bV_j \cdot \nabla_\Sigma((\mathbf n_\Sigma)_j H_\Sigma \varphi)\sd\sigma- \mu\sum_{j=1}^{d+1}\int_\Sigma \nabla_\Sigma\bV_j \cdot \nabla_\Sigma(\nabla_\Sigma \varphi)_j\sd\sigma+ \int_\Sigma \Div_\Sigma \bV \Delta_\Sigma \varphi\sd\sigma\\
			&=-\mu \sum_{j=1}^{d+1}\int_\Sigma \nabla_\Sigma \bV_j \cdot\nabla_\Sigma((\mathbf n_\Sigma)_j H_\Sigma \varphi)\sd\sigma+ \mu\int_\Sigma \bV\cdot [\Delta_\Sigma, \nabla_\Sigma]\varphi\sd\sigma,
		\end{align*}
		where $[\Delta_\Sigma, \nabla_\Sigma]= \Delta_\Sigma\nabla_\Sigma - \nabla_\Sigma \Delta_\Sigma$ is a differential operator of second order. By two more integration by parts one can show that
		\begin{equation}\label{eq:rEstim1}
			|r(\bv,\varphi)|\leq C\|\bV\|_{\bH^1} \|\varphi\|_{H^1}
		\end{equation}
		as well as
		\begin{equation}\label{eq:rEstim2}
			|r(\bv,\varphi)|\leq C\|\bV\|_{\bL^2} \|\varphi\|_{H^2}
		\end{equation}
		for all $\varphi \in H^3(\Sigma)$, which will be used in the following.
		Finally, we use \eqref{A1}$_3$ to eliminate $\partial_t W$ and obtain
		\begin{align}\nonumber
			&\int_\Sigma \tfrac{\gamma(h_0)^2}{\gamma(\bar h)}\cK_0^2 \Pi\varphi \sd\sigma +\int_\Sigma \nabla_\Sigma \Pi \cdot \nabla_\Sigma \varphi \sd\sigma  = \int_{\Sigma} \partial_t f_2  \varphi\sd\sigma+ \mu\int_\Omega\nabla_\Sigma (f_2-\gamma(h_0)\cK_0 W) \cdot \nabla_\Sigma \varphi\sd\sigma\\\label{arma}
			&\quad +\int_\Sigma \mathbf{f}_1\cdot \nabla_\Sigma \varphi\sd\sigma +r(\bV,\varphi) - \int_\Sigma \tfrac{\gamma(h_0)\cK_0}{\gamma (\bar h)}\left(f_3-2\gamma(\ovh) \overline{\bV} \cdot \nabla_{\ovh} W+ \eps \Delta_{\ovh} W+\Delta_{\ovh} \cK\right)\varphi\sd\sigma
		\end{align}
		for all $\varphi \in H^2(\Sigma)$. Now let $\widetilde\Pi=G_0(\bV)\in H^1(\Sigma)$ be the unique solution to
		\begin{equation*}
			\int_\Sigma \tfrac{\gamma(h_0)^2}{\gamma(\bar h)}\cK_0^2 \widetilde\Pi\varphi \sd\sigma +\int_\Sigma \nabla_\Sigma \widetilde\Pi \cdot \nabla_\Sigma \varphi \sd\sigma  = r(\bV,\varphi)
		\end{equation*}
		for all $\varphi \in H^1(\Sigma)$. Then
		\begin{equation*}
			\|G_0(\bV)\|_{H^1}\leq C\|\bV\|_{H^1}
		\end{equation*}
		for some constant $C>0$ independent of $\eps\in (0,1)$. 
		Similarly, let $G_1(W,\cK)\in H^1(\Sigma)$ and $G_2(\mathbf f_1,f_2)\in H^1(\Sigma)$ be the solutions to the corresponding terms depending on $(W,\cK)$ and $(\mathbf f_1,f_2)$, respectively. Then
		\begin{align*}
			\|G_1(W, \cK)\|_{H^1}&\leq C\|(\eps \nabla_\Sigma W, \nabla_\Sigma \cK)\|_{L^2},\\
			\|G_2(\mathbf f_1, f_2)\|_{H^1}&\leq C\left(\|(\mathbf f_1, \nabla_\Sigma f_2)\|_{L^2} + \|\partial_t f_2\|_{H^{-1}} \right)
		\end{align*}
		for constants independent of $\eps\in (0,1)$. Then by construction
		\begin{equation*}
			\Pi = G_0(\bV)+ G_1(W, \cK)+ G_2(\mathbf f_1, f_2)
		\end{equation*}
		
		We can thus rewrite system \eqref{A1}-\eqref{A1-IV} as 
		\begin{align}
			\left(
			\begin{gathered}
				\pt \bV \\
				\pt W \\
				\pt \cK	
			\end{gathered}\right)+\mathbf A\left(
			\begin{gathered}
				\bV \\
				W \\
				\cK	
			\end{gathered}\right)
			&=\left(   \begin{gathered}
				\mathbf f_1-\nabla_\Sigma G_2(\mathbf f_1,f_3)\\
				\tfrac1{\gamma(\ovh)}f_3-\tfrac{\gamma({h}_0)}{\gamma(\ovh)} \cK_0 G_2(\mathbf f_1,f_3)\\
				\tfrac1{\gamma(\ovh)}f_4\end{gathered}\right),
			\label{A1a}\\\label{A1a-IV}
			({\bV},W,{\cK})|_{t=0} &= (\wtilde{\bV}_0,\wtilde{W}_0,\wtilde{\cK}_0) 
		\end{align}
		where 
		\begin{align}
			\mathbf A \begin{pmatrix}
				\bV \\
				W \\
				\cK	
			\end{pmatrix} := 
			\begin{pmatrix}
				- \mu L_\Sigma \bV + \nabla_\Sigma G_0(\bV)+  \nabla_\Sigma G_1(\cK,\bV) \\
				2 \overline{\bV} \cdot \nabla_{\ovh} W
				-\tfrac{\varepsilon}{\gamma(\ovh)} \Delta_{\bar h}  W- \tfrac1{\gamma(\ovh)} \Delta_{\bar{h}} \cK
				- \tfrac{\gamma({h}_0)}{\gamma(\ovh)} \cK_0G_0(\bV)- \tfrac{\gamma({h}_0)}{\gamma(\ovh)} \cK_0G_1(W,\cK) \\
				-\tfrac{\varepsilon}{\gamma(\ovh)} \Delta_{\bar h}  \cK + \tfrac1{\gamma(\ovh)}\Delta_{\bar{h}} W	
			\end{pmatrix}
		\end{align}
		satisfies
		\begin{align*}
			\left(\mathbf A\begin{pmatrix}
				\bV \\
				W \\
				\cK	
			\end{pmatrix},\begin{pmatrix}
				\bV \\
				W \\
				\cK	
			\end{pmatrix} \right)_{L^2(\Sigma)^{d+3}}\geq c_{0,\eps} \| (\bV,W, \cK)\|_{H^1}^2- c_{1,\eps} \| (\bV,W, \cK)\|_{L^2}^2
		\end{align*}
		for some $c_{0,\eps}, c_{1,\eps}>0$. Hence existence of a unique solution
		\begin{equation*}
			(\bV, W, \cK)\in H^1(0,T;\bH^1(\Sigma)\times H^1(\Sigma)^2)\cap H^2(0,T;\bH^{-1}(\Sigma)\times H^{-1}(\Sigma)^2) 
		\end{equation*}
		to \eqref{A1a}-\eqref{A1a-IV} follows from standard results on existence and regulary abstract parabolic evolution equations, cf.\  e.g., \cite{Wloka}.
		
		In order to obtain a solution to \eqref{A1} let $\Pi:=G_0(\bV)+G_1(W,\cK)+ G_2(\mathbf f_1,f_3)\in H^1(0,T,H^1_{(0)}(\Sigma))$. Then $\Pi$ solves \eqref{arma}. Now testing  \eqref{A1a}$_{1}$ with $\nabla_\Sigma \varphi$, using integration by parts and $\mathbf n_\Sigma \cdot (\partial_t \bV-\mu L_\Sigma \bV)= \mathbf n_\Sigma \cdot\mathbf f_1$ in same way as in the derivation of \eqref{arma} and using \eqref{arma}, yields that $\Div_\Sigma \bV+\gamma(h_0) \cK_0 W$ solves
		\begin{align*}
			\int_\Sigma\partial_t (\Div_\Sigma \bV+\gamma(h_0) \cK_0 W-f_2)\varphi\sd \sigma  +\mu\int_\Sigma \nabla_\Sigma (\Div_\Sigma \bV+\gamma(h_0) \cK_0 W- f_2)\cdot \nabla_\Sigma \varphi \sd\sigma= 0
		\end{align*}
		for all $\varphi \in H^3(\Sigma)$.
		Choosing $\varphi = \Div_\Sigma \bV+\gamma(h_0) \cK_0 W-f_2$ and applying Gronwall's inequality together with  $f_2|_{t=0}= \Div_\Sigma \bV_0+\gamma(h_0)\cK_0 W_0 $ by the compatibility conditions \eqref{comp0}, we conclude
		\begin{equation*}
			\Div_\Sigma \bV+\gamma(h_0) \cK_0 W =f_2
		\end{equation*}
		and $(\bV,W,\cK)$ solves \eqref{A1}-\eqref{A1-IV}.
		To obtain higher-order regularity in space we use that
		\begin{equation*}
			\mathbf f_1-\nabla_\Sigma G_2(\mathbf f_1,f_3)\in L^2(0,T;\bH^2(\Sigma))\cap H^1(0,T;\bL^2(\Sigma)).
		\end{equation*}
		Using the second and third equation of \eqref{A1a} we obtain 
		\begin{equation}\label{eq:RegWKApproxSolution}
			W,\cK \in H^1(0,T;H^3(\Sigma))\cap H^2(0,T;H^1(\Sigma)) 
		\end{equation}
		for every $\eps \in (0,1)$ by standard parabolic regularity theory.
		Since $\nabla_\Sigma \Pi\in H^1(0,T;\bL^2(\Sigma))$, standard parabolic regularity yields $\bV \in H^1(0,T;\bH^2(\Sigma))$. Note that this holds true without further compatibility conditions since $\Sigma$ does not have a boundary. Now the equation for $\Pi_0=G_0(\bV)$ yields $G_0(\bV)\in H^1(0,T;H^2(\Sigma))$. 
		Thus $\nabla_\Sigma \Pi\in L^2(0,T;\bH^1(\Sigma))$ and $\bV \in L^2(0,T;\bH^3(\Sigma))$ by elliptic theory. Repeating these arguments once more, we obtain $\nabla_\Sigma \Pi_0,\nabla_\Sigma \Pi \in L^2(0,T;\bH^2(\Sigma))\cap H^1(0,T;\bL^2(\Sigma))$ and
		\begin{equation}
			\label{eq:VApproxSolution}
			\bV \in L^2(0,T;\bH^4(\Sigma))\cap H^2(0,T,\bL^2(\Sigma))  
		\end{equation}
		by parabolic theory. In particular, we derived
		$
		(\bV,\Pi,W,\cK) \in \prod_{i=1}^4\sX_T^i.  
		$
		Now that we have a unique solution to \eqref{A1}, we can use it to show the existence of a solution to \eqref{Aeq}. 
		\subsection{Existence of solutions and linear estimates for $\cF\in \sY_{T,\ell}$}
		We first prove the following result, concerning the case when the right-hand side enjoys low regularity: 
		\begin{theorem}
			\label{weakex}
			Let $T_0>0$, $T\in (0,T_0]$, $R'>0$ and $\ovv\in C([0,T];\mathbf{C}^1(\Sigma))$, $\ovh\in C([0,T];C^2(\Sigma))\cap\allowbreak C^1([0,T];C^1(\Sigma))$ with norms bounded by $R'$ and $h_0:=\ovh|_{t=0}$. Moreover, assume that $\sup_{t\in [0,T_0]}\|h(t)\|_{C^1}\leq 2\eps_0$, where $\eps_0>0$ is as in \eqref{h0}. Then for every
			$$
			\cF=(f_1,f_2,f_3,f_4,f_5,\wtilde{\bV}_0,\wtilde{W}_0,\wtilde{\cK}_0)\in \sY_{T,\ell}
			$$
			there exists a unique $\cX:=(\bV,\Pi,W,\cK,h)\in \sX_{T,\ell}$ such that 
			\begin{equation*}
				\tilde{\mathscr{A}}_{\ovv,\ovh,h_0}=\cF.
			\end{equation*}
			Moreover, it holds
			\begin{align}
				\norm{(\bV,\Pi,W,\cK,h)}_{\sX_{T,\ell}}\leq C(R',T_0)\norm{\cF}_{\sY_{T,\ell}}
				\label{semif1}
			\end{align}
			for $C(R',T_0)>0$ independent of $T$, $\cF$ and $\cX$.
		\end{theorem}
		
		\begin{proof}
			Let $\epsi\in (0,1)$ and $\cF_\epsi \in \sY_T$ such that $\cF_\epsi\to_{\epsi\to 0}\cF$ in $\sY_{T,\ell}$. Then for every $\epsi\in (0,1)$  we consider the approximated system \eqref{A1} with $\cF_\epsi$ instead of $\cF$. By the results of Section \ref{sec:approx} there is a unique solution $\cX_\epsi\in \sX_T$ for any $\varepsilon>0$.  We now perform estimates in $\sX_{T}$ that are uniform in $\epsi\in (0,1)$. Afterwards one can easily pass to the limit $\epsi\to 0$ to obtain a solution satisfying \eqref{semif1}. For simplicity we write $\cX$ and $\cF$ instead of $\cX_\epsi$ and $\cF_\epsi$ in the following.
			
			\smallskip
			
			\noindent
			\textbf{Pressure estimate.}
			Let us for the simplicity of notation define the operator $B(t)\colon H^{1}\Sig\to H^{-1}\Sig$ as 
			\begin{align*}
				\langle B(t)u,z\rangle_{H^{-1}(\Sigma),H^1(\Sigma)}:=\int_\Sigma \nabla_\Sigma u\cdot \nabla_\Sigma z\sd\sigma +\int_\Sigma {\cK_0^2}\tfrac{\gamma(h_0)^2}{\gamma(\ovh)}uz\sd\sigma,
			\end{align*}
			which is well defined and invertible. Indeed, notice that $B(t)$ induces a coercive bilinear form, since $\gamma^*\geq \gamma(h_0),\gamma(\ovh)\geq \gamma_*>0$ and, as already observed, we can assume without loss of generality that $\cK_0^2\geq \cK_*^2>0$ over a set $E\subset \Sigma$ of positive measure. Then, we have, by a generalized version of Poincaré's inequality (see, e.g., \cite[Theorem 10.9]{NovoFe}), that
			\begin{align}
				\norm{f}_{H^1}^2&\leq C\left(\norm{\nabla_\Sigma f}^2+\int_E \tfrac{\gamma(h_0)^2}{(\gamma_*)^2\cK_*^2}{\cK_0^2\tfrac{\gamma^*}{\gamma(\ovh)}}f^2\sd\sigma\right)
				\leq  C\left(\norm{\nabla_\Sigma f}^2+\int_\Sigma \tfrac{\cK_0^2\gamma(h_0)^2}{\gamma(\ovh)}f^2\sd\sigma\right) \label{estimatepi}
			\end{align}
			for some $C=C(\vert E\vert)>0$.
			As seen above $B(t)$ induces a coercive bilinear form. Hence  $B(t)_{|H^2(\Sigma)}\colon H^2(\Sigma)\to L^2(\Sigma)$ is invertible by the Lemma of Lax-Milgram und  elliptic regularity. Moveover, we have
			\begin{align}
				\norm{B^{-1}u}_{H^2}\leq C(R') \norm{u} \qquad \text{for all }u\in H^2(\Sigma)\label{PiA11}
			\end{align}
			since the $\|\ovh(t)\|_{C^2}$ is uniformly bounded by $R'$.
			
			Now we choose $\varphi = B^{-1}\Pi$ in \eqref{arma} and obtain
			\begin{align}\nonumber
				\norm{\Pi}^2 &\nonumber=\int_{\Sigma} \partial_t f_2  \varphi\sd\sigma+ \mu\int_\Omega\nabla_\Sigma (f_2-\gamma(h_0)\cK_0 W) \cdot \nabla_\Sigma B^{-1}\Pi\sd\sigma+\int_\Sigma \mathbf{f}_1\cdot \nabla_\Sigma B^{-1}\Pi\sd\sigma \\
				&\quad +r(\bV,B^{-1}\Pi)  - \int_\Sigma \tfrac{\gamma(h_0)\cK_0}{\gamma (\bar h)}\left(f_3-2\gamma(\ovh) \overline{\bV} \cdot \nabla_{\ovh} W+ \epsi \Delta_{\ovh} W+\Delta_{\ovh} \cK\right)B^{-1}\Pi\sd\sigma
				\label{PiAp1}
			\end{align}
			Now recalling that $\Delta_h$ is self-adjoint, the regularity of $\ovh$, as well as \eqref{PiA11}, it holds   
			\begin{align*}
				\left|\int_\Sigma \tfrac{\gamma(h_0)\cK_0}{\gamma(\ovh)}\Delta_{\ovh} \cK\ B^{-1}\Pi\sd\sigma\right|&=\left|\int_\Sigma  \cK\Delta_{\ovh}\left(\tfrac{\gamma(h_0)\cK_0}{\gamma(\ovh)}\ B^{-1}\Pi\right)\sd\sigma\right| 
				\leq C(R')\norm{ \cK}\norm{ \Pi},
			\end{align*}
			and, analogously,
			\begin{align*}
				\normmm{\epsi\int_\Sigma \tfrac{\gamma(h_0)\cK_0}{\gamma(\ovh)}\Delta_{\ovh}WB^{-1}\Pi\sd\sigma}+     \normmm{\mu\int_\Sigma \Delta_\Sigma\left({\cK_0}{\gamma(h_0)} W\right) B^{-1}\Pi\sd\sigma}\leq    C(R')\norm{ W}\norm{ \Pi}.
			\end{align*}
			Then we have, recalling the definition of $\nh$ and integrating by parts,
			\begin{align*}
				\int_\Sigma {2\cK_0}{\gamma(h_0)}\left(\ovv\cdot \nh W\right)\ B^{-1}\Pi\sd\sigma
				&=  -\int_\Sigma W \Div_\Sigma\left( B^{-1}\Pi{2\cK_0}{\gamma(h_0)}\bM(\ovh)\ovv\right)\sd\sigma\\
				&\quad +\int_\Sigma (B^{-1}\Pi) W {2\cK_0}{\gamma(h_0)}\bM(\ovh)\ovv\cdot\cK_\Sigma \bn_\Sigma\sd\sigma,
			\end{align*}
			so that, by standard estimates, using that $\ovv\in L^\infty(0,T;\mathbf{H}^1(\Sigma))$ is uniformly bounded by $R'$, as well as the regularity of $\ovh$   and \eqref{PiA11},
			\begin{align*}
				&\normmm{\int_\Sigma {2\cK_0}{\gamma(h_0)}\left(\ovv\cdot \nh W\right)\ B^{-1}\Pi\sd\sigma}\\&\qquad \leq 
				C(R')\norm{W}(1+\norm{\ovh}_{C^2})\norm{B^{-1}\Pi}_{H^2}\norm{\ovv}_{H^1}\leq C'(R')\norm{W}^2+\frac12\norm{\Pi}^2.
			\end{align*}
			Using integration by parts and \eqref{eq:rEstim2} we obtain
			\begin{align*}
				\left|r(\bv, B^{-1}\Pi)\right|&\leq C(R') \|\bV\|\|B^{-1}\Pi\|_{H^2}\leq C'(R') \|\bV\|\|\Pi\|,\\
				\left|\int_\Omega\nabla_\Sigma (f_2-\gamma(h_0)\cK_0 W) \cdot \nabla_\Sigma B^{-1}\Pi\sd\sigma\right|&\leq C(R')\|(f_2,W)\|\|B^{-1}\Pi\|_{H^2}\leq C'(R')\|(f_2,W)\|\|\Pi\|.
			\end{align*}
			As a consequence, collecting all the estimates above, we infer
			\begin{align}
				\norm{\Pi}\leq C(R')\left(\norm{f_1}_{H^{-1}}+\norm{\partial_t f_2}_{H^{-2}}+\norm{f_2}+\norm{\bV}+\norm{W}+\norm{\cK}\right),
				\label{realPi}
			\end{align}
			where $C(R')$ is independent of $\epsi \in (0,1)$, $t\in [0,T]$, and $T$.
			
			\medskip 
			
			\noindent
			\textbf{First energy estimate.} Let us now multiply \eqref{A1}$_1$ by $\bV$,  \eqref{A1}$_3$  by $W$, and \eqref{A1}$_4$ by $\cK$, and integrate over $\Sigma$ to obtain, recalling \eqref{self},
			\begin{align*}
				&\ddt\frac12\left(\norm{\bV}^2+\int_\Sigma\gamma(\ovh)(\normmm{W}^2+\normmm{\cK}^2)\sd\sigma\right)+\mu\norm{\nabla_\Sigma \bV}^2 +\epsi\int_\Sigma \gamma(\ovh)(|\nabla_{\ovh}W|^2+|\nabla_{\ovh}\cK|^2)\sd\sigma\\
				&
				\quad =\onehalf\int_\Sigma \pt\gamma(\ovh) (\normmm{W}^2+\normmm{\cK}^2)\sd\sigma-\int_\Sigma 2W\overline{\bV}\cdot \nabla_\ovh W\sd\sigma +(\mathbf{f}_1,\bV)+(f_2,\Pi)+(f_3,W)+(f_4,\cK),
			\end{align*}
			where we notice that we exploited the crucial simplification of the term $\int_\Sigma {\cK_0}{\gamma(h_0)}W\Pi\sd\sigma$, as well as we have used the fact that the operator $\Delta_{\ovh}$ is selfadjoint, and thus
			$$
			\int_\Sigma \Delta_{\ovh} \cK W\sd\sigma= \int_\Sigma \Delta_{\ovh} W \cK\sd\sigma.
			$$
			In the following, we often use that for $U\in H^1(\Sigma)$
			\begin{align}
				-\int_\Sigma 2U\overline{\bV}\cdot \nabla_\ovh U\sd\sigma &= -\int_\Sigma \cK_\Sigma U^2\bM(\ovh)\overline{\bV}\cdot \bn_\Sigma\sd\sigma +\int_\Sigma U^2\Div_\Sigma(\gamma(\ovh)\bM(\ovh)^\top\overline{\bV})\sd\sigma \nonumber\\
				& \leq C(R')\norm{U}^2,\label{eq:SkewTermEstimate} 
			\end{align}  
			where we have used integration by parts and exploited the fact that $\ovh \in L^\infty(0,T;C^2(\Sigma))$ and $\ovv\in L^\infty(0,T;\mathbf{C}^1(\Sigma))$ with norms uniformly bounded by $R'$. Here we use this estimate for $U=W$. Moreover, since also $\pt \ovh\in L^\infty(0,T;C^1(\Sigma))$, it holds 
			$$
			\onehalf\int_\Sigma \pt\gamma(\ovh) (\normmm{W}^2+\normmm{\cK}^2)\sd\sigma\leq C(R') (\norm{W}^2+\norm{\cK}^2),
			$$
			so that,  we end up with  
			\begin{align}\nonumber
				&\ddt\frac12\left(\norm{\bV}^2+\int_\Sigma\gamma(\ovh)(\normmm{W}^2+\normmm{\cK}^2)\sd\sigma\right)+\mu\norm{\nabla_\Sigma \bV}^2
				\\\label{eq:FirstEstimate}&\quad \leq 
				C(R')(\norm{W}^2+\norm{\cK}^2)+(f_1,\bV)+(f_2,\Pi)+(f_3,W)+(f_4,\cK).
			\end{align}
			Now recalling \eqref{realPi}, applying Cauchy-Schwarz and Young's inequalities and Gronwall's Lemma, we obtain
			\begin{align}
				&\norm{(\bV,W,\cK)}_{L^\infty(0,T;L^2)}^2+\|\nabla_\Sigma \bV\|_{L^2(0,T;L^2)}^2\nonumber\\\nonumber
				&\quad\leq C_0 \exp(C(R')T_0)\left(\|(\wtilde{\bV}_0,\wtilde W_0,\wtilde \cK_0)\|^2+\norm{\mathbf{f}_1}_{L^2(0,T;H^{-1})}^2+ \norm{f_2}_{L^2(0,T;L^2)}^2\right.\\\nonumber
				&\qquad \left . + \norm{(f_3,f_4)}_{L^1(0,T;L^2)}\|(W,\cK)\|_{L^\infty(0,T;L^2)}+\norm{f_2}_{H^1(0,T;H^{-2})}^2\right)
			\end{align}
			and thus
			\begin{align}
				&\norm{(\bV,W,\cK)}_{L^\infty(0,T;L^2)}+\|\nabla_\Sigma \bV\|_{L^2(0,T;L^2)}
				\leq C_0 \exp(C(R')T_0)\norm{\cF}_{\sY_{T,\ell}},\label{E1}
			\end{align}
			for every $T\in (0,T_0]$, $\epsi\in (0,1)$ and $T_0>0$, where $C_0$ is independent of $\epsi, T, T_0, R$.
			We can now use all these estimates in \eqref{realPi} and deduce 
			\begin{align}
				&\norm{\Pi}_{L^\infty(0,T;L^2)}\leq C(R',T_0)\norm{\cF}_{\cY_{T,\ell}}.\label{pp1A}
			\end{align}
			for all $\epsi\in (0,1)$, $T\in (0,T_0]$.
			Note in conclusion that, using \eqref{A1} and exploiting also \eqref{pp1A}, 
			\begin{align}
				\norm{\pt W}_{L^2(0,T;H^{-2})}+\norm{\pt \cK}_{L^p(0,T;H^{-2})}\leq C(R',T_0)\norm{\cF}_{\sY_{T,\ell}}\label{reg1A}
			\end{align}
			for all $\epsi \in (0,1)$, $T\in (0,T_0]$. This is possible since $f_3\in L^2(0,T;H^{-2}(\Sigma))$, whereas we assumed $f_4\in L^p(0,T;H^{-2}(\Sigma))$. Of course, in dependence of $\epsi>0$, one could get better parabolic estimates for $W,\cK$, but here we are only interested in the ones independent of $\epsi$, as we will let $\epsi\to 0$. 
			Indeed, by passing now to the limit as $\epsi\to 0$ we obtain the existence of a solution $(\bV,\cK,W)$ to \eqref{A1}$_1$-\eqref{A1}$_4$ such that \eqref{E1}, \eqref{pp1A}, and \eqref{reg1A} hold.

                        Uniqueness can be shown by the same testing procedure and Gronwall's inquality as before with zero initial data and $(\mathbf{f}_1, f_2,f_3,f_4)=0$.
			\medskip
			
			\noindent
			\textbf{Estimates for $h$.} It remains to estimate $h$ solving \eqref{Aeq}$_5$, which is decoupled from the rest of the system. The equation reads 
			\begin{align}
				\bc(h_0,\nabla_\Sigma h_0):\nabla_\Sigma^2 h-D_{h,\nabla_\Sigma h}g(h_0,\nabla_\Sigma h_0)\cdot (h,\nabla_\Sigma h)-\lambda h=-{\cK}+f_5.
				\label{eqforh}
			\end{align}
			Let us first notice that the operator $\bc(h_0,\ns h_0):\nabla_\Sigma^2$ is a second order strongly elliptic differential operator (see, e.g. \cite{PS2016}), whereas $D_{h,\nabla_\Sigma h}g(h_0,\nabla_\Sigma h_0)\cdot (h,\nabla_\Sigma h)$ is a first order perturbation. Therefore, choosing $\lambda>0$ sufficiently large, the operator $\bc(h_0,\ns h_0):\nabla_\Sigma^2-D_{h,\nabla_\Sigma h}g(h_0,\nabla_\Sigma h_0)\cdot (h,\nabla_\Sigma h)+\lambda h$ is invertible and \eqref{eq:elliptic-W-tW} below has a unique solution for any $h\in C^1(\Sigma)$ with $\|h\|_{C^1}\leq 2\eps_0$. Thus there exists $h$ solving \eqref{eqforh}. Moreover, $\partial_t h$ solved \eqref{eqforh} with $-\partial_t\cK+\partial_t f_5$ as right-hand side. Hence, by elliptic regularity and using \eqref{E1}, \eqref{pp1A}, \eqref{reg1A},
			\begin{align}
				\norm{h}_{L^\infty(0,T;H^2)\cap W^{1,p}(0,T;L^2)}\leq C(R',T_0)\norm{\cF}_{\sY_{T,\ell}}\label{hestimate}
			\end{align}
			for all $T\in (0,T_0]$,
			thanks to the regularity $h_0\in H^4(\Sigma)\hookrightarrow C^2(\Sigma)$. 
			
			We have thus concluded, recalling the definition of $\sX_{T,\ell}$, that 
			\begin{align}
				\norm{(\bV,\Pi,W,\cK,h)}_{\sX_{T,\ell}}\leq C(R',T_0)\norm{\cF}_{\sY_{T,\ell}}
				\label{semif1f}
			\end{align}
			uniformly in $T\in (0,T_0]$.
			Note that the weak continuity properties of $W,\cK,h$ appearing in the definition of $\sX_{T,\ell}$ can be shown with the well known result (see, e.g., \cite{Strauss}) that, if $f\in L^\infty(0,T;X)\cap C_w([0,T];Y)$, with $X\hookrightarrow Y$, then $f\in C_w([0,T];X)$. Indeed, it holds $W\in H^{1}(0,T;H^{-2}\Sig))\hookrightarrow C([0,T];H^{-2}\Sig)$, which, together with $W\in L^\infty(0,T;L^2\Sig))$ entails $W\in C_w([0,T];L^2\Sig)$. In a similar way we argue for $\cK,h$.
		\end{proof}
		\subsection{Existence of solutions and linear estimates for $\cF\in \sY_{T}$}
		We now concentrate on the case when the right-hand side is more regular, namely we have the following result.
		\begin{theorem}
			\label{strongex}
			Let $T_0>0$, $T\in (0,T_0]$, $R,R'>0$, and $\overline \cX\in\mathcal M^T_{R,R'}$, with $\norm{\overline h}_{C^1([0,T_0];C^1)}\leq 2\varepsilon_0$. 
			Then for every
			$$
			\cF=(f_1,f_2,f_3,f_4,f_5,{\bV}_0,{W}_0,{\cK}_0)\in \sY_{T}
			$$  there exists a unique $\cX:=(\bV,\Pi,W,\cK,h)\in \sX_{T}$ such that 
			\begin{equation*}
				\mathscr{A}_{\overline\cX}(\cX)=\tilde{\mathscr{A}}_{\ovv,\ovh,h_0}(\cX)=\cF.
			\end{equation*}
			Moreover, there are $\widetilde C_0(R',T_0), C(R,T_0)$ (independent of $\ovv$, $\ovh$, $h_0$, $\cF$, $\cX$) such that
			\begin{align}
				\norm{(\bV,\Pi,W,\cK,h)}_{\sX_{T}}\leq \wtilde C_0(R',T_0)\exp(C(R,T_0)\sqrt{T})\norm{\cF}_{\sY_{T}},
				\label{fin01}
			\end{align}
			for all $T\in (0,T_0]$.
		\end{theorem}
		\begin{proof}  
			Since $\cF\in \sY_T$, we can consider again the approximated system \eqref{A1}, for which we know (see Section \ref{sec:approx}) the existence and uniqueness of a solution $\cX\in \sX_{T}$, which even satisfies \eqref{eq:RegWKApproxSolution}-\eqref{eq:VApproxSolution}.
			
			\smallskip
			
			\noindent
			\textbf{First energy estimate.} The first estimate we need is exactly as in \eqref{E1}-\eqref{reg1A}. We thus refer to these results without rewriting.
			
			\smallskip
			
			\noindent 
			\textbf{Second energy estimate.} We now aim at studying further regularity for the time derivatives. To this end, we take the time derivative of \eqref{A1}$_1$, \eqref{A1}$_3$, \eqref{A1}$_4$, multiply each equation by $\pt\bV$, $\pt W$, $\pt \cK$, respectively, and sum up the results, obtaining 
			\begin{align}
				\nonumber&\frac12\ddt\left(\norm{\pt\bV}^2+\int_\Sigma{{\gamma(\ovh)}}(\normmm{\pt W}^2+\normmm{\pt \cK}^2)\sd\sigma\right)+ \mu\norm{\pt \nabla_\Sigma\bV}^2\sd\sigma -\epsi \int_\Sigma \pt\Delta_{\ovh}W\pt W\sd\sigma\\&\nonumber
				\qquad -\epsi \int_\Sigma \pt\Delta_{\ovh}\cK\pt \cK\sd\sigma+\int_\Sigma 2\pt(\gamma(\ovh)\overline{\bV}\cdot \nabla_{\ovh} W)\pt W\sd\sigma-\int_\Sigma \pt\Delta_{\ovh}\cK\pt W\sd\sigma+\int_\Sigma \pt\Delta_{\ovh}W\pt \cK\sd\sigma\\
				&\quad =\langle \pt f_1,\pt \bV\rangle +(\pt f_3,\pt W)+(\pt f_4,\pt \cK)-\frac12\int_\Sigma \left(\pt \gamma(\ovh)\right)(\normmm{\pt W}^2+\normmm{\pt\cK}^2)\sd\sigma,\label{ess1}
			\end{align}
			where again we have simplified the crucial cross term $\int_\Sigma {\cK_0}{\gamma(h_0)}\pt \Pi\pt W\sd\sigma$, appearing from \eqref{A1}$_1$ and \eqref{A1}$_3$.
			Now we have 
			\begin{align*}
				&\int_\Sigma 2\pt(\gamma(\ovh)\overline{\bV}\cdot \nabla_\ovh W)\pt W\sd\sigma\\&
				\quad = \int_\Sigma 2\pt(\gamma(\ovh)\overline{\bV}\cdot \bM(\ovh))\nabla_\Sigma W\pt W\sd\sigma +\int_\Sigma {2}{\gamma(\ovh)}\overline{\bV}\cdot (\nabla_\ovh \pt W)\pt W\sd\sigma  \\&
				\quad \leq 
				C(R',T_0)\left(\norm{\pt W}^2+\norm{\Delta_\Sigma W}^2+\norm{W}^2\right)
			\end{align*}
			where we have used \eqref{eq:SkewTermEstimate},
			again thanks to the regularity of $\ovh,\overline{\bV}$. In particular, recalling that $\pt \overline{V}\in L^\infty(0,T;\bL^4(\Sigma))$ is bounded by $R'$, we obtain the estimate
			\begin{align*}
				&\int_\Sigma 2\gamma(\ovh)\pt\overline{\bV}\cdot \nabla_\ovh W\pt W\sd\sigma
				\leq C(R')\norm{\pt\overline{\bV}}_{L^\infty(0,T;L^4)}\norm{\nabla_\Sigma W}_{L^4}\norm{\pt W}\\&
				\quad \leq C(R')\left(\norm{\Delta_\Sigma W}+\norm{W}\right)\norm{\pt W}\leq C(R,T_0)\left(\norm{\Delta_\Sigma W}+\norm{\sF}_{\sY_T}\norm{\pt W}\right)
			\end{align*}
			for all $T\in (0,T_0]$, also using \eqref{E1}. Then, observe that we have, for any $f,g\in H^2(\Sigma)$, since $\Delta_{\ovh}$ is self adjoint,
			\begin{align*}
				&\int_\Sigma \pt \Delta_{\ovh} f \pt g\sd\sigma=\int_\Sigma  \left(\Delta_{\ovh} \pt f \pt g+ (H(t,\ovh)\nabla_\Sigma^2 f )g\right)\sd\sigma\\&
				\quad =\int_\Sigma   \left(\pt f \pt \Delta_{\ovh} g+ (H(t,\ovh)\nabla_\Sigma^2 f) g- (H(t,\ovh)\nabla_\Sigma^2 g) f\right)\sd\sigma,
			\end{align*}
			where $H(t,\ovh)\nabla_\Sigma^2 f$ is a linear function in $\nabla_\Sigma ^2 f$, depending on $\ovh ,\partial_t \ovh $ up to their second spatial derivative (namely, the dependence on the second derivatives is linear), recalling \eqref{eq:Delta_h}. Therefore, we deduce, using \eqref{self}, 
			\begin{align*}
				&-\epsi \int_\Sigma \pt\Delta_{\ovh}W\pt W\sd\sigma-\epsi\int_\Sigma \pt\Delta_{\ovh}\cK\pt \cK\sd\sigma=\epsi\int_\Sigma {\gamma(\ovh)}\normmm{\nabla_{\ovh}\pt W}^2\sd\sigma\\&\qquad +\epsi\int_\Sigma {\gamma(\ovh)}\normmm{\nabla_{\ovh}\pt \cK}^2\sd\sigma -\epsi\int_\Sigma (H(t,\ovh)\nabla_\Sigma^2 W)\ W\sd\sigma-\epsi\int_\Sigma (H(t,\ovh)\nabla_\Sigma^2 \cK)\ \cK\sd\sigma,  
			\end{align*}
			and, by Cauchy-Schwarz inequality,
			\begin{align*}
				& \normmm{\epsi\int_\Sigma (H(t,\ovh)\nabla_\Sigma^2 W)\ W\sd\sigma+\epsi\int_\Sigma (H(t,\ovh)\nabla_\Sigma^2 \cK)\ \cK\sd\sigma}\\&
				\quad \leq
				C(R')\norm{(\ovh,\pt \ovh)}_{L^\infty(0,T; W^{2,4})}\left(\norm{\nabla_\Sigma ^2W}\norm{W}_{L^4}+ \norm{\nabla_\Sigma ^2\cK}\norm{\cK}_{L^4}\right)\\&
				\quad		\leq C(R',T_0)\left(\norm{\Delta_\Sigma W}^2+\norm{\Delta_\Sigma \cK}^2+   \norm{\cF}_{\sY_T}^2\right)
			\end{align*}
			for all $T\in (0,T_0]$
			by standard embeddings, recalling \eqref{E1}. Analogously, we obtain
			\begin{align*}
				&  -\int_\Sigma \pt\Delta_{\ovh}\cK\pt W\sd\sigma+\int_\Sigma \pt\Delta_{\ovh}W\pt \cK\sd\sigma=\int_\Sigma \left( (H(t,\ovh)\nabla_\Sigma^2 \cK) W- (H(t,\ovh)\nabla_\Sigma^2 W) \cK\right)\sd\sigma\\&
				\qquad\leq 
				C(R')\norm{(\ovh,\pt \ovh)}_{L^\infty(0,T;W^{2,4})}\left(\norm{\nabla_\Sigma ^2W}\norm{\cK}_{L^4}+ \norm{\nabla_\Sigma ^2\cK}\norm{W}_{L^4}\right)\\&
				\qquad		\leq C(R',T_0)(\norm{\Delta_\Sigma W}^2+\norm{\Delta_\Sigma \cK}^2+\norm{\cF}_{\sY_T}^2).
			\end{align*}
			In conclusion, by the regularity of $\ovh$,
			$$
			\left|\int_\Sigma \left(\pt \gamma(\ovh)\right)(\normmm{\pt W}^2+\normmm{\pt\cK}^2)\sd\sigma\right|\leq C(R')(\norm{\pt W}^2+\norm{\pt \cK}^2).
			$$
			To sum up, by applying also Cauchy-Schwartz and Young's inequalities, we obtain 
			\begin{align}\nonumber
				&\frac12\ddt\left(\norm{\pt\bV}^2+\int_\Sigma{{\gamma(\ovh)}}\normmm{\pt W}^2\sd\sigma+\int_\Sigma{{\gamma(\ovh)}}\normmm{\pt \cK}^2\sd\sigma\right)\\&
				\qquad + \frac{\mu}2\norm{\pt \nabla_\Sigma\bV}^2+\epsi\int_\Sigma {\gamma(\ovh)}\normmm{\nabla_{\ovh}\pt W}^2\sd\sigma+\epsi\int_\Sigma {\gamma(\ovh)}\normmm{\nabla_{\ovh}\pt \cK}^2\sd\sigma				\label{intermediate}\\&
				\quad	\leq C(R')\left(\norm{\pt W}^2+\norm{\pt \cK}^2\right)+\|(f_3,f_4)\|\|(\partial_t W,\partial_t K)\|+C(R',T_0)\left(\norm{\cF}_{\sY_T}^2+\norm{\Delta_\Sigma W}^2+\norm{\Delta_\Sigma \cK}^2\right),
\nonumber
			\end{align}
			where we have also used 
			\begin{align*}
				\langle \pt f_1,\pt \bV\rangle\leq \norm{\pt f_1}_{H^{-1}}\left(\norm{\pt\bV}+\norm{\ns\pt\bV}\right).
			\end{align*}
			It is now clear that to close this estimate we are forced to find an estimate on the $H^2$ norms of $W,\cK$.
			To this end, we use that $(\bV,\Pi)$ solve \eqref{eq:Stokes1}-\eqref{eq:Stokes2} with $\mathbf{f}=\mathbf{f}_1-\pt \bV$, $g= -\cK_0\gamma(h_0)W+ f_2$. Therefore \eqref{eq:H2Stokes} yields
			\begin{align}
				\nonumber&\norm{\bV}_{\bH^2}+\norm{\Pi-\tfrac1{\normmm{\Sigma}}\int_\Sigma \Pi\sd\sigma}_{H^1}
				 \leq C\left(\norm{\pt\bV}+\norm{f_1}+\norm{W}_{H^1}+\norm{f_2}_{H^1}\right)\\&
				\quad \leq C(R',T_0)\left(\norm{\pt\bV}+\norm{f_1}+\norm{f_2}_{H^1}+\norm{\Delta_\Sigma W}^\frac12\norm{\cF}_{\sY_T}^\onehalf+\norm{\cF}_{\sY_T}\right),
				\label{essentialA1}
			\end{align}
			using \eqref{E1} again. Putting together this estimate with \eqref{pp1A}, we infer that 
			\begin{align}
				\norm{\bV}_{\bH^2}+\norm{\Pi}_{H^1}
				&\leq C(R',T_0)\big(\norm{\pt\bV}+\norm{f_1}+\norm{f_2}_{H^1}
				+\norm{\Delta_\Sigma W}^\frac12\norm{\cF}_{\sY_T}^\onehalf+\norm{\cF}_{\sY_T}\big).
				\label{essentialA}
			\end{align}
			Therefore, by comparison in \eqref{A1}$_3$ and \eqref{A1}$_4$ we immediately obtain, recalling the regularity of $\ovh$, and the boundedness of $\overline{\bV}\in L^\infty(0,T;\mathbf{C}^1(\Sigma)))$, 
			and by Young's inequality, 
			\begin{align}
                          \nonumber  &\norm{(\Delta_\Sigma W,\Delta_\Sigma \cK)}\\&\quad \leq \nonumber C(R')\left(\epsi\norm{(\Delta_\Sigma W,\Delta_\Sigma \cK)}
                          +\norm{(\pt W,\pt \cK,\Pi)}+\norm{{2}{\gamma(\ovh)} \overline{\bV} \cdot \nabla_\ovh W}+\norm{(f_3,f_4)}\right)
                          \\&\nonumber
                          \quad \leq C(R',T_0)\left(\epsi\norm{(\Delta_\Sigma W,\Delta_\Sigma \cK)}+\norm{(\pt W,\pt \cK,\pt\bV)}+\norm{f_1}+\norm{f_2}_{H^1}\right.\\
				&\nonumber\qquad\qquad\qquad\left.+\norm{\Delta_\Sigma W}^\frac12\norm{\cF}_{\sY_T}^\onehalf+\norm{\cF}_{\sY_T}\nonumber+\norm{\overline{\bV}}_{L^\infty(0,T;L^\infty)}\norm{\nabla_\Sigma W}+\norm{(f_3,f_4)}\right)\\
				&\quad
				\leq C(R',T_0)\left(\norm{(\pt \bV,\pt W,\pt \cK)}+\norm{\cF}_{\sY_T}\right)+\frac 1 2\norm{(\Delta_\Sigma W,\Delta_\Sigma \cK)}
				\label{WW}
			\end{align}
			after choosing $\epsi>0$ sufficiently small.
			Here we have used   $\norm{f}_{H^2}\leq C(R)\left(\norm{f}+\norm{\Delta_{\ovh} f}\right)$, which follows from the regularity of $\ovh$ and elliptic regularity. 
			By adding this inequality, elevated to the square, to \eqref{intermediate}, we finally infer 
			\begin{align}
				&\frac12\ddt\left(\norm{\pt\bV}^2+\int_\Sigma\gamma(\ovh)(\normmm{\pt W}^2+\normmm{\pt \cK}^2)\sd\sigma\right)+ \mu\norm{\pt \nabla_\Sigma\bV}^2\nonumber\\&
				\quad \leq C(R')\left(\norm{\pt \bV}^2+\norm{\pt W}^2+\norm{\pt \cK}^2+\|(f_3,f_4)\|\|(\partial_t W,\partial_t K)\|\right)+C(R',T_0)\norm{\cF}_{\sY_T}^2
				\label{intermediate1}
			\end{align}
			Observe now that, considering \eqref{A1} for $t=0$, we have
			\begin{align}
				\nonumber
				\pt\bV(0)&= \mathbf{f}_1(0) + \mu \LSigma \bV_0 -\nabla_\Sigma \Pi(0),\\\nonumber 
				\nonumber
				\gamma(h_0)\pt W(0)&=f_3|_{t=0}-2\gamma(h_0)\overline\bV \cdot \nabla_\Sigma \widetilde{W}_0+\epsi\Delta_{h_0}\widetilde{W}_0+\Delta_{h_0}\widetilde{\cK}_0+ \gamma(h_0) \Pi_0\widetilde{W}_0,\\
				\gamma(h_0)\pt \cK(0)&=f_4|_{t=0}-\Delta_{h_0} \widetilde{W}_0+\epsi
				\Delta_{h_0}\wtilde{\cK}_0.\label{Piend}
			\end{align} 
			Therefore, by Gronwall's Lemma and Young's inequality, we deduce, from the regularity of the initial data and \eqref{essentialA} for $t=0$, 
			\begin{align}
				&\norm{(\pt\bV,\pt W,\pt \cK)}_{L^\infty(0,T;L^2)}+\norm{\pt\bV}_{L^2(0,T;H^1)}+\norm{(W,\cK)}_{L^2(0,T;H^2)}
				\leq C(R',T_0)\norm{\cF}_{\sY_T}. 
				\label{E2}
			\end{align}
			
			From this estimate we can easily obtain by interpolation
			\begin{align}
				\norm{(W,\cK)}_{L^\infty(0,T_0;H^1)}\leq C(R',T_0)\norm{\cF}_{\sY_T}
				\label{interp},
			\end{align} which gives, recalling \eqref{pp1A} and \eqref{essentialA},
			\begin{align}
				\norm{\bV}_{L^\infty(0,T;H^2)}+\norm{\Pi}_{L^\infty(0,T;H^1)}\leq C(R',T_0)\norm{\cF}_{\sY_T}.
				\label{linftypi}
			\end{align}
			In conclusion, we can pass to the limit $\eps\to 0$ in \eqref{WW}, and infer, by \eqref{E2} and \eqref{linftypi}, that 
			\begin{align}
				\norm{(W,\cK)}_{L^\infty(0,T;H^2)}\leq C(R',T_0)\norm{\cF}_{\sY_T}.
				\label{WW2}
			\end{align}
			
			\smallskip
			
			\noindent
			\textbf{Third estimate.}  To continue with the estimates, we aim at studying $\pt\nabla_\Sigma \bV,\ \pt\nabla_{\ovh} W,\ \pt\nabla_{\ovh}\cK$, where we recall $\nabla_{\ovh}:=\bM(\ovh)\nabla_\Sigma$. Note that, since the matrix $\bM(\ovh):=\bP_h M_0(\ovh)$ is positive definite on $T\Sigma$, we can deduce the following equivalence
			\begin{align}
				C\norm{\ptns f}\leq \norm{\nabla_{\ovh} \pt f}\leq C'\norm{\ptns f}\quad \text{for all }f\in H^1(\Sigma),\label{equivalence}
			\end{align}
			since $\|\ovh(t)\|_{C^1}\leq \eps_0$.

			We thus take $\pt\nabla_\Sigma$ of \eqref{A1}$_1$. Also, we take $\pt$ of \eqref{A1}$_3$ and \eqref{A1}$_4$, test each one with $\pt\nabla_\Sigma \bV$, $\tfrac1{\gamma(\ovh)}\Delta_{\ovh}\pt W$, $\tfrac1{\gamma(\ovh)}\Delta_{\ovh}\pt \cK$, respectively, and sum the result. Note that we have
			\begin{align*}
				&\int_\Sigma \tfrac1{\gamma(\ovh)}\pt\left(\gamma(\ovh)\pt W\right) \Delta_{\ovh}\pt W\sd\sigma =\int_\Sigma \tfrac1{\gamma(\ovh)}\pt {\gamma(\ovh)}\pt W\Delta_{\ovh}\pt W\sd\sigma+\int_\Sigma \ptt W \Delta_{\ovh} \pt \nonumber W\sd\sigma\\\nonumber
				&\quad=\int_\Sigma \tfrac1{\gamma(\ovh)}\nh \left(\gamma(\ovh) \left(\pt {\gamma(\ovh)}\right)\pt W\right)\cdot \nh \pt W\sd\sigma+\int_\Sigma {\gamma(\ovh)}\nh \ptt W\cdot \nh \pt W\sd\sigma\\\nonumber
				& \qquad -\int_\Sigma {\gamma(\ovh)}\pt\bM(\ovh)\ns \pt W\cdot \nh \pt W\sd\sigma,
			\end{align*}
			as well as
			\begin{align*}
				\int_\Sigma {\gamma(\ovh)}\pt \nh\pt W\cdot \nh\pt W\sd\sigma =\onehalf \ddt  \norm{{\sqrt {\gamma(\ovh)}}\nh \pt W}^2\sd\sigma-\onehalf \int_\Sigma \pt{ {\gamma(\ovh)}}\normmm{\nh\pt W}^2\sd\sigma,
			\end{align*}
			and analogously for $\cK$. 
			We thus obtain, recalling \eqref{self}, 
			\begin{align}
				\nonumber &\frac12\ddt\left(\norm{\ptns\bV}^2+\int_\Sigma \gamma(\ovh)(|\nh\pt W|^2+|\nh\pt \cK|^2)\sd\sigma\right)+\mu\norm{L_\Sigma \bV}^2\\
				&\nonumber\quad
				+\int_\Sigma \nabla_\Sigma(\nabla_\Sigma \pt\Pi):\nabla_\Sigma \pt\bV\sd\sigma+\int_\Sigma \tfrac1{\gamma(\ovh)}\pt\left(\tfrac{\gamma(h_0)\cK_0}{\gamma(\ovh)}\Pi\right)\Delta_{\ovh}\pt W\sd\sigma\\&\nonumber
				\quad+\int_\Sigma \tfrac1{\gamma(\ovh)}\pt\left({2}{\gamma(\ovh)}\overline{\bV}\cdot \nabla_\ovh W\right) \Delta_{\ovh}\pt W\sd\sigma
				-\int_\Sigma \tfrac1{\gamma(\ovh)}\pt \Delta_{\ovh} \cK\Delta_{\ovh}\pt W\sd\sigma\\\nonumber
				&\quad
				+\int_\Sigma \tfrac1{\gamma(\ovh)}\pt\Delta_{\ovh} W\cdot \Delta_{\ovh}\pt \cK\sd\sigma+\epsi\int_\Sigma \tfrac1{\gamma(\ovh)}\pt \Delta_{\ovh} \cK\Delta_{\ovh}\pt \cK\sd\sigma+\epsi
				\int_\Sigma \tfrac1{\gamma(\ovh)}\pt\Delta_{\ovh} W\cdot \Delta_{\ovh}\pt W\sd\sigma\\&\nonumber
				=(\tfrac1{\gamma(\ovh)}\pt f_3,\Delta_{\ovh}\pt W)+(\tfrac1{\gamma(\ovh)}\pt f_4,\Delta_{\ovh}\pt \cK)
				+\onehalf \int_\Sigma \pt{ {\gamma(\ovh)}}(\norm{\nh\pt W}^2+ \norm{\nh\pt \cK}^2)\sd\sigma\nonumber\\&
				\quad-\int_\Sigma \gamma(\ovh)\nh \left(\gamma(\ovh) \pt {\gamma(\ovh)}\pt W\right)\cdot \nh \pt W\sd\sigma-\int_\Sigma \gamma(\ovh)\nh \left(\gamma(\ovh) \pt {\gamma(\ovh)}\pt \cK\right)\cdot \nh \pt \cK\sd\sigma\nonumber\\&\quad +\int_\Sigma {\gamma(\ovh)}\pt\bM(\ovh)(\ns \pt W\cdot \nh \pt W+\ns \pt \cK\cdot \nh \pt \cK)\sd\sigma+(\ptns f_1,\ptns \bV).\label{ppa}
			\end{align}
			Now, we begin observing that, after integration by parts and exploiting \eqref{A1}$_2$, 
			\begin{align*}
				&\int_\Sigma \nabla_\Sigma(\nabla_\Sigma \pt\Pi):\nabla_\Sigma \pt\bV\sd\sigma
				=-\int_\Sigma \ns\Delta_\Sigma\pt\Pi\cdot \pt\bV\sd\sigma
				-\int_\Sigma [\nabla_\Sigma,\Delta_\Sigma]\pt\Pi\cdot \pt\bV\sd\sigma
				\\&
				\quad = -\int_\Sigma \nabla_\Sigma\pt\Pi \cdot \ns\Div_\Sigma \pt\bV\sd\sigma-\int_\Sigma [\nabla_\Sigma,\Delta_\Sigma]\pt\Pi\cdot \pt\bV\sd\sigma\\&
				\quad =-\int_\Sigma \ns\pt\Pi\cdot  \ns\left({\cK_0}{\gamma(h_0)}\right)\pt W\sd\sigma+\int_\Sigma \ns\pt\Pi\cdot  \ns \pt f_2\sd\sigma\\&\qquad
				-\int_\Sigma \ns\pt\Pi\cdot  {\cK_0}{\gamma(h_0)}\ns\pt W\sd\sigma-\int_\Sigma [\nabla_\Sigma,\Delta_\Sigma]\pt\Pi\cdot \pt\bV\sd\sigma=:I_0,
			\end{align*}
			where $[\nabla_\Sigma, \Delta_\Sigma]=-[\Delta_\Sigma,\ns]$ is again a second order differential operator. 
			Observe now that, by a standard interpolation, we have
			\begin{align*}
				&\int_\Sigma [\nabla_\Sigma,\Delta_\Sigma]\pt\Pi\cdot \pt\bV\sd\sigma\\&
				\quad =\int_\Sigma ([\Delta_\Sigma,\Div_\Sigma]\pt\bV)\pt\Pi\sd\sigma-
				\int_\Sigma  \pt\bV\cdot \Delta_\Sigma(\pt\Pi\cK_\Sigma \bn_\Sigma)\sd\sigma-\int_\Sigma \pt\bV \Delta_\Sigma \pt\Pi\cK_\Sigma \cdot\bn_\Sigma\sd\sigma\\&
				\quad =\int_\Sigma ([\Delta_\Sigma,\Div_\Sigma]\pt\bV)\pt\Pi\sd\sigma+\int_\Sigma  \ns\pt\bV: \ns(\pt\Pi\cK_\Sigma \bn_\Sigma)\sd\sigma+\int_\Sigma \ns(\pt\bV \cK_\Sigma \cdot\bn_\Sigma)\cdot \ns\pt\Pi\sd\sigma
				\\&\quad\leq C(R')(\norm{\pt\Pi}+\norm{\pt\nabla_\Sigma \Pi})(\norm{\nabla_\Sigma \pt \bV}+\norm{\pt\bV})\\&\quad
				\leq C(R',T_0)\left(\norm{\pt\Pi}+\norm{\pt\nabla_\Sigma \Pi}\right)\left(\norm{\nabla_\Sigma \pt \bV}+\norm{\cF}_{\sY_T}\right),
			\end{align*}
			recalling \eqref{E2}. Note that, to estimate the term $\int_\Sigma ([\Delta_\Sigma,\Div_\Sigma]\pt\bV)\pt\Pi\sd\sigma$ we have integrated by parts, since $[\Delta_\Sigma,\Div_\Sigma]$ is a second order differential operator. Then, by Cauchy-Schwarz and Young's inequalities, and \eqref{estimatepi}, we can estimate $I_0$ as 
			\begin{align*}
				I_0
				& \leq C(R',T_0,\omega)(\norm{\nabla_\Sigma \pt \bV}^2+
				\norm{\cF}_{\sY_T}^2+\norm{\ns\pt W}^2+\norm{\pt f_2}_{H^1}^2)\\
				& \quad +\omega\left(\norm{\pt\nabla_\Sigma \Pi}^2+\int_\Sigma \tfrac{\gamma(h_0)^2\cK_0^2}{\gamma(\ovh)}\pt\Pi\sd\sigma\right),
			\end{align*}
			for some $\omega>0$ to be chosen later on. Here have used \eqref{E2} and have applied Poincaré's inequality \eqref{estimatepi} to $\pt\Pi$. Proceeding in the estimate of \eqref{ppa}, we have, by the regularity of $\ovh,\overline{\bV}$, and by integration by parts using \eqref{byparts}, 
			\begin{align*}
				& \int_\Sigma \tfrac1{\gamma(\ovh)}\pt\bigg({2}{\gamma(\ovh)}\overline{\bV}\cdot \nabla_\ovh W\bigg)\cdot \Delta_{\ovh}\pt W\sd\sigma\\&
				\quad= 2\int_\Sigma {\gamma(\ovh)}\nh\bigg(\tfrac{\pt\gamma(\ovh)}{\gamma(\ovh)}(\overline{\bV}\cdot \nh W+\pt\overline{\bV}\cdot \nh W+\overline{\bV}\cdot (\nh \pt W+\pt\bM(\ovh)\ns W)\bigg)\cdot \nh\pt W\sd\sigma
				\\&\quad
				=2\int_\Sigma {\gamma(\ovh)}\bigg(\nh\bigg(\tfrac{\pt\gamma(\ovh)}{\gamma(\ovh)}\bigg)\overline{\bV}\cdot \nh W+\tfrac{\pt\gamma(\ovh)}{\gamma(\ovh)} \nabla_\ovh\overline{\bV}^\top\nh W+ \tfrac{\pt\gamma(\ovh)}{\gamma(\ovh)}\nabla_\ovh(\nh W)^\top\overline{\bV}\bigg)\cdot \nh\pt W\sd\sigma\\&\qquad
				+2\int_\Sigma \bigg(\nabla_\ovh(\pt\overline{\bV})^\top \nh W+\nabla_\ovh(\nh W)^\top\pt\overline{\bV}\bigg)\cdot \nh\pt W\sd\sigma\\&\qquad
				+2\int_\Sigma {\gamma(\ovh)}\bigg(\nabla_\ovh\overline{\bV}^\top \nh \pt W+\nabla_\ovh(\nh \pt W)^\top\overline{\bV}\bigg)\cdot \nh\pt W\sd\sigma\\&\qquad
				+2\int_\Sigma{\gamma(\ovh)}\bigg(\nabla_\ovh\overline{\bV}^\top \pt\bM(\ovh)\ns W+\nabla_\ovh (\pt\bM(\ovh)\ns W)^\top\overline{\bV}\bigg)\cdot \nh\pt W\sd\sigma
				\\&\quad =:I_1+I_2+I_3+I_4.
			\end{align*}
			We now consider each of these terms separately. Let us start with $I_1$. First, recalling $\ovh\in L^\infty(0,T;H^4(\Sigma))\cap W^{1,\infty}(0,T;W^{2,4}(\Sigma))$ and $\overline{\bV}\in C([0,T];\mathbf{W}^{2,4}(\Sigma))\cap H^1(0,T;\mathbf{W}^{1,4}(\Sigma))$ are bounded by $R'$,  it holds
			\begin{align*}
				\normmm{ I_1}&\leq C(R')\left(\norm{\pt \ovh}_{W^{2,4}}\norm{\ovv}_{L^\infty}\norm{\nabla_\Sigma W}_{L^4}+\norm{\pt\ovh}_{W^{1,\infty}}\norm{\ovv}_{C^1}\norm{\nabla_\Sigma W}_{L^2}\right.\\&\quad \left.+\norm{\pt\ovh}_{W^{1,\infty}}\norm{\ovv}_{L^\infty}\norm{W}_{H^2}\right)\norm{\nh\pt W}\\&
				\leq C(R')(\norm{W}^2+\norm{\Delta_\Sigma W}^2+\norm{\nh\pt W}^2)\leq C(R')\norm{\nh\pt W}^2+C(R',T_0)\norm{\cF}_{\sY_T}^2,
			\end{align*}
			recalling \eqref{WW2}. For $I_2$, by the embedding $\mathbf{W}^{1,4}(\Sigma)\hookrightarrow \bL^\infty(\Sigma)$ for $\pt\ovv$ and $\|f\|_{L^4}\leq C\|f\|_{H^1}^{\frac12}\|f\|_{L^2}^{\frac12}$, we obtain
			\begin{align*}
				\normmm{I_2}&\leq C(R')\norm{\ovh}_{W^{1,\infty}}\left(\norm{\nabla_\Sigma \pt\ovv}_{L^4}\norm{\nabla_\Sigma W}_{L^4}+\norm{\pt \ovv}_{L^\infty}\norm{ W}_{H^2}\right)\norm{\nh\pt W}\\&
				 \leq C(R')\left(\norm{W}_{H^2}^2+\|\partial_t \ovv\|_{H^2}\norm{\ptns W}^2\right)\\&
				 \leq C(R')\|\partial_t \ovv\|_{H^2}\norm{\ptns W}^2+C(R',T_0)(\norm{\cF}_{\sY_T}+\sqrt \epsi)^2,
			\end{align*}
			again by \eqref{WW2}.
			Concerning $I_3$, we need to carefully deal with the second summand. In particular, we can write, recalling \eqref{byparts},
			\begin{align*}
				&\int_\Sigma{2}{\gamma(\ovh)}\bM(\ovh)\ns(\nh \pt W)^\top\overline{\bV}\cdot \nh\pt W\sd\sigma\\&
				\quad =\int_\Sigma {2}{\gamma(\ovh)}\ovv\cdot\nh \vert \nh \pt W\vert^2\sd\sigma+\int_\Sigma {2}{\gamma(\ovh)}\ovv_k([\partial_h^i, \partial_h^k] \pt W)\partial_h^i \pt W\sd\sigma\\&
				\quad =-2\int_\Sigma \gamma(\ovh)\text{tr}(\nh\ovv)\normmm{\nh\pt W}^2\sd\sigma+2\int_\Sigma {\beta(\ovh)}{\gamma(\ovh)}\cK_\Sigma \normmm{\nh\pt W}^2\ovv\cdot (\bn_\Sigma-\ba(\ovh))\sd\sigma \\
				&\qquad +\int_\Sigma {2}{\gamma(\ovh)}\ovv_k([\partial_h^i, \partial_h^k] \pt W)\partial_h^i \pt W\sd\sigma,
			\end{align*}
			where we defined (Einstein summation convention) $\partial_h^k=(\nh\cdot )_k=\bM(\ovh)_{kj}\partial_j$.  
			Note that 
			\begin{align*}
				[\partial_h^i,\partial_h^k]=\partial_h^i\partial_h^k-\partial_h^k\partial_h^i=\bM(\ovh)_{ij}\partial_j\bM(\ovh)_{kl}\partial_l-\bM(\ovh)_{kl}\partial_l\bM(\ovh)_{ij}\partial_j+\bM(\ovh)_{ij}\bM(\ovh)_{kl}[\partial_l,\partial_j],
			\end{align*}
			where $[\partial_l,\partial_j]=\partial_j\partial_l-\partial_l\partial_j$ is a first order differential operator, and we can write
			\begin{align*}
				[\partial_h^i,\partial_h^k]f=G(\ovh, \nabla_\Sigma \ovh, \ns^2\ovh)\ns f,
			\end{align*}
			where $G$ is a linear operator with respect to $\ns f$.
			Therefore, also $[\partial_h^i,\partial_h^k]$ is a first order differential operator. Now we are ready to estimate $I_3$ as, recalling \eqref{equivalence} and the regularity of $\ovh,\ovv$, as well as the embedding $W^{1,4}(\Sigma)\hookrightarrow L^\infty(\Sigma)$ 
			\begin{align*}
				\normmm{I_3}&\leq C(R')\norm{\ovh}_{W^{1,\infty}}\norm{\ovv}_{W^{1,\infty}}\norm{\nh\pt W}^2 +C(R')\norm{\ovv}_{L^\infty}\norm{\ovh}_{W^{2,\infty}}\norm{\ns \pt W}^2\\&
				\leq C(R')\norm{\ovh}_{H^3}\norm{\ovv}_{W^{2,4}}\norm{\nh\pt W}^2
				+C(R')\norm{\ovv}_{H^2}\norm{\ovh}_{H^4}\norm{\ns \pt W}^2\\&
				\leq C(R')\norm{\nh\pt W}^2+C(R',T_0)\norm{\cF}_{\sY_T}^2,
			\end{align*}
			where in the last estimate we exploited \eqref{WW2}. In conclusion, we can estimate $I_4$ similarly to what done above, recalling \eqref{WW2}, as
			\begin{align*}
				\normmm{I_4}&\leq C(R')\norm{\ovh}_{W^{1,\infty}}\left(\norm{\ovv}_{W^{1,\infty}}\norm{\pt\ovh}_{W^{1,\infty}}\norm{\ns W}+\norm{\pt \ovh}_{W^{2,4}}\norm{\ns W}_{L^4}\norm{\ovv}_{L^\infty}\right.\\&\left.\quad+\norm{\pt \ovh}_{W^{1,\infty}}\norm{W}_{H^2}\norm{\ovv}_{L^\infty}\right)\norm{\nh\pt W}\\&
				\leq C(R')(\norm{W}^2_{H^2}+\norm{\nh\pt W}^2)
				\leq C(R')\norm{\nh\pt W}^2+C(R',T_0)\norm{\cF}_{\sY_T}.
			\end{align*}
			Let us now proceed in the estimation of \eqref{ppa}. We have 
			\begin{align*}
				\int_\Sigma \tfrac1{\gamma(\ovh)}\pt \Delta_{\ovh} \cK\Delta_{\ovh}\pt W\sd\sigma&=\int_\Sigma \tfrac1{\gamma(\ovh)}\Delta_{\ovh} \pt\cK\Delta_{\ovh}\pt W\sd\sigma+\int_\Sigma \tfrac1{\gamma(\ovh)} G_1(\nabla_\Sigma \cK,\nabla_\Sigma^2\cK)\Delta_{\ovh}\pt W\sd\sigma,\\
				\int_\Sigma \tfrac1{\gamma(\ovh)}\pt \Delta_{\ovh} W\Delta_{\ovh}\pt \cK\sd\sigma&=\int_\Sigma \tfrac1{\gamma(\ovh)}\Delta_{\ovh} \pt W\Delta_{\ovh}\pt \cK\sd\sigma+\int_\Sigma \tfrac1{\gamma(\ovh)} G_1(\nabla_\Sigma W,\nabla_\Sigma^2W)\Delta_{\ovh}\pt \cK\sd\sigma,\\
				\epsi\int_\Sigma \tfrac1{\gamma(\ovh)}\pt \Delta_{\ovh} W\Delta_{\ovh}\pt W\sd\sigma&=\epsi\int_\Sigma \tfrac1{\gamma(\ovh)}\normmm{\Delta_{\ovh} \pt W}^2\sd\sigma\sd\sigma+\epsi\int_\Sigma \tfrac1{\gamma(\ovh)} G_1(\nabla_\Sigma W,\nabla_\Sigma^2 W)\Delta_{\ovh}\pt W\sd\sigma,\\
				\epsi\int_\Sigma \tfrac1{\gamma(\ovh)}\pt \Delta_{\ovh} \cK\Delta_{\ovh}\pt \cK\sd\sigma&=\epsi\int_\Sigma \tfrac1{\gamma(\ovh)}\normmm{\Delta_{\ovh} \pt\cK}^2\sd\sigma+\epsi\int_\Sigma \tfrac1{\gamma(\ovh)} G_1(\nabla_\Sigma \cK,\nabla_\Sigma^2\cK)\Delta_{\ovh}\pt \cK\sd\sigma,
			\end{align*}
			where we set 
			\begin{align}
				\nonumber G_1(\nabla_\Sigma(\cdot),\nabla_\Sigma^2(\cdot))
				& \coloneqq 
				\pt\left({\gamma(\ovh)}\bM(\ovh)\right) : \nabla_\Sigma (\bM(\ovh) \nabla_\Sigma {(\cdot)}) \\&\quad+{\gamma(\ovh)}\bM(\ovh) : \pt(\nabla_\Sigma \bM(\ovh))\nabla_\Sigma {(\cdot)}+{\gamma(\ovh)}\bM(\ovh) : \pt\bM(\ovh) \nabla_\Sigma(\nabla_\Sigma {(\cdot)}).\label{G1}
			\end{align}
			Therefore, we have, integrating by parts with \eqref{self},
			\begin{align*}
				& -\int_\Sigma \tfrac1{\gamma(\ovh)}\pt \Delta_{\ovh} \cK\Delta_{\ovh}\pt W\sd\sigma+\int_\Sigma \tfrac1{\gamma(\ovh)}\pt\Delta_{\ovh} W\cdot \Delta_{\ovh}\pt \cK\sd\sigma\\&\quad =
				\int_\Sigma \tfrac1{\gamma(\ovh)} G_1(\nabla_\Sigma \cK,\nabla_\Sigma^2\cK)\Delta_{\ovh}\pt W\sd\sigma-\int_\Sigma \tfrac1{\gamma(\ovh)} G_1(\nabla_\Sigma W,\nabla_\Sigma^2W)\Delta_{\ovh}\pt \cK\sd\sigma\\&
				\quad =-\int_\Sigma {\gamma(\ovh)}\nh\left(\tfrac1{\gamma(\ovh)} G_1(\nabla_\Sigma \cK,\nabla_\Sigma^2\cK)\right)\cdot \nh\pt W\sd\sigma+\int_\Sigma {\gamma(\ovh)}\nabla_{\ovh}\left(\tfrac1{\gamma(\ovh)} G_1(\nabla_\Sigma W,\nabla_\Sigma^2W)\right)\cdot\nh\pt \cK\sd\sigma.
			\end{align*}
			Note now that, from the definition of $G_1$, it is immediate to have
			\begin{align*}
				&\norm{\nh{G_1(\nabla_\Sigma \cK,\nabla_\Sigma^2\cK)}}\\&\quad\leq
				\norm{\nh\left(\pt\left({\gamma(\ovh)}\bM(\ovh)\right) : \nabla_\Sigma ( \nabla_\ovh {\cK})\right)}+\norm{\nh\left({\gamma(\ovh)}\bM(\ovh) : \pt(\nabla_\Sigma \bM(\ovh))\nabla_\Sigma {\cK}\right)}\\&
				\qquad+\norm{\nh\left({\gamma(\ovh)}\bM(\ovh) : \pt\bM(\ovh) \nabla_\Sigma(\nabla_\Sigma {\cK})\right)}\\&
				\quad	\leq C(R')\norm{\pt \ovh }_{W^{2,4}}\norm{\ovh}_{H^4}\norm{\cK}_{H^3}\leq C(R')\norm{\cK}_{H^3},
			\end{align*}
			where we used the boundedness of $\ovh\in L^\infty(0,T;H^4\Sig)\cap W^{1,\infty}(0,T;W^{2,4}\Sig)$ by $R'$. Similarly, replacing $\cK$ by $W$, 
			\begin{align*}
				\norm{\nh{G_1(\nabla_\Sigma W,\nabla_\Sigma^2W)}}\leq C(R')\norm{W}_{H^3},
			\end{align*}
			so that 
			\begin{align*}
				& \normmm{\int_\Sigma \tfrac 1{\gamma(\ovh)}\pt \Delta_{\ovh} \cK\Delta_{\ovh}\pt W\sd\sigma-\int_\Sigma \tfrac 1{\gamma(\ovh)}\pt\Delta_{\ovh} W\cdot \Delta_{\ovh}\pt \cK\sd\sigma} \\&  \quad\leq C(R')\left(\norm{\nh{G_1(\nabla_\Sigma \cK,\nabla_\Sigma^2\cK)}}+\norm{\nh{G_1(\nabla_\Sigma W,\nabla_\Sigma^2W)}}\right)\norm{\nh\pt W}\\&
				\quad \leq C(R')\left(\norm{\nabla_h\pt W}^2+\norm{\nabla_h\pt \cK}^2+\norm{\cK}_{H^3}^2+\norm{W}_{H^3}\right),
			\end{align*}
			and, analogously, 
			\begin{align*}
				&\normmm{\epsi\int_\Sigma \tfrac 1{\gamma(\ovh)} G_1(\nabla_\Sigma W,\nabla_\Sigma^2 W)\Delta_{\ovh}\pt  W\sd\sigma+\epsi\int_\Sigma \tfrac 1{\gamma(\ovh)}G_1(\nabla_\Sigma \cK,\nabla_\Sigma^2\cK)\Delta_{\ovh}\pt \cK\sd\sigma}\\&\quad \leq \epsi C(R')\left(\norm{\nabla_h\pt W}^2+\norm{\nabla_h\pt \cK}^2+\norm{\cK}_{H^3}^2+\norm{W}_{H^3}\right).
			\end{align*}
			In conclusion, for the right-hand side of \eqref{ppa}, we easily infer, recalling \eqref{equivalence},
			\begin{align*}
				&\onehalf \int_\Sigma \pt{ {\gamma(\ovh)}}\normmm{\nh\pt W}^2\sd\sigma+\int_\Sigma \left(-\nh \left(\gamma(\ovh) \pt {\gamma(\ovh)}\pt W\right)+{\gamma(\ovh)}\pt\bM(\ovh)\ns \pt W\right)\cdot \nh \pt W\sd\sigma\\&
				\quad \leq C(R')\left(\norm{\pt \ovh}_{W^{1,\infty}}\norm{\nh\pt W}+\norm{\pt\ovh}_{W^{2,4}}\norm{\pt W}_{L^4}\right)\norm{\nh\pt W}
				\leq C(R')\norm{\nh\pt W}^2.
			\end{align*}
			The same holds for the corresponding terms in $\cK$, \textit{mutatis mutandis}. Then, by \eqref{self}, Cauchy-Schwarz and Young's inequalities, 
			\begin{align*}
				&(\ptns f_1,\ptns \bV)+(\gamma(\ovh)\pt f_3,\Delta_{\ovh}\pt W)+(\gamma(\ovh)\pt f_4,\Delta_{\ovh}\pt \cK)\\&
				\quad =(\ptns f_1,\ptns \bV)+(\gamma(\ovh)\nh\left(\gamma(\ovh)\pt f_3\right),\nh\pt W)+(\gamma(\ovh)\nh\left(\gamma(\ovh)\pt f_4\right),\nh\pt \cK)\\&
				\quad \leq C(R')\left(\norm{(\ptns \bV,\nabla_h\pt W,\nabla_h\pt \cK)}^2+\norm{(\pt f_1,\pt f_3,\pt f_4)}^2_{H^1}\right).
			\end{align*}
			Putting all the estimates together and using \eqref{ppa}, we are led to 
			\begin{align}
				\nonumber &\frac12\ddt\left(\norm{\ptns\bV}^2+\int_\Sigma\gamma(\ovh)\left(\norm{\nh\pt W}^2+\norm{\nh\pt \cK}^2\right)\sd\sigma\right)\\&\nonumber
				\qquad +\mu\norm{\Delta_\Sigma \pt\bV}^2+\epsi\int_\Sigma \tfrac{1} {\gamma(\ovh)}\left(\normmm{\Delta_{\ovh} \pt W}^2+\normmm{\Delta_{\ovh} \pt\cK}^2\right)\sd\sigma\\&
                          \quad \leq C(R',\omega)\left(\norm{\ptns \bV}^2+(1+\|\pt \ovv\|_{H^2})\norm{\nabla_h\pt W}^2+\norm{\nabla_h\pt \cK}^2+\norm{\pt f_2}_{H^1}^2\right)\nonumber\\
                                          &\qquad+C(R')\left(\norm{\pt f_1}^2_{H^1}+\norm{\pt f_3}_{H^1}\|\nabla_h \partial_t W\|+\norm{\pt f_4}_{H^1}\|\nabla_h \partial_t W\|\right)+C(R',T_0,\omega)\norm{\cF}_{\sY_T}^2\nonumber\\&\qquad
				+C_A(R',T_0)(\norm{\cK}_{H^3}^2+\norm{W}_{H^3}^2)+\omega\left(\norm{\ns\pt\Pi}^2+\int_\Sigma \tfrac{\gamma(h_0)^2\cK_0^2}{\gamma(\ovh)}\normmm{\pt\Pi}^2\right)\label{ppa2}
			\end{align}
			for some $\omega>0$. We denoted by $C_A$ a specific nonnegative constant which will appear again later on. In order to apply Gronwall's Lemma, we thus need to find controls on $\ns\pt \Pi$ and on the $H^3$-norms of $W,\cK$. To do so, we first observe that, by comparison, we deduce, recalling \eqref{E2}, \eqref{linftypi}, \eqref{WW2}, \eqref{equivalence}, and Agmon's inequality,
			\begin{align*}
				&\norm{ \Delta_{\ovh} W}_{H^1}+\norm{\Delta_{\ovh} \cK}_{H^1}\\&\quad\leq C\left(\norm{(\pt W,\pt\cK)}_{H^1}+\norm{2\ovv\cdot \nh W}_{H^1}
				+\norm{{\gamma(h_0)}\cK_0 \Pi}_{H^1}+\norm{(f_3.f_4)}_{H^1}+\epsi \norm{(\Delta_{\ovh} W,\Delta_{\ovh} \cK)}_{H^1}\right)
				\\&\quad
				\leq C(R',T_0)\bigg(\norm{\cF}_{\sY_T}+\norm{(\nh\pt W,\nh\pt K)}+\norm{\ovv}_{L^\infty}\norm{\nh W}_{H^1}+\norm{\ovv}_{H^1}\norm{\ns W}_{L^\infty}\\&\quad\qquad\qquad\qquad
				+\norm{{\cK_0}{\gamma(h_0)}}_{W^{1,\infty}}\norm{\Pi}_{H^1}+\norm{(f_3,f_4)}_{H^1}\bigg)+C\epsi \norm{(\Delta_{\ovh} W,\Delta_{\ovh} \cK)}_{H^1}\\&
				\quad \leq C(R',T_0)\bigg(\norm{\cF}_{\sY_T}+\norm{(\nh\pt W,\nh\pt K)}+\norm{\ovv}_{L^\infty}\norm{\nh W}_{H^1}\\&\qquad\qquad\qquad\quad+\norm{\ns W}^\frac12\norm{W}_{H^3}^\frac12+\norm{\Pi}_{H^1}+\norm{(f_3,f_4)}_{H^1}\bigg)+C\epsi \norm{ (\Delta_{\ovh} W,\Delta_{\ovh} \cK)}_{H^1}\\&
				\quad \leq C(R',T_0)\left(\norm{\cF}_{\sY_T}+\norm{(\nh\pt W,\nh\pt K)}+\norm{\cF}_{\sY_T}^\onehalf\norm{W}_{H^3}^\frac12+\norm{(f_3,f_4)}_{H^1}\right)+C\epsi \norm{(\Delta_{\ovh} W,\Delta_{\ovh} \cK)}_{H^1}\\&
				\quad \leq C(R',T_0)\left(\norm{\cF}_{\sY_T}+\norm{(\nh\pt W,\nh\pt K)}+\norm{(f_3,f_4)}_{H^1}\right)+\frac12\norm{\Delta_{\ovh} W}_{H^1}+\frac12\norm{\Delta_{\ovh} \cK}_{H^1}
			\end{align*}
			for $\epsi>0$ sufficiently small, where we also used the regularity of $\ovv$ as well as the fact that, recalling \eqref{WW2}, 
			\begin{align*}
				\norm{W}_{H^3}+\norm{\cK}_{H^3}\leq C(R',T_0)\left(\norm{\cF}_{\sY_T}+\norm{\Delta_{\ovh} W}_{H^1}+\norm{\Delta_{\ovh} \cK}_{H^1}\right).
			\end{align*}
			This is possible since, thanks to the regularity of $\ovh\in L^\infty(0,T;H^5(\Sigma))$, all the coefficients in front of the principal part of the operator $\Delta_{\ovh}$ belong to $L^\infty(0,T;C^3(\Sigma))$.
			This entails that 
			\begin{align}
				&\norm{W}_{H^3}^2+\norm{\cK}_{H^3}^2\leq C(R',T_0)\left(\norm{\cF}_{\sY_T}^2+\norm{(\nh\pt W,\nh\pt K)}^2+\norm{(f_3,f_4)}_{H^1}^2\right).
				\label{H3norm}
			\end{align} 
			We are only left with the  control on $\pt \Pi$ in $H^1(\Sigma)$.
			
			We take $\pt$ of \eqref{arma} and test it by $\pt \Pi$, obtaining, after some integration by parts,
			\begin{align}
				\nonumber&
				\norm{\ns\pt\Pi}^2+\int_\Sigma \tfrac{\gamma(h_0)^2\cK_0^2}{\gamma(\ovh)}\normmm{\pt\Pi}^2\sd\sigma\\&\quad=\nonumber\int_\Sigma \pt \gamma(\ovh) cK_0^2\tfrac{\gamma(h_0)^2}{\gamma(\ovh)^2}\Pi\pt\Pi\sd\sigma+\int_\Sigma \pt \gamma(\ovh) {\cK_0}\tfrac{\gamma(h_0)}{\gamma(\ovh)^2}f_3\pt\Pi\sd\sigma-\int_\Sigma \tfrac{\gamma(h_0)\cK_0}{\gamma(\ovh)}\pt f_3\pt\Pi\sd\sigma\\&
				\nonumber\qquad  -\int_\Sigma {\pt \gamma(\ovh) }{\cK_0}\tfrac{\gamma(h_0)}{\gamma(\ovh)^2}(\Delta_{\ovh} \cK+\epsi\Delta_{\ovh}W)\pt\Pi\sd\sigma-\int_\Sigma \tfrac{\gamma(h_0)\cK_0}{\gamma(\ovh)}\pt(\Delta_{\ovh} \cK+\epsi\Delta_{\ovh}W)\pt\Pi\sd\sigma\\&\qquad +\int_\Sigma {2\cK_0}{\gamma(h_0)}\pt\left(\ovv\cdot \nh W\right)\pt\Pi\sd\sigma -\mu\int_\Sigma \ns\left({\cK_0}{\gamma(h_0)} \pt W\right)\ns \pt\Pi\sd\sigma\nonumber\\
				&\qquad+\mu\int_\Sigma \pt([\Delta_\Sigma,\Div_\Sigma]\bV)\pt\Pi\sd\sigma +\int_\Sigma \pt f_1\cdot \ns \pt\Pi\sd\sigma-\int_\Sigma \cK_\Sigma\pt\Pi\pt f_1\cdot \bn_\Sigma\sd\sigma  \nonumber\\&
				\qquad   +\int_\Sigma \ptt f_2 \pt \Pi\sd\sigma+\mu\int_\Sigma \nabla_\Sigma \pt f_2\cdot \ns\pt \Pi\sd\sigma
				.\label{PiA}
			\end{align}
			We need now to estimate all the terms appearing in the right-hand side. First, we have, since $\pt\ovh\in L^\infty(0,T;H^3\Sig)$ and recalling \eqref{linftypi}, together with \eqref{estimatepi},
			\begin{align*}
				\normmm{\int_\Sigma {\pt\gamma(\ovh)\cK_0^2}\tfrac{\gamma(h_0)^2}{\gamma(\ovh)^2}\Pi\pt\Pi\sd\sigma} & \leq C(R')\norm{\pt\ovh}_{W^{1,\infty}}\norm{\Pi}\norm{\pt \Pi}\leq C(R',T_0)(\norm{\cF}_{\sY_T}
				+\sqrt\epsi)\norm{\pt \Pi}\\&\leq C(R',T_0)\norm{\cF}_{\sY_T}^2+\tfrac18\norm{\ns\pt \Pi}^2+\tfrac18\int_\Sigma \tfrac{\gamma(h_0)^2\cK_0^2}{\gamma(\ovh)}\normmm{\pt\Pi}^2\sd\sigma.
			\end{align*}
			Similary,
			\begin{align*}
				& \normmm{\int_\Sigma {\pt \gamma(\ovh)\cK_0}\tfrac{{\gamma(h_0)}}{\gamma(\ovh)^2}f_3\pt\Pi\sd\sigma-\int_\Sigma \tfrac{\gamma(h_0)\cK_0}{\gamma(\ovh)}\pt f_3\pt\Pi\sd\sigma}\\&
				\quad \leq C(R')\left(\norm{f_3}^2+\norm{\pt f_3}^2\right)+\tfrac18\norm{\ns\pt \Pi}^2+\tfrac18\int_\Sigma \tfrac{\cK_0^2\gamma(h_0)^2}{\gamma(\ovh)}\normmm{\pt\Pi}^2\sd\sigma.
			\end{align*}
			Proceeding in the estimates, we have, exploiting \eqref{WW2},
			\begin{align*}
				& \normmm{\int_\Sigma {\pt(1/\gamma(\ovh))\cK_0}{\gamma(h_0)}\pt(\Delta_{\ovh} \cK+\epsi\Delta_{\ovh} W)\pt\Pi\sd\sigma}\leq C(R')(\norm{\cK}_{H^2}+\epsi\norm{W}_{H^2})\norm{\pt\Pi}\\&\quad \leq C(R',T_0)\norm{\cF}_{\sY_T}\norm{\pt\Pi}\leq C(R',T_0)\norm{\cF}_{\sY_T}^2+\tfrac18\norm{\ns\pt \Pi}^2+\tfrac18\int_\Sigma \tfrac{\gamma(h_0)^2\cK_0^2}{\gamma(\ovh)}\normmm{\pt\Pi}^2\sd\sigma.
			\end{align*}
			Then we have, by using \eqref{self} and \eqref{equivalence}, and recalling the definition of $G_1$ and the regularity of $\ovh$, together with the embeddings $H^4\Sig\hookrightarrow W^{2,\infty}\Sig$ and Sobolev-Gagliardo-Nirenberg's inequalities, 
			\begin{align*}
				&\normmm{\int_\Sigma \tfrac{\gamma(h_0)\cK_0}{\gamma(\ovh)}\pt(\Delta_{\ovh} \cK+\epsi\Delta_{\ovh}W)\pt\Pi\sd\sigma}\\&
				\quad \leq \normmm{\int_\Sigma \gamma(\ovh)\nh\left(\tfrac{\gamma(h_0)\cK_0}{\gamma(\ovh)}(\pt \cK+\epsi\pt W)\right)\cdot \nh\pt\Pi\sd\sigma}\\&\qquad
				+\normmm{\int_\Sigma \tfrac{\gamma(h_0)\cK_0}{\gamma(\ovh)} G_1(\ns\cK,\ns^2\cK)\pt\Pi\sd\sigma}+\normmm{\int_\Sigma \tfrac{\gamma(h_0)\cK_0}{\gamma(\ovh)} G_1(\ns W,\ns^2 W)\pt\Pi\sd\sigma}\\&
				\quad		\leq 
				C(R')\left(\norm{\ovh}_{W^{2,\infty}}\norm{(\pt W,\pt\cK)}\norm{\ns\pt \Pi}+\norm{\ovh}_{W^{1,\infty}}\norm{(\nh\pt\cK,\nh\pt W)}\norm{\ns\pt\Pi}\right)\\&\qquad
				+C(R')\norm{\pt \ovh}_{W^{2,4}}\norm{\ovh}_{W^{2,\infty}}\norm{(W,\cK)}_{W^{2,4}}\norm{\ns\pt\Pi}\\&
				\quad		\leq C(R',T_0)\left(\norm{\cF}_{\sY_T}+\norm{\nh\pt \cK}\right)\norm{\ns\pt\Pi}+C(R')\norm{(W,\cK)}_{H^2}^\frac12\norm{(W,\cK)}_{H^3}^\frac12\norm{\ns\pt\Pi}
				\\&
				\quad		\leq C(R',T_0,\omega_1)(\norm{\cF}_{\sY_T}^2+\norm{\nh\pt \cK}^2)+\tfrac18 \norm{\ns\pt\Pi}^2+\omega_1\norm{(W,\cK)}_{H^3}^2,
			\end{align*}
			where we have used \eqref{E1} and \eqref{WW2}. Continuing the estimate of \eqref{PiA}, we have, since $\ovv\in L^\infty(0,T;\bW^{2,4}(\Sigma))\cap C^1(0,T;\bL^4(\Sigma))$ is bounded by $R'$, and recalling \eqref{estimatepi},
			\begin{align*}
				&\normmm{\int_\Sigma {2\cK_0}{\gamma(h_0)}\pt\left(\ovv\cdot \nh W\right)\pt\Pi\sd\sigma}\\&
				\quad \leq C(R')\left(\norm{\pt\ovv}_{L^4}\norm{\nh W}\norm{\pt \Pi}_{L^4}+\norm{\ovv}_{L^\infty}\norm{\pt\nh W}\norm{\pt \Pi}\right)\\&
				\quad \leq C(R',T_0)\left(\norm{\cF}_{\sY_T}^2+\norm{\nh\pt W}^2\right)+\tfrac18\norm{\ns\pt \Pi}^2+\tfrac18\int_\Sigma \tfrac{\gamma(h_0)^2\cK_0^2}{\gamma(\ovh)}\normmm{\pt\Pi}^2\sd\sigma,
			\end{align*}
			by Poincaré's inequality \eqref{estimatepi}. Then we have, recalling \eqref{E1} and \eqref{equivalence},
			\begin{align*}
				&\normmm{\mu\int_\Sigma \ns\left({\cK_0}{\gamma(h_0)} \pt W\right)\ns \pt\Pi\sd\sigma}
				\leq 
				C(R',T_0)\left(\norm{\cF}_{\sY_T}^2+\norm{\nh\pt W}^2\right)+\tfrac18 \norm{\ns\pt\Pi}^2,
			\end{align*}
			as well as, recalling \eqref{E1} and applying \eqref{estimatepi},
			\begin{align*}
				& \normmm{\mu\int_\Sigma \pt([\Delta_\Sigma,\Div_\Sigma]\bV)\pt\Pi\sd\sigma} \leq C(R')\norm{\pt\bV}_{H^2}\norm{\pt\Pi} \\
				&\quad\leq C(R',T_0)\norm{\cF}_{\sY_T}^2+C_0(R')\norm{\pt L_\Sigma \bV}^2+\tfrac18\norm{\ns\pt \Pi}^2+\tfrac18\int_\Sigma \tfrac{\gamma(h_0)^2\cK_0^2}{\gamma(\ovh)}\normmm{\pt\Pi}^2\sd\sigma,
			\end{align*}
			where we defined $C_0(R')$ as a positive constant which will appear again later on. In conclusion, the terms related to $f_1$ are easily handled as
			\begin{align*}
				&\normmm{  \int_\Sigma \pt f_1\cdot \ns \pt\Pi\sd\sigma-\int_\Sigma \cK_\Sigma\pt\Pi\pt f_1\cdot \bn_\Sigma\sd\sigma}\leq \norm{\pt f_1}\norm{\pt\ns\Pi}+C\norm{\pt\Pi}\norm{\pt f_1}\\&
				\quad	\leq C(R')\norm{\pt f_1}^2+\tfrac1{32}\norm{\ns\pt \Pi}^2+\tfrac1{32}\int_\Sigma \tfrac{\gamma(h_0)^2\cK_0^2}{\gamma(\ovh)}\normmm{\pt\Pi}^2\sd\sigma,
			\end{align*}
			whereas the ones related to $f_2$ can be estimated as
			\begin{align*}
				&\normmm{ \int_\Sigma \ptt f_2 \pt \Pi\sd\sigma+\mu\int_\Sigma \nabla_\Sigma \pt f_2\cdot \ns\pt \Pi\sd\sigma}\leq \norm{\ptt f_2}_{H^{-1}}\norm{\pt\Pi}_{H^1}+\mu\norm{\pt f_2}_{H^1}\norm{\nabla \pt\Pi}\\
				&\quad \leq  \tfrac1{32}\norm{\ns\pt \Pi}^2+\tfrac1{32}\int_\Sigma \tfrac{\gamma(h_0)^2\cK_0^2}{\gamma(\ovh)}\normmm{\pt\Pi}^2\sd \sigma+C(R')\left(\norm{\ptt f_2}_{H^{-1}}^2+\norm{\pt f_2}_{H^1}^2\right)
			\end{align*}
			Therefore, putting everything together in \eqref{PiA}, we deduce 
			\begin{align*}
				&c_0\norm{\partial_t \Pi}_{H^1}^2\leq   \norm{\ns\pt\Pi}^2+\int_\Sigma \tfrac{\gamma(h_0)^2\cK_0^2}{\gamma(\ovh)}\normmm{\pt\Pi}^2\sd\sigma\\&\quad\leq C(R',T_0,\omega_1)(\norm{\cF}_{\sY_T}^2+\norm{(\nh\pt W,\nh\pt\cK)}^2)\\&\qquad +C(R')\left(\norm{(f_3,\pt f_3,\pt f_1)}^2+\norm{\ptt f_2}_{H^{-1}}^2+\norm{\pt f_2}_{H^1}^2\right)+C_0(R')\norm{\Delta_\Sigma\pt\bV}^2+\omega_1\norm{(\cK,W)}_{H^3}^2.
			\end{align*}
			Adding this inequality, multiplied by $\omega_0:=\tfrac{\mu}{2 C_0(R)}$, to \eqref{ppa2} and \eqref{H3norm} multiplied by $2C_A(R,T)$, choosing $\omega=\tfrac{\omega_0}2$ and $\omega_1=\tfrac{C_A}{2\omega_0}$, we end up with 
			\begin{align}
				\nonumber &\frac12\ddt\left(\norm{\ptns\bV}^2+\int_\Sigma \gamma(\ovh)(\norm{\nh\pt W}^2+\norm{\nh\pt \cK}^2)\sd \sigma\right)\\&\nonumber\qquad +\onehalf\mu\norm{\Delta_\Sigma \pt\bV}^2+\epsi\int_\Sigma \tfrac1{\gamma(\ovh)}(\normmm{\Delta_{\ovh} \pt W}^2+\normmm{\Delta_{\ovh} \pt\cK}^2)\sd\sigma\\&\nonumber
				\qquad+\onehalf \omega_0\norm{\ns\pt\Pi}^2+\int_\Sigma \tfrac{16\omega_0\gamma(h_0)^2\cK_0^2}{\gamma(\ovh)}\normmm{\pt\Pi}^2+C_A(R,T)(\norm{W}_{H^3}^2+\norm{\cK}^2_{H^3})\\&
				\quad		\leq C(R',T_0)(1+\|\partial_t\ovv\|_{H^2})\norm{(\ptns \bV,\nabla_h\pt W,\nabla_h\pt \cK)}^2
                          +C(R',T_0)\norm{\cF}_{\sY_T}\nonumber\\
                          &\qquad + C\|(\nabla_h \partial_t f_3,\nabla_h \partial_t f_4)\|\|(\nabla_h \partial_tW, \nabla_h \partial_t K)\|\label{ppa2b}
			\end{align}
			so that, recalling the definition of the norm in $\sY_T$, we infer by Gronwall's Lemma and Young's inequality afterwards, also using \eqref{Piend}, that
			\begin{align}
				&\nonumber\norm{\pt\bV}_{L^\infty(0,T; \bH^1)}+\norm{\pt W}_{L^\infty(0,T; H^1)}+\norm{\pt \cK}_{L^\infty(0,T; H^1)}+\norm{\pt\Pi}_{L^2(0,T;H^1)}+\norm{(W,\cK)}_{L^2(0,T;H^3)}\\&
				\quad \leq C(R',T_0)\exp\left(\int_0^T (1+\|\partial_t\ovv(t)\|_{H^2})\sd t\right)\norm{\cF}_{\sY_T}\nonumber\\&\nonumber
				\qquad +C(R',T_0)\norm{(\wtilde{\bV}_1+\epsi \ns B(0)^{-1}(\cK_0\Delta_{ h_0}{W}_0)+(Id-\bP_\sigma)f_1(0)-\ns \wtilde\Pi_0,\wtilde W_1,\wtilde \cK_1)}_{H^1}
				\nonumber\\&
				\quad \leq C(R',T_0)\exp\left(C_0(R,T_0)\sqrt{T}\right)\norm{\cF}_{\sY_T}.
				\label{E3}
			\end{align}
			From this result, coming back to \eqref{H3norm}, recalling that $f_3,f_4\in H^1(0,T;H^1\Sig)\hookrightarrow L^\infty(0,T;H^1\Sig)$, we have
			\begin{align}
				\label{WW3}\norm{(W,\cK)}_{L^\infty(0,T_0;H^3)}\leq C(R',T_0)\norm{\cF}_{\sY_T}.
			\end{align}
			Furthermore, by \eqref{eq:H4Stokes}, 
			\begin{align}
				\nonumber&\norm{\bV}_{\bH^4}+\norm{\Pi}_{H^3}\leq C\left(\norm{\mathbf{f}_1-\partial_t \bV}_{H^2}+\norm{f_2-\gamma(h_0)\cK_0 W}_{H^3}\right)\\&\quad \leq C(R')\left(\norm{\pt\bV}_{\bH^2    }+\norm{f_1}_{\bH^2}+\norm{f_2}_{H^3}+\norm{W}_{H^3}\right)+C(R',T_0)\norm{\cF}_{\sY_T},
				\label{essentialAb}
			\end{align}
			so that we deduce from \eqref{E3}
			\begin{align}
				\norm{\bV}_{L^2(0,T;\bH^4)}+\norm{\Pi}_{L^2(0,T;H^3)}\leq C(R',T_0)\exp\left(C_0(R,T_0)\sqrt{T}\right)\norm{\cF}_{\sY_T}.
				\label{pppp1}
			\end{align}
			In conclusion, thanks to \eqref{E3}, since $\pt f_3,\pt f_4\in L^2(0,T_0;H^1)$, by comparison in the equations for $W,\cK$, and after taking the time derivative, it is immediate to obtain 
			\begin{align}
				\norm{(\ptt W,\ptt \cK)}_{L^2(0,T;H^{-1})}\leq C(R',T_0)\exp\left(C_0(R,T_0)\sqrt{T}\right)\norm{\cF}_{\sY_T}.
				\label{comparison}
			\end{align}
			Also, by taking the time derivative of \eqref{A1}$_1$ and arguing by comparison we immediately deduce, exploiting the estimates above, that 
			\begin{align}
				\norm{\ptt \bV}_{L^2(0,T;L^2)}\leq C(R',T_0)\exp\left(C_0(R,T_0)\sqrt{T}\right)\norm{\cF}_{\sY_T}, 
				\label{dttv}
			\end{align}
			since also $\pt \mathbf f_1\in L^2(0,T;L^2\Sig)$.
			Furthermore, note that in the equation for $\cK$ we can actually obtain more, since $f_3\in W^{1,p}(0,T;H^1\Sig)$, for some $p>2$, and thus, by \eqref{E3}, we also infer 
			\begin{align}
				\norm{\ptt\cK}_{L^p(0,T;H^{-1})}\leq C(R',T_0)\exp\left(C_0(R,T_0)\sqrt{T}\right)\norm{\cF}_{\sY_T}.
				\label{exxtra}
			\end{align}
			We can now pass to the limit as $\epsi\to 0$, and we obtain the existence of a solution $(\bV,\cK,W)$ to \eqref{A1}$_1$-\eqref{A1}$_4$ such that all the previous estimates hold true. 			
			
			\subsection{Existence and estimates on $h$.}\label{sec:h} We are now left to find $h$ in \eqref{eqforh}. Recall that we assumed $\lambda >0$ is such that \eqref{eq:resolvEq} has a unique solution.
                        Then by elliptic regularity, recalling that also the same results apply to $\pt h$ and $\ptt h$, since the operators do not depend on time, we deduce, recalling , \eqref{E1}, \eqref{hestimate}, \eqref{E2}, \eqref{E3}, together with \eqref{WW3} (after passing to the limit as $\epsi\to0$), that there exists a unique $h$ such that, for $p>2$,
			\begin{align}
                          \nonumber	&\norm{h}_{L^\infty(0,T;H^5)\cap W^{1,\infty}(0,T;H^3)\cap W^{2,p}(0,T;H^1)}\\
                                        &\quad \leq C(R')\left(\norm{f_5}_{L^\infty(0,T;H^3)\cap W^{1,\infty}(0,T; H^1)\cap W^{1,p}(0,T;H^{-1})}+ \norm{\cK}_{L^\infty(0,T;H^3)\cap W^{1,\infty}(0,T;H^1)\cap W^{1,p}(0,T;H^{-1})}\right)
				\nonumber\\&
				\quad \leq  C(R',T_0)\exp\left(C_0(R,T_0)\sqrt{T}\right)\norm{\cF}_{\sY_{T}}.\label{esthhigh}
			\end{align}
			This is possible since $h_0\in H^4\Sig\hookrightarrow C^2\Sig$, and thus $\bc(h_0,\ns h_0)\in C^1\Sig$. Now we aim at improving this regularity up to the desired $H^5$ in space. First, by differentiating \eqref{eqforh} we can infer, for any $i=1,\ldots,d$,
			\begin{align}
				&\nonumber  \bc(h_0,\nabla_\Sigma h_0):\nabla_\Sigma^2 \nabla_{\Sigma,i}h-\lambda \nabla_{\Sigma,i}h=-\nabla_{\Sigma,i}\left(D_{h,\nabla_\Sigma h}g(h_0,\nabla_\Sigma h_0)\right)\cdot (h,\nabla_\Sigma h)\nonumber\\&\qquad -\nabla_{\Sigma,i}(\bc(h_0,\nabla_\Sigma h_0)):\nabla_\Sigma^2 h -\bc(h_0,\nabla_\Sigma h_0):[\nabla_\Sigma^2,\nabla_{\Sigma,i}] h-\nabla_{\Sigma,i}{\cK}+\nabla_{\Sigma,i}f_5.
				\label{eqforh1}
			\end{align}
			Note now that 
			\begin{align}
				\norm{\bc(h_0,\nabla_\Sigma h_0)}_{H^3}+\norm{\nabla_{\Sigma,i}\left(D_{h,\nabla_\Sigma h}g(h_0,\nabla_\Sigma h_0)\right)}_{H^2}\leq C(R')(1+\norm{h_0}_{H^4})\leq C(R'),
				\label{H2estim}
			\end{align}
			and thus, by \eqref{eq:H1}, 
			\begin{align*}
				\norm{\bc(h_0,\nabla_\Sigma h_0):[\nabla_\Sigma^2,\nabla_{\Sigma,i}] h}_{H^1}\leq \norm{\bc(h_0,\nabla_\Sigma h_0)}_{H^2}\norm{[\nabla_\Sigma^2,\nabla_{\Sigma,i}] h}_{H^1}\leq C'(R)\norm{h}_{H^3},
			\end{align*}
			and, similarly,
			\begin{align*}
				\norm{\nabla_{\Sigma,i}(\bc(h_0,\nabla_\Sigma h_0)):\nabla_\Sigma^2 h}_{H^1}\leq C\norm{\bc(h_0,\nabla_\Sigma h_0)}_{H^2}\norm{ h}_{H^3}\leq C(R')\norm{h}_{H^3}.
			\end{align*}
			Therefore, again by elliptic regularity, recalling $h_0\in C^2\Sig$, we infer from \eqref{eqforh1} that
			\begin{align}
				\norm{\ns h}_{H^3}\leq C(R')(\norm{f_5}_{H^2}+\norm{\cK}_{H^2}+\norm{h}_{H^3}),\label{H4reg}
			\end{align}
			entailing, by the regularity of $h_0\in H^4\Sig$, $f_5$, and $\cK$, and by \eqref{esthhigh}, that
			\begin{align}
				\nonumber	\norm{h}_{L^\infty(0,T;H^4)}&\leq C(R')\left(\norm{f_5}_{L^\infty(0,T;H^2)}+ \norm{\cK}_{L^\infty(0,T;H^2)}\right)+C(R',T_0)\norm{\cF}_{\sY_{T}}\nonumber\\&
				\leq C(R',T_0)\exp\left(C_0(R,T_0)\sqrt{T}\right)\norm{\cF}_{\sY_{T}}.\label{esthhigh2}
			\end{align}
			In conclusion, using the improved regularity \eqref{esthhigh2} and \eqref{H2estim}, we can infer, using \eqref{eq:Hk} with $k=2$,
			\begin{align*}
				\norm{\bc(h_0,\nabla_\Sigma h_0):[\nabla_\Sigma^2,\nabla_{\Sigma,i}] h}_{H^2}\leq \norm{\bc(h_0,\nabla_\Sigma h_0)}_{H^2}\norm{[\nabla_\Sigma^2,\nabla_{\Sigma,i}] h}_{H^2}\leq C(R')\norm{h}_{H^4},
			\end{align*}
			and
			\begin{align*}
				\norm{\nabla_{\Sigma,i}(\bc(h_0,\nabla_\Sigma h_0)):\nabla_\Sigma^2 h}_{H^2}\leq C\norm{\bc(h_0,\nabla_\Sigma h_0)}_{H^3}\norm{ h}_{H^4}\leq C(R')\norm{h}_{H^4}.
			\end{align*}
			As a consequence, by elliptic regularity we obtain from \eqref{eqforh1} that
			\begin{align}
				\nonumber \norm{\nabla_\Sigma h}_{L^\infty(0,T;H^4)}&\leq C(R')\left(\norm{f_5}_{L^\infty(0,T;H^3)}+ \norm{\cK}_{L^\infty(0,T;H^3)}+C(R)\norm{h_0}_{H^4}\norm{h}_{H^4}\right)\\
				&\qquad \nonumber +C(R',T_0)\norm{\cF}_{\sY_{T}}\\&
				\leq C(R',T_0)\exp\left(C_0(R,T_0)\sqrt{T}\right)\norm{\cF}_{\sY_{T}}.\label{esthhigh3}
			\end{align}
			We have thus proven the additional regularity
			\begin{align*}
				&\norm{h}_{L^\infty(0,T;H^5)}
				\leq C(R',T_0)\exp\left(C_0(R,T_0)\sqrt{T}\right)\norm{\cF}_{\sY_T},
			\end{align*}
			thanks to the definition of the norm in $\sY_T$.  
			
			Therefore, we have concluded all the estimates, since altogether we have shown that there exists a unique (by linearity) tuple $(\bV,\Pi,W,\cK,h)$ such that
			\begin{align}
				\norm{(\bV,\Pi,W,\cK,h)}_{\sX_T}\leq C(R',T_0)\exp\left(C_0(R,T_0)\sqrt{T}\right)\norm{\cF}_{\sY_T}.
				\label{semif0}
			\end{align}
			Again, the weak continuity properties of $W,\cK,h$, which are part of the definition of the $\sX_T$ space, are easily shown by means of the well known result (see, e.g., \cite{Strauss}) that, if $f\in L^\infty(0,T;X)\cap C_w([0,T];Y)$, with $X\hookrightarrow Y$, then $f\in C_w([0,T];X)$.  Indeed, for instance it holds $W\in W^{1,p}(0,T;H^1\Sig))\hookrightarrow C([0,T];H^1\Sig)$, for any $p>2$, which together with $W\in L^\infty(0,T;H^3\Sig))$ entails $W\in C_w([0,T];H^3\Sig)$. Analogously it holds for the other cases. 
			This concludes the proof of Theorem \ref{strongex}.
		\end{proof}

		\section{Nonlinear Estimates}
		\label{sec:contraction}
		
		\subsection{Nonlinear bounds in higher-order space}\label{sec:nonlinear}
		Note that, in all the estimates, thanks to the regularity of $\cX$ and the initial data,  for all the $C_w([0,T];X)$-norms it is enough to estimate the corresponding $L^\infty(0,T;X)$ norm, with $X$ a generic Banach space. In the following, we would like to prove \begin{equation}
                  \norm{F^i}_{\widetilde{\sY}_T^i} \leq C(R,T)+C(R,\norm{h_0}_{H^4}) + C_0          \ \text{ for } i = 1,...5,\label{Fi}
			\end{equation}
			where $C(R,T) \to 0$ as $T \to 0$ and $C(R,\norm{h_0}_{H^4}) \to 0$ as $\norm{h_0}_{H^4} \to 0$, and $C_0$ depends only on the initial values.
		
		\textbf{Estimate for $ \normm{F^1}_{\wtilde{\sY}_T^1} $.} 
		Recall $ \wtilde{\sY}_T^1 \coloneqq L^2(0,T;\bH^2(\Sigma))
		\cap H^1(0,T; \bL^2(\Sigma)) $ and
		\begin{align*}
			F^1 & = \bV \cdot \nabla_h \bV + (\bP_\Sigma - \bM(h)) \nabla_\Sigma \Pi
			- \mu (L_\Sigma \bV - B_h \bV) \\
			& \quad
			+ \mu (K_h \bV + \nabla_h(W \cK))  
			- 2 \mu (\cK \bP_h - \bH_{\Gamma,h}) \nabla_h W
			- W\bH_{\Gamma,h}\bV+W\nabla_h W.
		\end{align*}
		Since $H^2(\Sigma)$ is a Banach algebra and $ \bV \in C([0,T]; \bH^3(\Sigma)) $ and $ h \in L^\infty(0,T; H^5(\Sigma)) $, one derives
		\begin{align*}
			\norm{\bV \cdot \nabla_h \bV}_{L^2(0,T;\bH^2)}
			&\leq C \norm{\bV}_{L^\infty(0,T;\bH^2)}
			\norm{ \bM(h)}_{L^\infty(0,T;H^2)}
			\norm{\nabla_\Sigma \bV}_{L^2(0,T;\bH^2)}\\&\leq C(R)\norm{\bV}_{L^\infty(0,T;\bH^2)}
			(1+\norm{h}_{L^\infty(0,T;H^3)})
			\norm{\nabla_\Sigma \bV}_{L^2(0,T;\bH^2)}
			\leq C(R)T^\onehalf.
		\end{align*}
		Using Lemma~\ref{lem:Composition} one has
		\begin{align}
			\label{eq:M-difference-Hk}
			\norm{\bM(h_1) - \bM(h_2)}_{H^k}
			\leq C(R) \norm{h_1 - h_2}_{H^{k+1}}, \text{ for } k = 2,3.
		\end{align}
		This yields
		\begin{equation}
			\label{eq:M-I-H21}
			\norm{\bM(h)(\tau) - \bM(h_0)}_{L^\infty(0,T;H^2)}
			\leq C(R) \norm{h(\tau) - h_0}_{L^\infty(0,T;H^3)}
			\leq C(R) T \sup_{0 \leq \tau \leq T}
			\norm{\pt h(\tau)}_{H^3}
		\end{equation}
                Moreover, since $\bM(0)=\bP_\Sigma$, and exploiting the structure of $\bM$, we can deduce 
		\begin{align*}
			\norm{\bM(h_0)-\bP_\Sigma}_{H^k}\leq C(R) \norm{h_0}_{H^{k+1}} \ \text{ for } k = 2,3,
		\end{align*}
		as above,
		so that
		\begin{equation}
			\label{eq:M-I-H2}
			\norm{\bM(h)(\tau) - \bP_\Sigma}_{L^\infty(0,T;H^k)}
			\leq C(R) (T^s + \norm{h_0}_{H^{k+1}}) \ \text{ for } k = 2,3,
		\end{equation}
        with $s =1$ if $k=2$ and $s=\tfrac12$ if $k=3$.
		Then one infers
		\begin{equation*}
			\norm{(\bP_\Sigma - \bM(h)) \nabla_\Sigma \Pi}_{L^2(0,T;H^2)}
			\leq
			C \norm{\bP_\Sigma - \bM(h)}_{L^\infty(0,T;H^2)}
			\norm{\nabla_\Sigma \Pi}_{L^2(0,T;H^2)}
			\leq C(R) (T + \norm{h_0}_{H^3}).
		\end{equation*}
		
		For the viscous terms, by \eqref{eq:Bh-LSig} one subsequently derives
                \begin{align*}
                  \norm{B_h \bV - L_\Sigma\bV}_{L^2(0,T;\bH^2)} \leq C(R)(T + \norm{h_0}_{H^4}),
                \end{align*}
                where we employing $\bV\in C([0,T];\bH^3(\Sigma)) \cap L^2(0,T;\bH^4(\Sigma))$ and $ \norm{h}_{\sX_T^5} \leq R $.		
                
                Moreover, we record, since $K,W\in L^\infty(0,T;H^3(\Sigma))$, that 
		\begin{align*}
			\norm{K_h \bV + \nabla_h(W \cK)}_{L^2(0,T;H^2)}
			\leq 
			T^\onehalf \norm{K_h \bV + \nabla_h(W \cK)}_{L^\infty(0,T;H^2)}
			\leq C(R) T^\onehalf,
		\end{align*}
		\begin{align*}
			\norm{2 \mu (\cK \bP_h - \bH_{\Gamma,h}) \nabla_h W}_{L^2(0,T;H^2)} \leq T^\onehalf \norm{2 \mu (\cK \bP_h - \bH_{\Gamma,h}) \nabla_h W}_{L^\infty(0,T;H^2)}
			\leq C(R) T^\onehalf,
		\end{align*}
		and 
		\begin{align*}	
			\norm{W\bH_{\Gamma,h}\bV+W\nabla_h W}_{L^2(0,T;H^2)}
			\leq T^\onehalf \norm{W\bH_{\Gamma,h}\bV+W\nabla_h W}_{L^\infty(0,T;H^2)}
			\leq C(R)T^\frac12.
		\end{align*}
		Concerning the norm in $H^1(0,T;L^2)$ of $F^1$, we need to take its time derivative. We obtain, recalling $ \bV \in C([0,T]; \bH^3(\Sigma))\cap C^1([0,T];\bH^1(\Sigma))$ and $ h \in L^\infty(0,T; H^5(\Sigma))\cap W^{1,\infty}(0,T;H^3(\Sigma))$, 
		\begin{align*}
			\norm{\partial_t(\bV \cdot \nabla_h \bV)}_{L^2(0,T;L^2)}
			\leq T^\onehalf \norm{\partial_t(\bV \cdot \nabla_h \bV)}_{L^\infty(0,T;L^2)}
			\leq C(R)T^\onehalf .
		\end{align*}
		Then, thanks to \eqref{eq:M-I-H2},
		we have, since $\Pi\in C([0,T];H^2(\Sigma))\cap H^1(0,T;H^1(\Sigma))$, 
		\begin{align*}
			& \norm{\partial_t(\bP_\Sigma - \bM(h)) \nabla_\Sigma \Pi}_{L^2(0,T;L^2)}
			\leq
			\norm{\bP_\Sigma - \bM(h)}_{L^\infty(0,T;L^\infty)}
			\norm{\partial_t\nabla_\Sigma \Pi}_{L^2(0,T;L^2)},\\
			&\qquad +\norm{ \partial_t \bM(h)}_{L^\infty(0,T;L^\infty)}
			\norm{\nabla_\Sigma \Pi}_{L^2(0,T;L^2)}
			\\&\quad \leq 
			\norm{\bP_\Sigma - \bM(h)}_{L^\infty(0,T;H^2)}
			\norm{\partial_t\nabla_\Sigma \Pi}_{L^2(0,T;L^2)}\\
			&\qquad +T^\frac12\norm{ \partial_t \bM(h)}_{L^\infty(0,T;H^2)}
			\norm{\nabla_\Sigma \Pi}_{L^\infty(0,T;L^2)}
			\leq C(R) (T^\onehalf+\norm{h_0}_{H^3}).
		\end{align*}
		Proceeding with similar estimates as above, recalling $\bV\in H^1(0,T;\bH^2(\Sigma))$ and $h\in W^{1,\infty} (0,T;H^3(\Sigma))$,
		\begin{align*}
			& \norm{\partial_t(L_\Sigma \bV - B_h \bV)}_{L^2(0,T;L^2)}
			\leq  C(R) (T^\onehalf+\norm{h_0}_{H^3}).
		\end{align*}
		
		Then, recalling $W,\cK\in W^{1,\infty}(0,T;H^1(\Sigma))\cap L^\infty(0,T;H^3(\Sigma))$,
		\begin{align*}
			& \norm{\partial_t(K_h \bV) + \partial_t(\nabla_h(W \cK))}_{L^2(0,T;L^2)}
			\leq T^\onehalf \norm{\partial_t(K_h \bV) + \partial_t(\nabla_h(W \cK))}_{L^\infty(0,T;L^2)} 
			\leq C(R) T^\onehalf,
		\end{align*}
		as well as, by very similar computations which we omit for the sake of brevity,
		\begin{align*}
			& \norm{\partial_t(2 \mu (\cK \bP_h - \bH_{\Gamma,h}) \nabla_h W)}_{L^2(0,T;L^2)}
			\leq C(R) T^\onehalf.
		\end{align*}
		In conclusion, recalling again the regularity of $\bV, h,W$,
		\begin{align*}	
			\norm{\partial_t (W\bH_{\Gamma,h}\bV)+\partial_t(W\nabla_h W)}_{L^2(0,T;L^2)} 
			\leq T^\onehalf \norm{\partial_t (W\bH_{\Gamma,h}\bV)+\partial_t(W\nabla_h W)}_{L^\infty(0,T;L^2)}
			\leq C(R)T^\frac12.
		\end{align*}  
		Therefore, we can conclude, 
		\begin{equation*}
			\norm{F^1}_{\wtilde{\sY}_T^1} \leq C(R) (T^\onehalf + \norm{h_0}_{H^4}).
		\end{equation*}
		
		\textbf{Estimate for $ \normm{F^2}_{\wtilde{\sY}_T^2} $.}  Recall $ \wtilde{\sY}_T^2 = L^2(0,T; H^{3}(\Sigma)) \cap H^1(0,T; H^{1}(\Sigma))
		\cap H^2(0,T; \bH^{-1}(\Sigma)) $.
		Note that
		$ F_2 = - (\bM(h) - \bP_\Sigma):\nabla_\Sigma \bV {\color{black}-W(\cK-{\cK_0}{\gamma(h_0)})}$. We are going to estimate each term on the following right-hand side:
		\begin{equation*}
			\norm{F_2}_{\wtilde{\sY}_T^2} 
			= \norm{F_2}_{L^2(0,T;H^3)}
			+ \norm{F_2}_{H^1(0,T;H^1)} 
			+ \norm{F_2}_{H^2(0,T;H^{-1})}+\norm{F_2(0)}_{H^2}+ \norm{\partial_t F_2(0)}_{L^2}.
                      \end{equation*}
                      Here $\norm{F_2(0)}_{H^2}+ \norm{\partial_t F_2(0)}_{L^2}$ depends only on the initial values and therefore gives only a contribution to $C_0$ in \eqref{Fi}.
		In view of \eqref{eq:M-difference-Hk} with $ k = 3 $, we find
		\begin{equation}
			\label{eq:M-I-H31}
			\norm{\bM(h)(\tau) - \bM(h_0)}_{L^\infty(0,T;H^3)}
			\leq C(R) \norm{h(\tau) - h_0}_{L^\infty(0,T;H^4)}
			\leq C T^\onehalf
		\end{equation}
		where we have employed $ h \in L^\infty(0,T;H^5(\Sigma))\cap W^{1,\infty}(0,T;H^3(\Sigma))\hookrightarrow C^\onehalf([0,T];H^4(\Sigma) $ by interpolation, $ C > 0 $ depends on $ \norm{h}_{\sX_T^5}  \leq R $. Moreover, since $\bM(0)=\bP_\Sigma$, and exploiting the structure of $\bM$, we can deduce 
		\begin{align*}
			\norm{\bM(h_0)-\bP_\Sigma}_{H^3}\leq C(R) \norm{h_0}_{H^4},
		\end{align*}
		as above,
		so that
		\begin{equation}
			\label{eq:M-I-H3}
			\norm{\bM(h)(\tau) - \bP_\Sigma}_{L^\infty(0,T;H^3)}
			\leq C(R) (T^\onehalf + \norm{h_0}_{H^4}).
		\end{equation}
		We recall \eqref{eq:M-I-H2} and \eqref{eq:Hk} with $ k = 3 $, so that
		\begin{align*}
			\norm{(\bM(h) - \bP_\Sigma):\nabla_\Sigma \bV }_{L^2(0,T;H^3)}
			& \leq C \norm{\bP_\Sigma - \bM(h)}_{L^\infty(0,T;H^3)}
			\norm{\nabla_\Sigma \bV }_{L^2(0,T;H^3)}\\
			&  \leq C(R) (T^\onehalf+\norm{h_0}_{H^4}),
		\end{align*} 
		where we exploited the fact that $h\in L^\infty(0,T; H^5(\Sigma))$ and $ \bV \in C([0,T];\bH^3(\Sigma)) $.
		
		Since $\cK,W\in L^\infty(0,T;H^3(\Sigma))$, 
		\begin{align*}
			\norm{W (\cK-{{\cK_0}{\gamma(h_0)}})}_{L^2(0,T;H^3)}\leq \norm{W }_{L^2(0,T;H^3)}	\norm{\cK-{{\cK_0}{\gamma(h_0)}}}_{L^\infty(0,T;H^3)}\leq C(R)T^\frac12.
		\end{align*}
		Now we estimate $ \norm{F_2}_{H^1(0,T;L^2)} $. More precisely, we have 
		\begin{align*}
			\norm{\partial_t(\bM(h) - \bP_\Sigma):\nabla_\Sigma \bV}_{L^2(0,T;H^1)}
			& 
			\leq C\norm{\partial_t(\nabla_\Sigma)_i (\bM(h) - \bP_\Sigma)}_{L^\infty(0,T;W^{1,4})}\norm{\nabla_\Sigma\bV }_{L^2(0,T;W^{1,4})}\\&\leq
			C(R)T^\frac12\norm{\partial_t h}_{L^\infty(0,T;W^{2,4})}\norm{\bV }_{L^\infty(0,T;W^{1,3})}\leq C(R) T^\onehalf,
		\end{align*}
		since $h\in W^{1,\infty}(0,T;H^3(\Sigma))$. Analogously, exploiting \eqref{eq:M-I-H2}, 
		\begin{align*}
			 \norm{(\bM(h) - \bP_\Sigma):\partial_t\nabla_\Sigma \mathbf V}_{L^2(0,T;H^1)}
			&\leq \norm{\bM(h) - \bP_\Sigma}_{L^\infty(0,T;W^{1,4})}\norm{\partial_t\nabla_\Sigma\bV}_{L^2(0,T;W^{1,4})}\\
			&\leq C(R) (T+\norm{h_0}_{H^3}).
		\end{align*}
		Here we used the embedding $H^2(\Sigma)\hookrightarrow W^{1,4}(\Sigma)\hookrightarrow L^\infty(\Sigma)$ as well as \eqref{eq:M-I-H2}. Proceeding in the estimates yields 
		\begin{align*}
			\norm{\partial_t\nabla_\Sigma \cK   W}_{L^2(0,T;L^2)}\leq \norm{\partial_t\nabla_\Sigma \cK }_{L^2(0,T;L^2)}\norm{W}_{L^\infty(0,T;L^\infty)}\leq C(R)T^\frac12,
		\end{align*}
		where we used the embedding $H^3(\Sigma)\hookrightarrow L^\infty(\Sigma)$ and $\mathcal K\in W^{1,\infty}(0,T;H^1(\Sigma))$. Analogously, we can treat all the other terms related to  $(\cK-{{\cK_0}{\gamma(h_0)}}) W $:
		\begin{align*}
			&\norm{\nabla_\Sigma (\cK-{{\cK_0}{\gamma(h_0)}})  \partial_t W}_{L^2(0,T;L^2)}\\
			&\qquad +\norm{ (\cK-{{\cK_0}{\gamma(h_0)}})\partial_t\nabla_\Sigma W}_{L^2(0,T;L^2)}
			+\norm{ \partial_t\cK  \nabla_\Sigma W}_{L^2(0,T;L^2)}\leq C(R)T^\frac12.
		\end{align*}
		We still need to estimate the terms related to the second time derivative of $F^2$. In particular, we have to control the following 
		\begin{align*}
			&\norm{\ptt((\bM(h) - \bP_\Sigma):\nabla_\Sigma \bV  - (\cK-{{\cK_0}{\gamma(h_0)}})W}_{L^2(0,T;H^{-1})} \\
			& \quad \leq 
			\norm{\ptt(\bM(h) - \bP_\Sigma):\nabla_\Sigma \bV }_{L^2(0,T;H^{-1})}
			+\norm{\partial_t(\bM(h) - \bP_\Sigma):\partial_t\nabla_\Sigma \bV }_{L^2(0,T;H^{-1})}\\
			& \qquad +\norm{(\bM(h) - \bP_\Sigma):\ptt\nabla_\Sigma \bV }_{L^2(0,T;H^{-1})}
			+\norm{\ptt W(\cK - {{\cK_0}{\gamma(h_0)}})}_{L^2(0,T;H^{-1})}\\
			& \qquad
			+ \norm{W \ptt \cK}_{L^2(0,T;H^{-1})}
			+2\norm{\partial_t W\partial_t \cK}_{L^2(0,T;H^{-1})}
			=\sum_{i=1}^6\mathcal I_i.
		\end{align*}  
		Recalling that $h\in W^{2,p}(0,T;H^1(\Sigma))$, with $p>2$, we have
		\begin{align*}
			\mathcal I_1
			& \leq \norm{\ptt(\bM(h) - \bP_\Sigma):\nabla_\Sigma (\bV) }_{L^2(0,T;L^2)} 
			\leq C(R)\norm{h}_{H^2(0,T;H^1)}
			\leq C(R)T^{1/2-1/p}.
		\end{align*}
		For $ \cI_2 $, we employ the multiplication property of negative Sobolev spaces \eqref{eq:multiplication-negative} with $s=2$. Namely,
		\begin{align*}
			\cI_2 
			= \norm{\partial_t(\bM(h) - \bP_\Sigma):\partial_t\nabla_\Sigma \bV }_{L^2(0,T;H^{-1})}
			\leq C \norm{\pt \bM(h)}_{L^\infty(0,T;H^2)} \norm{\pt \nabla_\Sigma \bV}_{L^2(0,T;H^{-1})}
			\leq C(R) T^\onehalf,
		\end{align*}
		for $\norm{(\bV,h)}_{\sX_T^1 \times \sX_T^5} \leq R$. Similarly for $ \cI_3 $, since one has
		\begin{align*}
			\cI_3
			&\leq \norm{\bM(h) - \bP_\Sigma}_{L^\infty(0,T;H^2)} \norm{\ptt \nabla_\Sigma \bV}_{L^2(0,T;H^{-1})}\\
			&\leq \norm{\bM(h) - \bP_\Sigma}_{L^\infty(0,T;H^2)} \norm{\ptt \bV}_{L^2(0,T;L^2)}
			\leq C(R)(T + \norm{h_0}_{H^3}).
		\end{align*}
		Now we estimate the rest terms $ \cI_i $, $ i \in \{4,5,6\} $. 
		Invoking the continuous embedding 
		\begin{align}
			\nonumber	\cK,W & \in L^\infty(0,T; H^3(\Sigma)) \cap W^{1,\infty}(0,T; H^1(\Sigma)) \\ 
			& \hookrightarrow C^{1-\theta}([0,T]; H^{1+2\theta}(\Sigma))
			\hookrightarrow C^{1-\theta}([0,T]; L^\infty(\Sigma))\label{wK}
		\end{align} 
		for any $ 0 < \theta < 1 $,	and recalling $\cK\in W^{2,p}(0,T;H^{-1}(\Sigma))$, for some $p>2$, we have (by letting $ d = 1,2 $ in \eqref{eq:multiplication-negative}, $ s > 1 $)
		\begin{align*}
			\cI_4 + \cI_5
			& \leq C\norm{\ptt W}_{L^2(0,T;H^{-1})} \norm{\cK - {{\cK_0}{\gamma(h_0)}}}_{L^\infty(0,T;H^{1+2\theta})}
			+ C\norm{\ptt \cK}_{L^2(0,T;H^{-1})} \norm{W}_{L^\infty(0,T;H^{1+2\theta})} \\
			& \leq C(R) (T^{1-\theta}+T^{1/2-1/p}+\norm{h_0}_{H^4}).
		\end{align*}
		It then follows directly from $ \pt W, \pt \cK \in L^\infty(0,T; H^1(\Sigma)) \hookrightarrow L^\infty(0,T; L^4(\Sigma))$ that
		\begin{align*}
			\cI_6
			\leq \norm{\partial_t W\partial_t \cK}_{L^2(0,T;L^2)}
			\leq T^\frac12\norm{\partial_t W}_{L^\infty(0,T;L^4)} \norm{\partial_t \cK}_{L^\infty(0,T;L^4)}
			\leq C(R) T^\onehalf,
		\end{align*}
		which completes the estimates of $ F_2 $ in $ H^2(0,T;H^{-1}(\Sigma)) $. Consequently, one obtains the control
		\begin{equation*}
			\norm{F_2}_{\wtilde{\sY}_T^2} 
			\leq C(R,T) + C(R,\norm{h_0}_{H^4}).
		\end{equation*}
		
		\textbf{Estimate for $ \normm{F^3}_{\wtilde{\sY}_T^3} $.} Recall $ \wtilde{\sY}_T^3 = W^{1,1}(0,T; H^{1}(\Sigma))\cap H^1(0,T;H^{-1}(\Sigma))
		$ and	
		\begin{align*}
			F^3 & = \gamma(h)\big(\cK (\cK^2/2 - 2K_h))
			+ \kappa_0(2K_h - \cK \kappa_0/2) \big) \\
			& \quad 
			+ \Pi (\gamma(h)\cK - \gamma(h_0)\cK_0) 
			- 2 \gamma(h)\mu \bH_{\Gamma,h} : \Big(
			(\nabla_h \bV)
			+ \bH_{\Gamma,h}^\top W
			\Big)
			+\gamma(h)\bH_{\Gamma,h}\bV\cdot\bV.
		\end{align*}
		First, note that, thanks to the regularity of $h$, 
		\begin{align*}
			\norm{\gamma(h)}_{W^{1,\infty}(0,T;L^\infty)}\leq C \norm{\gamma(h)}_{W^{1,\infty}(0,T;H^2)}\leq C(R).
		\end{align*}
		Now, we start from an estimate in $L^2(0,T;H^1(\Sigma))\hookrightarrow L^1(0,T;H^1(\Sigma))\cap L^2(0,T;H^{-1}(\Sigma))$. We have
		\begin{align*}
			\norm{\gamma(h)\big(\cK (\cK^2/2 - 2K_h))
				+ \kappa_0(2K_h - \cK \kappa_0/2) \big)}_{L^2(0,T;H^1)}
			\leq C(R)T^{\frac12},
		\end{align*}
		since $\cK\in L^\infty(0,T;H^3(\Sigma))$.
		Analogously,
		\begin{align*}
			&\norm{\Pi (\gamma(h)\cK - \gamma(h_0) \cK_0)}_{L^2(0,T;H^1)} \\
			&\quad  \leq C(R) \norm{\Pi}_{L^\infty(0,T;H^2)} \big(\norm{\cK-\cK_0}_{L^2(0,T;H^2)}
			+ \norm{\gamma(h)-\gamma(h_0)}_{L^2(0,T;H^2)}\big)
			\leq C(R)T^{\frac12}.
		\end{align*} 
		Similarly, since also $W\in L^\infty(0,T;H^3(\Sigma))$ and $\bV\in L^2(0,T;\bH^4(\Sigma)) \cap H^1(0,T;\bH^2(\Sigma)) \hookrightarrow L^\infty(0,T;\bH^3(\Sigma))$, we have 
		\begin{align*}
			\norm{- 2 \gamma(h) \mu \bH_{\Gamma,h} : \Big(
				(\nabla_h \bV)
				+ \bH_{\Gamma,h}^\top W
				\Big)  
				+\gamma(h) \bH_{\Gamma,h}\bV\cdot\bV}_{L^1(0,T;H^1)}\leq C(R)T
		\end{align*}
        
		Now we consider the time derivative of $F^3$. We need to estimate it in $L^1(0,T;H^1(\Sigma))\cap L^2(0,T;H^{-1}(\Sigma))$ or $L^2(0,T;H^1(\Sigma))$. First, we have
		\begin{align*}
			\norm{\partial_t\big(\gamma(h)(\cK (\cK^2/2 - 2K_h))
				+ \kappa_0(2K_h - \cK \kappa_0/2) \big)}_{L^2(0,T;H^1)} 
			\leq C(R)T^{\frac12},
		\end{align*}
		which is immediate since $\cK\in W^{1,\infty}(0,T;H^1(\Sigma))\cap L^\infty(0,T;H^3(\Sigma))$ and $h\in W^{1,\infty}(0,T;H^3(\Sigma))\cap L^\infty(0,T;H^5(\Sigma))$. We only note that we have
		\begin{align*}
			\norm{\partial_t\cK^3}_{L^2(0,T;H^1)}&\leq CT^{\frac12}\norm{\cK}_{L^\infty(0,T;L^\infty)}^2\norm{\partial_t\cK}_{L^\infty(0,T;H^1)}\\
			&\leq CT^{\frac12}\norm{\cK}_{L^\infty(0,T;H^2)}^2\norm{\partial_t\cK}_{L^\infty(0,T;H^1)}
			\leq C(R)T^{\frac12}.
		\end{align*}
		Proceeding in the estimates, again due to $\cK\in W^{1,\infty}(0,T;H^1(\Sigma))\cap L^\infty(0,T;H^3(\Sigma))$ and $\Pi\in L^\infty(0,T;H^2(\Sigma))\cap H^1(0,T;H^1(\Sigma))$, and recalling \eqref{wK} with $\theta\in(\onehalf,1)$, so that $ 1+2\theta > d/2 $, it follows from \eqref{eq:H1} that
        \begin{align*}
			&\norm{\pt (\Pi (\gamma(h) \cK - \gamma(h_0) \cK_0))}_{L^2(0,T;H^1)}
			\leq C \norm{\pt\Pi} _{L^2(0,T;H^1)} \norm{\gamma(h) \cK-\gamma(h_0) \cK_0}_{L^\infty(0,T;H^{1+2\theta})}\\
			& \qquad\qquad+ C T^{\frac12} \norm{\Pi}_{L^\infty(0,T;H^2)} \big(\norm{\pt\cK}_{L^\infty(0,T;H^1)} + \norm{\pt h}_{L^\infty(0,T;H^1)}\big)
			\leq C(R)(T^{1-\theta} + T^{\frac12}).
		\end{align*}
		Then again by \eqref{eq:H1}, we have
		\begin{align}
			\nonumber& \norm{\pt\Big( 2 \gamma(h) \mu \bH_{\Gamma,h} : \Big(
				(\nabla_h \bV)
				+ \bH_{\Gamma,h}^\top W
				\Big) \Big)}_{L^1(0,T;H^1)} \\
			&\quad \leq 
			CT\norm{\pt\bH_{\Gamma,h}}_{L^\infty(0,T;H^1)} 
			\norm{
				(\nabla_h \bV)
				+ \bH_{\Gamma,h}^\top W}_{L^\infty(0,T;H^2)}\nonumber\\&
			\qquad+C\norm{\bH_{\Gamma,h}}_{L^\infty(0,T;H^2)}
			\norm{
				\pt(\nabla_h \bV)
				+ \pt(\bH_{\Gamma,h}^\top W)}_{L^1(0,T;H^1)}.\label{long}
		\end{align}
		Note that here we essentially address the critical term involving $\nabla_\Sigma \pt \bV$ as below:
		\begin{align}\label{eq:nabla-pt-V}
			& \norm{
				\pt(\nabla_h \bV)
				+ \pt(\bH_{\Gamma,h}^\top W)}_{L^1(0,T;H^1)}\\&
			\quad \leq CT\norm{ 
				\pt\bM(h)}_{L^\infty(0,T;H^2)}\norm{\nabla_\Sigma \bV}_{L^\infty(0,T;H^1)}
			+CT^\onehalf\norm{ 
				\bM(h)}_{L^\infty(0,T;H^2)} \norm{\nabla_\Sigma\pt \bV
			}_{L^2(0,T;H^1)}\nonumber\\&\qquad
			+T\norm{ \pt\bH_{\Gamma,h}}_{L^\infty(0,T;H^1)} \norm{W}_{L^\infty(0,T;H^2)}
			+T\norm{ \bH_{\Gamma,h}}_{L^\infty(0,T;H^2)}\norm{\pt W}_{L^\infty(0,T;H^1)}
			\leq C(R)(T^\onehalf + T), \nonumber
		\end{align}
		where we used \eqref{eq:H1}, together with the regularity of $W,h,\bV$, in particular, $\pt\bV\in L^2(0,T;\bH^2(\Sigma)) \cap H^1(0,T;\bL^2(\Sigma)) \hookrightarrow C([0,T];\bH^1(\Sigma))$, $W\in W^{1,\infty}(0,T;H^1(\Sigma))\cap L^\infty(0,T;H^3(\Sigma))$. 
        This entails, from estimate \eqref{long} above, that
        \begin{align*}
			& \norm{\pt\Big( 2 \gamma(h) \mu \bH_{\Gamma,h} : \Big(
				(\nabla_h \bV)
				+ \bH_{\Gamma,h}^\top W
				\Big) \Big)}_{L^1(0,T;H^1)}\leq C(R)(T^\onehalf+T).	
		\end{align*}
		Moreover, it holds from Lemma \ref{lem:multiplication-negative} that
		\begin{align*}
			& \norm{\pt\Big( 2 \gamma(h) \mu \bH_{\Gamma,h} : \Big(
				(\nabla_h \bV)
				+ \bH_{\Gamma,h}^\top W
				\Big) \Big)}_{L^2(0,T;H^{-1})} \\
			&\quad \leq 
			CT^\onehalf\norm{\pt\bH_{\Gamma,h}}_{L^\infty(0,T;H^1)} 
			\norm{
				(\nabla_h \bV)
				+ \bH_{\Gamma,h}^\top W}_{L^\infty(0,T;H^2)}\\&
			\qquad+CT^\onehalf\norm{\bH_{\Gamma,h}}_{L^\infty(0,T;H^2)}
			\norm{
				\pt(\nabla_h \bV)
				+ \pt(\bH_{\Gamma,h}^\top W)}_{L^\infty(0,T;H^{-1})}
            \leq C(R) T^\onehalf,
		\end{align*}
		where all terms are bounded due to regularities we have.
        
		In a same way, we derive
		\begin{align*}
			\norm{\partial_t(\gamma(h)\bH_{\Gamma,h}\bV\cdot\bV)}_{L^2(0,T;H^1)}
			\leq C(R)T^\onehalf,
		\end{align*}
		
		Summing up all these estimates, we end up with 
		\begin{align*}
			\norm{F^3}_{\wtilde{\sY}_T^3}
			\leq C(R)T^\frac12 +C_0,
		\end{align*}
		where $C_0>0$ depends only on the initial values, as desired.
		
		\textbf{Estimate for $ \normm{F^4}_{\wtilde{\sY}_T^4} $.} For $ \wtilde{\sY}_T^4 = W^{1,1}(0,T; H^{1}(\Sigma))
		\cap W^{1,p}(0,T; H^{-1}(\Sigma)) $,   with $p>2$, we estimate
		\begin{align*}
			F^4 = -\gamma(h) W \bH_{\Gamma,h} : \bH_{\Gamma,h}^\top.
		\end{align*}
		First, in an analogous way to the estimates above, we can see that it holds 
        \begin{align*}
            \norm{F^4}_{L^p(0,T;H^1)} \leq
            \norm{\gamma(h) W \bH_{\Gamma,h} : \bH_{\Gamma,h}^\top}_{L^p(0,T;H^1)}\leq C(R)T^\frac1p \quad \text{ for } p > 2
        \end{align*}
		Moreover, it holds
		\begin{align*}
			\norm{\pt( \gamma(h) W \bH_{\Gamma,h} : \bH_{\Gamma,h}^\top)}_{L^1(0,T;H^1)} 
            \leq T^\onehalf \norm{\pt( \gamma(h) W \bH_{\Gamma,h} : \bH_{\Gamma,h}^\top)}_{L^2(0,T;H^1)} 
			\leq C(R)T,
		\end{align*}
		where we used \eqref{eq:H1}, \eqref{eq:Hk}, $W\in L^\infty(0,T;H^3(\Sigma))\cap W^{1,\infty}(0,T;H^1(\Sigma))$ as well as the regularity of $h$. By \eqref{eq:multiplication-negative}, \eqref{eq:Hk}, and the regularity of $W,h$, one infers
		\begin{align*}
			&\norm{\pt( \gamma(h) W \bH_{\Gamma,h} : \bH_{\Gamma,h}^\top)}_{L^p(0,T;H^{-1})}
			\leq C(R)T^\frac1p.
		\end{align*}
		
		To sum up, we have shown that 
		\begin{align}
			\norm{F^4}_{\wtilde{\sY}_T^4}\leq C(R)T^\frac1p+ C_0\label{sd1}
		\end{align}
                for all $T\in (0,1]$.

		\textbf{Estimate for $ \normm{F^5}_{\wtilde{\sY}_T^5} $.}
		By definition, $ \wtilde{\sY}_T^5 = L^\infty(0,T; H^{3}(\Sigma)) \cap\allowbreak W^{1,\infty}(0,T; H^{1}(\Sigma)) \cap\allowbreak {\color{black} W^{2,p}(0,T; \bH^{-1}(\Sigma))} $, for some $p>2$, and
		\begin{align*}
			F^5 & = 	(\bc(h_0,\nabla_\Sigma h_0)-\bc(h,\nabla_\Sigma h)): \nabla_\Sigma^2 h+g(h,\nabla_\Sigma h)-D_{h,\nabla_\Sigma h}g(h_0,\nabla_\Sigma h_0)\cdot (h,\nabla_\Sigma h)\\&\quad -\lambda\left(\int_0^t \tfrac W {\beta(h)}\d s
				+h_0\right).
		\end{align*}
		We start with the $L^\infty(0,T;H^3)$-norm. 
		First observe that 
		\begin{align*}
			& g(h,\nabla_\Sigma h)-g(h_0,\nabla_\Sigma h_0)-D_{h,\nabla_\Sigma h}g(h_0,\nabla_\Sigma h_0)\cdot (h-h_0,\nabla_\Sigma (h-h_0))\\&\quad=\frac 1 2 \int_0^1 D^{2}_{h,\nabla_\Sigma h}g(\vartheta_s,\zeta_s)(h-h_0,\nabla_\Sigma (h-h_0))\cdot (h-h_0,\nabla_\Sigma (h-h_0))\sd s
			\eqqcolon \mathfrak{g}(h,\nabla_\Sigma h),
		\end{align*}
		with $\vartheta_s= s h_0+(1-s)h$ and $\zeta_s=s\nabla_\Sigma h_0+(1-s)\nabla_\Sigma h$, $s\in[0,1]$. Therefore, we immediately infer, since $h\in L^\infty(0,T;H^5(\Sigma))\cap W^{1,\infty}(0,T;H^3(\Sigma))\hookrightarrow C^\onehalf([0,T];H^4(\Sigma)$, and by \eqref{eq:Hk} with $ k=3 $,
		\begin{align}
			\norm{\mathfrak{g}(h,\nabla_\Sigma h)}_{L^\infty(0,T;H^3)}\leq 
			C(R)\norm{(h-h_0,\nabla_\Sigma (h-h_0))}_{L^\infty(0,T;H^3)}^2
			\leq C(R)T^\onehalf.\label{basic1}
		\end{align}
		Therefore, we have
		\begin{align*}
			\norm{g(h,\nabla_\Sigma h)-D_{h,\nabla_\Sigma h}g(h_0,\nabla_\Sigma h_0)\cdot (h,\nabla_\Sigma h)}_{L^\infty(0,T;H^3)}
			\leq C(R)T^\onehalf+C(h_0).
		\end{align*}
		Similarly, we derive
		\begin{align*}
			&\nonumber \norm{(\bc(h,\nabla_\Sigma h)-\bc(h_0,\nabla_\Sigma h_0)):\nabla_\Sigma^2h}_{L^\infty(0,T;H^3)}\\
			&\quad \leq C\norm{\bc(h,\nabla_\Sigma h)-\bc(h_0,\nabla_\Sigma h_0)}_{L^\infty(0,T;H^3)} \norm{\nabla_\Sigma^2h}_{L^\infty(0,T;H^3)}\leq C(R)T^\onehalf,
		\end{align*}
                where we used
		\begin{align}
			\norm{\bc(h,\nabla_\Sigma h)-\bc(h_0,\nabla_\Sigma h_0)}_{L^\infty(0,T;H^3)}. \label{tg1}
		\end{align}
		Also, we have, recalling the regularity of $W$,
			\begin{align*}
				\norm{\lambda\left(\int_0^t \tfrac W {\beta(h)}\d s
					+h_0\right)}_{L^\infty(0,T;H^3)}
				\leq \lambda C(R)T(\norm{ W}_{L^\infty(0,T;H^3)}+\norm{h_0}_{H^3})\leq  \lambda C(R)T.
		\end{align*}
		Let us proceed with the $L^\infty(0,T;H^1)$-norm of $\partial_t F^5$. First, we have, by \eqref{eq:H1}, and recalling the definition of $\bc$ and that $h\in L^\infty(0,T;H^5) \cap W^{1,\infty}(0,T;H^3) \hookrightarrow C^{1/2}([0,T];H^4(\Sigma))$,
		\begin{align*}
			\norm{\pt \bc(h,\nabla_\Sigma h):\nabla_\Sigma^2 h}_{L^\infty(0,T;H^1)}
			& \leq C\norm{\pt \bc(h,\nabla_\Sigma h)}_{L^\infty(0,T;H^1)}\norm{\nabla_\Sigma^2 h}_{L^\infty(0,T;H^2)}\\
			& \leq C(R) T^\onehalf + C(R,\norm{h_0}_{H^4}),
		\end{align*}
		where we have exploited $ \norm{\nabla_\Sigma^2 h}_{L^\infty(0,T;H^2)} \leq \norm{\nabla_\Sigma^2h-\nabla_\Sigma^2h_0}_{L^\infty(0,T;H^2)} + \norm{\nabla_\Sigma^2h_0}_{L^\infty(0,T;H^2)}$. Moreover, it holds from \eqref{eq:H1} and \eqref{tg1} that
		\begin{align*}
			& \norm{(\bc(h,\nabla_\Sigma h)-\bc(h_0,\nabla_\Sigma h_0)):\pt\nabla_\Sigma^2 h}_{L^\infty(0,T;H^1)}
			\\&\quad \leq \norm{ \bc(h,\nabla_\Sigma h)-\bc(h_0,\nabla_\Sigma h_0)}_{L^\infty(0,T;H^2)}\norm{\pt\nabla_\Sigma^2 h}_{L^\infty(0,T;H^1)}
			\leq 
			C(R)T^\onehalf.
		\end{align*}
		Now we derive from \eqref{eq:H1} that
		\begin{align*}
			&\norm{\partial_t \mathfrak{g}(h,\nabla_\Sigma h)}_{L^\infty(0,T;H^1)} 
			=\norm{(D_{h,\nabla_\Sigma h}g(h,\nabla_\Sigma h)-D_{h,\nabla_\Sigma h}g(h_0,\nabla_\Sigma h_0))\cdot (\pt h,\pt \nabla_\Sigma h))}_{L^\infty(0,T;H^1)}
			\\&\qquad
			\leq C\norm{D_{h,\nabla_\Sigma h}g(h,\nabla_\Sigma h)-D_{h,\nabla_\Sigma h}g(h_0,\nabla_\Sigma h_0)}_{L^\infty(0,T;H^1)}\norm{ (\pt h,\pt \nabla_\Sigma h))}_{L^\infty(0,T;H^2)}\\&\qquad
			\leq C\norm{h - h_0}_{L^\infty(0,T;H^3)}\norm{\pt h}_{L^\infty(0,T;H^3)}
			\leq C(R)T.
		\end{align*}
		Then, again recalling the regularity of $W$ and $h$, we have by the Fundamental Theorem of Calculus that
			\begin{align*}
				& \norm{\lambda \pt \left(\int_0^t \tfrac{{W}}{\beta( h)}\d s+h_0\right)}_{L^\infty(0,T;H^1)}\\&
				\quad \leq  C\lambda\norm{\tfrac{W_0}{\beta( h_0)}}_{H^1}+\lambda C(R)T\norm{\pt  W}_{L^\infty(0,T;H^1)}+\lambda C(R)T\norm{\pt  h}_{L^\infty(0,T;H^2)}
				\leq C(R)T+\lambda C_1\norm{W_0}_{H^1},
		\end{align*}
		where $ C_1>0 $ depends only on $ \norm{h_0}_{H^4} \leq \eps_1 \leq 1 $.
		To conclude, we need to study the $L^p(0,T;H^{-1})$ norm of $\ptt F^5$. In particular, first we have
		\begin{align}
			\nonumber	&\partial_{tt}((\bc(h,\nabla_\Sigma h)-\bc(h_0,\nabla_\Sigma h_0)):\nabla_\Sigma^2 h)
			= \partial_{tt}(\bc(h,\nabla_\Sigma h)-\bc(h_0,\nabla_\Sigma h_0)):\nabla_\Sigma^2 h\\&\qquad
			+2\partial_{t}(\bc(h,\nabla_\Sigma h)-\bc(h_0,\nabla_\Sigma h_0)):\partial_t\nabla_\Sigma^2 h
			+(\bc(h,\nabla_\Sigma h)-\bc(h_0,\nabla_\Sigma h_0)):\partial_{tt}\nabla_\Sigma^2 h.\label{bbb}
		\end{align}
		Note that
		\begin{align*}
                  &\partial_{t}(\bc(h,\nabla_\Sigma h)-\bc(h_0,\nabla_\Sigma h_0))=D_{h,\nabla_\Sigma h}\bc(h,\nabla_\Sigma h)(\partial_{t}h, \partial_{t}\nabla_\Sigma h), \\
                  & \partial_{tt}(\bc(h,\nabla_\Sigma h)-\bc(h_0,\nabla_\Sigma h_0))\\&\quad =D^2_{h,\nabla_\Sigma h}\bc(h,\nabla_\Sigma h)(\partial_{t}h, \partial_{t}\nabla_\Sigma h)\cdot (\partial_{t}h, \partial_{t}\nabla_\Sigma h)+D_{h,\nabla_\Sigma h}\bc(h,\nabla_\Sigma h)(\partial_{tt} h,\partial_{tt}\nabla_\Sigma h).
		\end{align*}
		Hence
		\begin{align*}
			&\norm{\partial_{tt}(\bc(h,\nabla_\Sigma h)-\bc(h_0,\nabla_\Sigma h_0)):\nabla_\Sigma^2 h}_{L^p(0,T;H^{-1})}\\
			&\quad \leq 
			C\norm{D^2_{h,\nabla_\Sigma h}\bc(h,\nabla_\Sigma h)(\partial_{t}h, \partial_{t}\nabla_\Sigma h)\cdot (\partial_{t}h, \partial_{t}\nabla_\Sigma h):\nabla_\Sigma^2 h}_{L^p(0,T;L^2)}\\&\qquad+C\norm{D_{h,\nabla_\Sigma h}\bc(h,\nabla_\Sigma h)(\partial_{tt} h,\partial_{tt}\nabla_\Sigma h):\nabla_\Sigma^2 h}_{L^p(0,T;L^2)}\\&
			\quad\leq C(R)T^\frac1p\norm{(\partial_{t}h, \partial_{t}\nabla_\Sigma h)}^2_{L^\infty(0,T;L^4)}\norm{\nabla_\Sigma h^2}_{L^\infty(0,T;L^2)}+C(R)\norm{\partial_{tt}h}_{L^p(0,T;H^1)}\norm{\nabla_\Sigma^2 h}_{L^\infty(0,T;L^\infty)}\\&
			\quad \leq C(R)T^\frac1p+C(R)\norm{h}_{L^\infty(0,T;H^4)}
			\leq C(R)(T^\frac1p+T^\frac12)+C(R)\norm{h_0}_{H^4}.
		\end{align*}
		Then we have, recalling $\pt h\in L^\infty(0,T;H^3(\Sigma))$, 
		\begin{align*}
			&\norm{\partial_{t}(\bc(h,\nabla_\Sigma h)-\bc(h_0,\nabla_\Sigma h_0)):\pt\nabla_\Sigma^2 h}_{L^p(0,T;H^{-1})}\\&\quad \leq \norm{D_{h,\nabla_\Sigma h}\bc(h,\nabla_\Sigma h)(\partial_{t}h, \partial_{t}\nabla_\Sigma h):\pt\nabla_\Sigma^2 h}_{L^p(0,T;L^2)}
			\\& \quad
			\leq T^\frac1p C(R)\norm{\pt h}_{L^\infty(0,T;W^{1,4})}\norm{\pt h}_{L^\infty(0,T;W^{2,4})}
			\leq C(R)T^\frac1p.
		\end{align*}
		To estimate the last term in \eqref{bbb} we use \eqref{eq:multiplication-negative} and \eqref{tg1} and obtain
		\begin{align*}
			& \norm{(\bc(h,\nabla_\Sigma h)-\bc(h_0,\nabla_\Sigma h_0)):\partial_{tt}\nabla_\Sigma^2 h}_{L^p(0,T;H^{-1})} \\
			& \quad \leq 
			\norm{\bc(h,\nabla_\Sigma h)-\bc(h_0,\nabla_\Sigma h_0)}_{L^\infty(0,T;H^3)} \norm{\partial_{tt}\nabla_\Sigma^2 h}_{L^p(0,T;H^{-1})}
			\leq C(R)T^\onehalf.
		\end{align*}
		Finally, we also have
		\begin{align*}
				\norm{\lambda \partial_{tt} \left(\int_0^t \tfrac{{W}}{\beta( h)}\d s+h_0\right)}_{L^p(0,T;H^{-1})}
				\leq  \lambda C(R)T^{\frac1p}\norm{\pt  W}_{L^\infty(0,T;H^{-1})}+\lambda C(R)T^{\frac1p}\norm{\pt  h}_{L^\infty(0,T;H^{-1})}.
		\end{align*}
		We need now to consider the last term. As already observed, it holds
		\begin{align*}
			&\pt (g(h,\nabla_\Sigma h)-D_{h,\nabla_\Sigma h}g(h_0,\nabla_\Sigma h_0)\cdot (h,\nabla_\Sigma h))\\
			&\qquad =(D_{h,\nabla_\Sigma h}g(h,\nabla_\Sigma h)-D_{h,\nabla_\Sigma h}g(h_0,\nabla_\Sigma h_0))\cdot (\pt h,\pt \nabla_\Sigma h)),
		\end{align*}
		so that, taking another time derivative,
		\begin{align*}
			& \ptt (g(h,\nabla_\Sigma h)-D_{h,\nabla_\Sigma h}g(h_0,\nabla_\Sigma h_0)\cdot (h,\nabla_\Sigma h))\\&
			\quad =D^2_{h,\nabla_\Sigma h}g(h,\nabla_\Sigma h)(\pt h,\pt \nabla_\Sigma h)\cdot (\pt h,\pt \nabla_\Sigma h)\\& \qquad
			+ (D_{h,\nabla_\Sigma h}g(h,\nabla_\Sigma h)-D_{h,\nabla_\Sigma h}g(h_0,\nabla_\Sigma h_0))\cdot (\ptt h,\ptt \nabla_\Sigma h)).
		\end{align*}
		Therefore we can estimate as follows, recalling $\pt h\in L^\infty(0,T;H^3)$,
		\begin{align*}
			&\norm{\ptt (g(h,\nabla_\Sigma h)-D_{h,\nabla_\Sigma h}g(h_0,\nabla_\Sigma h_0)\cdot (h,\nabla_\Sigma h))}_{L^p(0,T;H^{-1})}\\&
			\quad\leq \norm{D^2_{h,\nabla_\Sigma h}g(h,\nabla_\Sigma h)(\pt h,\pt \nabla_\Sigma h)\cdot (\pt h,\pt \nabla_\Sigma h)}_{L^p(0,T;L^2)}\\&
			\qquad +\norm{(D_{h,\nabla_\Sigma h}g(h,\nabla_\Sigma h)-D_{h,\nabla_\Sigma h}g(h_0,\nabla_\Sigma h_0))\cdot (\ptt h,\ptt \nabla_\Sigma h))}_{L^p(0,T;L^2)}\\&
			\quad\leq 
			CT^\frac1p\norm{D^2_{h,\nabla_\Sigma h}g(h,\nabla_\Sigma h)}_{L^\infty(0,T;L^\infty)}\norm{\pt h}_{L^\infty(0,T;W^{1,4})}^2\\&
			\qquad +C\norm{D_{h,\nabla_\Sigma h}g(h,\nabla_\Sigma h)-D_{h,\nabla_\Sigma h}g(h_0,\nabla_\Sigma h_0)}_{L^\infty(0,T;L^\infty)}\norm{\ptt h}_{L^p(0,T;H^1)}
			\leq C(R)T^\frac1p +C(R)T,
		\end{align*}
		where in the last step we used the embedding $H^2(\Sigma)\hookrightarrow L^\infty(\Sigma)$. This concludes the proof on the estimate on $F^5$ in the space $\wtilde{\sY}^5_T$, namely we have obtained 
		\begin{align}
			\norm{F^5}_{\wtilde{\sY}_T^5} \leq \big(C(R)T^\frac1p +C(R,\norm{h_0}_{H^4})\big), \label{sd4}
		\end{align}
		where $C(R,\norm{h_0}_{H^4})\to 0$ as $\|h_0\|_{H^4}\to 0$.

                \smallskip
                
		\noindent
		\textbf{Compatibility conditions for $\sF(\cX)$ in the space $\sY_T$.}\\
		We have seen that $\wtilde{\sF}:=(\sF(\cX)_1,\sF(\cX)_2,\sF(\cX)_3,\sF(\cX)_4,\sF(\cX)_5)\in \wtilde{\sY}_T$. To see that $\sF(\cX)\in \sY_T$ we note that the compatibility  \eqref{comp0} is a direct consequence of the assumed compatibility condition in Definition~\ref{compatibility}. 		
		
		\medskip
		
		\noindent
		\textbf{Uniform 
			control on $\sF$.} We have thus shown that 
		\begin{align}
			\norm{\wtilde\sF(\cX)}_{{\wtilde\sY}_T}\leq C(R,T)+C(R,\norm{h_0}_{H^4}) + C_0'\quad \text{for all}\, \cX\in {\mathcal{M}^T_R}\label{finale}
		\end{align}
		where $C(R,T)\to 0$ as $T\to 0$ and $C(R,\norm{h_0}_{H^4})\to 0$ as $\norm{h_0}_{H^4}\to 0$ and $C_0'$ depends only on the initial data.

		\begin{proof}[Proof of Theorem \ref{thm:Boundedness}]
			Let $C_0'>0$ be as in \eqref{finale}. First, we choose $R>2C_0$ and $T_0>0$ such that $\mathcal M^T_{R}$ is nonempty for all $T\in(0,T_0)$ (this means that $R>0$ only depends on the initial data $(\bV_0,K_0,W_0,h_0,\bV_1,h_1)$ in suitable norms). Also, recall that we have assumed $T_0=T_0(R)>0$ such that \eqref{eps0} holds for any $T\in(0,T_0)$.   
			We then choose $R'>0$ such that $\mathcal M^T_{R,R'}$ is nonempty for any $T\in(0,T_0)$ (this means that $R'>0$ only depends on the initial data in suitable norms). Namely, we set 
			\begin{align}
				\norm{h_0}_{H^4}+\norm{h_1}_{W^{2,4}}+ \norm{\bV_0}_{\bW^{2,4}}+\norm{\bV_1}_{\bL^4}\leq \tfrac {R'}4.\label{R'c}
			\end{align}
			
			Also, recalling that, in \eqref{finale}, $C(R,T)\to 0$ as $T\to 0$ and $C(R,\norm{h_0}_{H^4})\to 0 $ as $\norm{h_0}_{H^4}\to 0$, we can reduce the size of $T_0=T_0(R)>0$ and assume $\norm{h_0}_{H^4}\leq \eps$, with $\eps=\eps(R)\in(0,\varepsilon_0)$ small enough, so that, 
			\begin{align}
				2\widetilde C_0(R',T_0)\left(C(R,T)+C(R,\norm{h_0}_{H^4})+C_0+ C_0'\right)\leq 2(C_0+C_0'+1)\widetilde C_0(R',T_0) 
				\label{Rcond}
			\end{align}
                        for all $T\in(0,T_0), \eps\in (0,\eps_0]$,
			where the constant $\wtilde C_0(R',T_0)>0$ is the one appearing in \eqref{fin01}, whereas $C_0$ appears in \eqref{datanorm}. Both constants are independent of $R$ and we choose $R$ so large that $2(C_0+C_0'+1)\widetilde C_0(R',T_0) < R$.
			From Theorem \ref{strongex}, it holds that, given $\overline\cX\in \mathcal M^T_{R,R'}$, the operator
			$$
			\sA_{\overline{\cX}}^{-1}: \sY_{T} \to \sX_{T}
			$$
			is linear, well-defined and bounded uniformly from $\sY_T$ to $\sX_T$, giving in particular, from \eqref{datanorm},  \eqref{finale} and \eqref{Rcond}, that
			\begin{align}
				\norm{\sA_{\overline{\cX}}^{-1}\sF(\cX)}_{\sX_{T}}&\leq \wtilde C_0(R',T_0)\exp(C(R,T_0)\sqrt{T})\norm{\sF(\cX)}_{\sY_{T}}
				\leq 2\wtilde C_0(R',T_0)(C_0+ C_0'+1) < R
				\label{fin01b}
			\end{align}
			for all $T\in (0,T_0']$, all $\overline\cX\in \mathcal M^T_{R,R'}$, and all $\cX\in \mathcal M^T_R$, where we have chosen $T_0'<T_0$ small enough so that $\exp(C(R,T_0)\sqrt{T_0'})\leq 2$.
			
			To conclude the proof, it is enough to show that there exists $T_0''\in(0,T_0')$ such that, if $T<T_0''$, then $\mathcal M^T_R\subset \mathcal M^T_{R,R'}$. Indeed, from this we immediately have that the map 
			$\sA^{-1}_{\overline \cX}\sF$ is a self map on $\mathcal M^T_R$ for any $\overline \cX\in \mathcal M^T_R$, with $T\in (0,T_0'')$. This is indeed easy to observe since the norms controlled by $R'$ in the definition of $\mathcal M^T_{R,R'}$ are lower-order with respect to the ones controlled in $\mathcal M^T_R$, and thus, for any $\cX\in \mathcal M^T_R$, there exists $\alpha\in (0,1]$ such that, recalling \eqref{R'c}, 
			\begin{align*}
				\norm{h}_{C([0,T];H^4)\cap C^1([0,T];W^{2,4})}&\leq CT^\alpha\norm{h}_{\sX_T^5}+\norm{h_0}_{H^4}+\norm{h_1}_{W^{2,4}}\leq CT^\alpha R+\tfrac{R'}{4},\\
				\norm{\bV}_{C([0,T];\bW^{2,4})\cap C^1([0,T];\bL^4)\cap H^1(0,T;\bW^{1,4})}&\leq CT^\alpha\norm{\bV}_{\sX_T^1}+\norm{\bV_0}_{\bW^{2,4}}+\norm{\bV_1}_{\bL^4} \leq CT^\alpha R+\tfrac {R'}4.
			\end{align*}
			Therefore, by setting $T_0''<\left(\tfrac{R'}{4CR}\right)^\frac1\alpha$, we can conclude the desired inclusion $\mathcal M_{R}^T\subset M^T_{R,R'}$, for any $T\in (0,T_0'')$.
			
			This completes the proof of Theorem \ref{thm:Boundedness}.
		\end{proof}

		\subsection{Lipschitz estimate in lower-order metric}
		\label{sec:nonlinear-L}
		In view of the definition of $\sF$ with $F^i$, $i = 1,...5$, cf. \eqref{eq:F1}-\eqref{eq:F5}, we need to show the estimates
		\begin{equation*}
			\norm{F^i(\cX_1) - F^i(\cX_2)}_{\sY_{T,\ell}}
			\leq \big(C(R,T)+C(R,\norm{h_0}_{H^4})\big) \norm{\cX_1 - \cX_2}_\ell, \quad i = 1,...5,
		\end{equation*}
		for $ \cX_1,\cX_2\in {\mathcal{M}^T_R} $, where $C(R,T)\to 0$ as $T\to 0$ and $C(R,\norm{h_0}_{H^4})\to 0$ as $\norm{h_0}_{H^4} \to 0$. Note that, due to the definition of  ${\mathcal{M}^T_R}$ we know that $\cX_1|_{t=0}=\cX_2|_{t=0}$. Also, due to regularity of $\cX_i$ and the initial data, whenever in $\sY_{T,\ell}$ we find some $C_w([0,T];X)$ norm, $X$ generic Banach space, this can be simply obtained by controlling the corresponding $L^\infty(0,T;X)$ norm, since the weak continuity in time is automatic.
				
		\textbf{Estimate for $ \normm{F^1(\cX_1) - F^1(\cX_2)}_{\wtilde\sY_{T,\ell}^1} $.} Recalling the expression of $F^1$ as in \eqref{eq:F1}, we find
		\begin{align*}
			& F^1(\cX_1) - F^1(\cX_2)
			= (\bV_1 - \bV_2) \cdot (\bM(h_1) \nabla_\Sigma) \bV_1 
			+ \bV_2 \cdot (\bM(h_1) - \bM(h_2)) \nabla_\Sigma) \bV_1\\
			&\quad + \bV_2 \cdot (\bM(h_2) \nabla_\Sigma) (\bV_1 - \bV_2) - \big(\bM(h_1) - \bM(h_2)\big) \nabla_\Sigma \Pi_1
			+ \big(\bP_\Sigma - \bM(h_2)\big)(\nabla_\Sigma \Pi_1 - \nabla_\Sigma \Pi_2) \\
			& \quad - \mu (L_\Sigma \bV_1 - L_\Sigma \bV_2)
				+ \mu(B_{h_1} \bV_1 - B_{h_2} \bV_2)
			+ \mu (K_{h_1} - K_{h_2}) \bV_1
			+ \mu (K_{h_2}) (\bV_1 - \bV_2) \\
			& \quad + \mu (\bM(h_1) - \bM(h_2)) \nabla_\Sigma(W_1 \cK_1)
			+ \mu \bM(h_2) \nabla_\Sigma(W_1 \cK_1 - W_2 \cK_2) \\
			& \quad - 2 \mu \big(\cK_1 \bP_{h_1} - \cK_2 \bP_{h_2}\big) (\bM(h_1) \nabla_\Sigma) W_1 
			+ 2 \mu \big(\bH_{\Gamma,h_1} - \bH_{\Gamma,h_2}\big) (\bM(h_1) \nabla_\Sigma) W_1 \\
			& \quad 
			- 2 \mu (\cK_2 \bP_{h_2} - \bH_{\Gamma,h_2}) \big((\bM(h_1) \nabla_\Sigma) W_1 - (\bM(h_2) \nabla_\Sigma) W_2\big) - 2 (W_1 - W_2) \bH_{\Gamma,h_1} \bV_1\\
			&\quad - W_2 \big(\bH_{\Gamma,h_1} \bV_1 - \bH_{\Gamma,h_2} \bV_2\big)  + (W_1 - W_2) \bM(h_1) \nabla_\Sigma W_1
			+ W_2 \big(\bM(h_1) \nabla_\Sigma W_1 - \bM(h_2) \nabla_\Sigma W_2\big).
		\end{align*}
		Then it holds by the product estimates for negative Sobolev sapces \eqref{eq:multiplication-negative}
		\begin{align*}
			& \norm{(\bV_1 - \bV_2) \cdot (\bM(h_1) \nabla_\Sigma) \bV_1}_{L^2(0,T;H^{-1})} 
			\leq C\norm{\bV_1 - \bV_2}_{L^2(0,T;H^{-1})} \norm{(\bM(h_1) \nabla_\Sigma) \bV_1}_{L^\infty(0,T;H^{2})} \\
			& \qquad \quad \leq C\norm{\bV_1 - \bV_2}_{L^2(0,T;H^{-1})} \norm{\bM(h_1)}_{L^\infty(0,T;H^{2})}
			\norm{\nabla_\Sigma \bV_1}_{L^\infty(0,T;H^{2})} 
			\leq C(R) T^\onehalf \norm{\cX_1 - \cX_2}_\ell, 
		\end{align*}
		for $\cX_1, \cX_2 \in {\mathcal{M}^T_R}$,  due to  $\bV_1 \in L^\infty(0,T;\bH^3(\Sigma))$, $\nabla h_1 \in L^\infty(0,T;H^4(\Sigma))$, and
		\begin{align}
			\label{eq:V1-V2-H-1}
			\norm{\bV_1 - \bV_2}_{L^\infty(0,T;H^{-1})}
			\leq T^\onehalf \Big(\int_0^T \norm{\pt \bV_1 - \pt \bV_2}_{H^{-1}}^2 \dt\Big)^\onehalf
			\leq T^\onehalf \norm{\cX_1 - \cX_2}_\ell,
		\end{align}
		via the fundamental theorem of calculus for Sobolev functions.
		On noting
		\begin{align*}
			H^1(0,T;\bH^{-1}(\Sigma))\cap L^2(0,T;\bH^1(\Sigma))\hookrightarrow 
			L^\infty(0,T; \bL^2(\Sigma)), 
		\end{align*}
		we have
		\begin{align*}
			& \norm{\bV_2 \cdot (\bM(h_2) \nabla_\Sigma) (\bV_1 - \bV_2)}_{L^2(0,T;H^{-1})} \\
			& \quad \leq C\normm{\bM(h_2)^\top \bV_2}_{L^\infty(0,T;H^2)} \norm{\nabla_\Sigma \bV_1 - \nabla_\Sigma \bV_2}_{L^2(0,T;H^{-1})}
			\leq C(R) T^\onehalf \norm{\cX_1 - \cX_2}_\ell.
		\end{align*}
		
		We now recall the embedding 
		\begin{align*}
			\wtilde{\sX}_{T,\ell}^5
			\hookrightarrow
			C^{(1 - 1/p)(1 - \theta)}([0,T]; H^{2\theta}(\Sigma)),
		\end{align*}
		for all $0 \leq \theta < 1$, by means of interpolation theory. We thus find
		\begin{align*}
			\norm{\nabla_\Sigma h_1 - \nabla_\Sigma h_2}_{L^\infty(0,T;H^{2\theta-1})}
			\leq CT^{(1-1/p)(1-\theta)} \norm{h_1 - h_2}_{\widetilde\sX_{T,\ell}^5} \text{ for } h_1,h_2 \in \widetilde\sX_{T,\ell}^5 \text{ with } h_1|_{t=0} = h_2|_{t=0}.
		\end{align*}
		This implies particularly
		\begin{gather}
			\label{eq:h1-h2-Linfty}
			\norm{\nabla_\Sigma h_1 - \nabla_\Sigma h_2}_{L^\infty(0,T;H^{-1})}
			\leq C(R) T^{1-\frac 1 p} \norm{\cX_1 - \cX_2}_\ell,\\
			\label{eq:h1-h2-L2}
			\norm{\nabla_\Sigma h_1 - \nabla_\Sigma h_2}_{L^\infty(0,T;L^2)}
			\leq C(R) T^{\onehalf(1-\frac 1 p)} \norm{\cX_1 - \cX_2}_\ell.
		\end{gather}
		Then it follows from \eqref{eq:h1-h2-Linfty}, \eqref{eq:h1-h2-L2} and $ h_i \in \widetilde{\sX}_{T}^5 $ that
		\begin{gather}
			\label{eq:M1-M2-Linfty}
			\norm{\bM(h_1) - \bM(h_2)}_{L^\infty(0,T;H^{-1})}
			\leq C(R) T^{1-\frac 1 p} \norm{\cX_1 - \cX_2}_\ell,
			\\
			\label{eq:M1-M2-L2}
			\norm{\bM(h_1) - \bM(h_2)}_{L^\infty(0,T;L^2)}
			\leq C(R) T^{\onehalf(1-\frac 1 p)} \norm{\cX_1 - \cX_2}_\ell.
		\end{gather}
		Note that same estimates holds for $ \bP_h $ as well by definition in Section \ref{sec:parametrization}.
		
		Therefore, by \eqref{eq:multiplication-negative}, one infers
		\begin{equation*}
			\norm{\bV_2 \cdot (\bM(h_1) - \bM(h_2)) \nabla_\Sigma) \bV_1 }_{L^2(0,T;H^{-1})}
			\leq C(R) T^{1-\frac 1 p} \norm{\cX_1 - \cX_2}_\ell,
		\end{equation*}
		and
		\begin{equation*}
			\norm{\big(\bM(h_1) - \bM(h_2)\big) \nabla_\Sigma \Pi_1}_{L^2(0,T;H^{-1})}
			\leq C(R) T^{1-\frac 1 p} \norm{\cX_1 - \cX_2}_\ell.
		\end{equation*}
		Note that $h_2 - h_0 \in H^1(0,T;H^3)$ for $\cX_2 \in {\mathcal{M}^T_R}$. We then derive, recalling again \eqref{eq:multiplication-negative},
		\begin{align*}
			& \norm{\big(\bP_\Sigma - \bM(h_2)\big)(\nabla_\Sigma \Pi_1 - \nabla_\Sigma \Pi_2)}_{L^2(0,T;H^{-1})} \\
			& \quad \leq \norm{\bP_\Sigma - \bM(h_2)}_{L^\infty(0,T;H^2)} \norm{\nabla_\Sigma \Pi_1 - \nabla_\Sigma \Pi_2}_{L^2(0,T;H^{-1})}
			\leq C(R) (\|h_0\|_{H^3}+T) \norm{\cX_1 - \cX_2}_\ell.
		\end{align*}

		Similarly, we have, since $\bV_i\in L^2(0,T;\bH^4\Sig)\cap H^1(0,T;\bH^2\Sig)$,
		\begin{align*}
			\norm{\big(\nabla_\Sigma h_1 - \nabla_\Sigma h_2\big) L_\Sigma \bV_i}_{L^2(0,T;H^{-1})}
			&\leq C \norm{\nabla_\Sigma h_1 - \nabla_\Sigma h_2}_{L^\infty(0,T;H^{-1})}\norm{L_\Sigma \bV_i}_{L^2(0,T;H^{2})}\\
			& \leq C(R) T^{1-\frac 1 p} \norm{\cX_1 - \cX_2}_\ell.
		\end{align*}
		Also, we obtain, for $i=1,2$, recalling that $h_1\in W^{1,\infty}(0,T;H^3\Sig))$, which is valid since $h_i\in \wtilde{\sX}_T^5$,
		\begin{align}
			\nonumber
			&\norm{\nabla_\Sigma h_i(L_\Sigma \bV_1 - L_\Sigma \bV_2)}_{L^2(0,T;H^{-1})}
			\\&
			\nonumber
			\quad \leq C(R)(T\norm{h}_{W^{1,\infty}(0,T;H^{3})}+\norm{\ns h_0}_{H^{2}})\norm{\bV_1-\bV_2}_{L^2(0,T;H^1)}
			\\&
			\label{eq:DeltaV1V2}
			\quad \leq \big(C(R,T) + C(R,\norm{h_0}_{H^{3}})\big) \norm{\cX_1 - \cX_2}_\ell,
		\end{align}
                where $C(R,T)\to_{T\to 0} 0$ and $C(R,\norm{h_0}_{H^{3}})\to 0$ as $\norm{h_0}_{H^{3}}\to 0$.
		Furthermore, we record, since $\wtilde{\sX}_{T,\ell}^5\hookrightarrow L^\infty(0,T;H^2(\Sigma))$ and $\wtilde{\sX}_{T,\ell}^1\hookrightarrow  L^\infty(0,T;\bL^2(\Sigma))$, that
		\begin{align*}
			\norm{(\nabla_\Sigma^2 h_1 - \nabla_\Sigma^2 h_2) \nabla_\Sigma \bV_i}_{L^2(0,T;H^{-1})}
			& \leq \norm{\nabla_\Sigma^2 h_1 - \nabla_\Sigma^2 h_2}_{L^2(0,T;L^2)} \norm{\nabla_\Sigma \bV_i}_{L^\infty(0,T;L^\infty)} \\
			& \leq C(R) T^\onehalf \norm{h_1 - h_2}_{\widetilde\sX_{T,\ell}^5}, \\
			\norm{\nabla_\Sigma^2 h_i(\nabla_\Sigma \bV_1 - \nabla_\Sigma \bV_2)}_{L^2(0,T;H^{-1})}
			& \leq \norm{\nabla_\Sigma^2 h_i}_{L^\infty(0,T;H^2)} \norm{\nabla_\Sigma \bV_1 - \nabla_\Sigma \bV_2}_{L^2(0,T;H^{-1})} \\
			& \leq C(R) T^\onehalf \norm{\bV_1 - \bV_2}_{\widetilde\sX_{T,\ell}^1}.
		\end{align*} 
			Note that
			\begin{align*}
				& - (L_\Sigma \bV_1 - L_\Sigma \bV_2)
				+ (B_{h_1} \bV_1 - B_{h_2} \bV_2)
				\\
				& = (B_{h_1} - B_{h_2}) \bV_1
				+ (B_{h_2} - L_{h_2}) (\bV_1 - \bV_2) 
				+ (L_{h_2} - L_\Sigma) (\bV_1 - \bV_2).
			\end{align*}
			We first estimate the last term. Integration by parts 
			and using $H^1(\Sigma) \hookrightarrow L^4(\Sigma)$, we get
			\begin{align*}
				\abs{\inner{(L_{h} - L_\Sigma) \mathbf z}{\bw}}
				\leq C(R) \norm{h}_{H^3} \norm{\mathbf z}_{H^1} \norm{\bw}_{H^1},
			\end{align*}
			which then implies
			\begin{align*}
				\norm{(L_{h_2} - L_\Sigma) (\bV_1 - \bV_2)}_{L^2(0,T;H^{-1})}
				\leq C(R) \left(\norm{h_0}_{H^3} + T\right) \norm{\bV_1 - \bV_2}_{L^2(0,T;H^1)}.
			\end{align*}
			By \eqref{eq:Bh-Lh}, it holds
			\begin{align}
				&(B_{h_1} - B_{h_2}) \bV_1
				 = (L_{h_1} - L_{h_2}) \bV_1
				+ (\bH_{\Gamma,h_1}^2
				-\bH_{\Gamma,h_2}^2)\bV_1
				+2(\bn_{h_1}-\bn_{h_2})
				[\bH_{\Gamma,h_1}:\nabla_{h_1}\bV_1]
				\notag\\
				&\qquad +2\bn_{h_2}
				[(\bH_{\Gamma,h_1}-\bH_{\Gamma,h_2}):
				\nabla_{h_1}\bV_1]
				+2\bn_{h_2}\left[
				\bH_{\Gamma,h_2}:
				((\nabla_\Sigma\bV_1)(M(h_1)-M(h_2))^\top)
				\right]
				\notag\\
				&\qquad+(\bn_{h_1}-\bn_{h_2})
				[(\Div_{h_1}\bH_{\Gamma,h_1})\cdot\bV_1]
				+\bn_{h_2}
				[(\Div_{h_1}\bH_{\Gamma,h_1}
				-\Div_{h_2}\bH_{\Gamma,h_2})\cdot\bV_1].
				\label{eq:error-BhV}
			\end{align}
			Then by definitions above and Lemmata \ref{lem:multiplication-negative} and \ref{lem:Composition}, we find
			\begin{align*}
				\norm{(B_{h_1} - B_{h_2}) \bV_1}_{L^2(0,T;H^{-1})}
				\leq C(R,T) \norm{\cX_1 - \cX_2}_\ell.
			\end{align*}
			Moreover, 
			\begin{align*}
				(B_{h_2} - L_{h_2}) (\bV_1 - \bV_2)
				= \bH_{\Gamma,h_2}^2(\bV_1 - \bV_2) 
				+\bn_{h_2}[2\bH_{\Gamma,h_2}:\nabla_{h_2}(\bV_1 - \bV_2)
				+(\Div_{h_2}\bH_{\Gamma,h_2})\cdot(\bV_1 - \bV_2)].
			\end{align*}
			In the same manner, one derives
			\begin{align*}
				\norm{(B_{h_2} - L_{h_2}) (\bV_1 - \bV_2)}_{L^2(0,T;H^{-1})}
				\leq C(R,T) \norm{\cX_1 - \cX_2}_\ell.
			\end{align*}
			As a consequence, we can conclude that
			\begin{align*}
				\norm{- (L_\Sigma \bV_1 - L_\Sigma \bV_2)
					+ (B_{h_1} \bV_1 - B_{h_2} \bV_2)}_{L^2(0,T;H^{-1})}
				\leq (C(R,T) + \norm{h_0}_{H^3(\Sigma)}) \norm{\cX_1 - \cX_2}_\ell.
			\end{align*}
		
		Upon noticing that $\Psi_h$ is a linear mapping in $h$, and that the Gaussian curvature $K_{h_1}$ has the explicit expression given by \eqref{explicit}, we infer, by the multiplication and composition of Sobolev functions, cf.~Lemmata \ref{lem:multiplication-negative} and \ref{lem:Composition}, that 
		\begin{align}
			\nonumber
			& \norm{\mu (K_{h_1} - K_{h_2}) \bV_1
				+ \mu (K_{h_2}) (\bV_1 - \bV_2)}_{L^2(0,T;H^{-1})} \\
			& \nonumber
			\quad \leq C \norm{K_{h_1} - K_{h_2}}_{L^\infty(0,T;H^{-1})} \norm{\bV_1}_{L^2(0,T;H^2)} 
			+ C \norm{K_{h_2}}_{L^\infty(0,T;H^2)} \norm{\bV_1 - \bV_2}_{L^2(0,T;H^{-1})} \\
			\nonumber
			& \quad \leq C(R) \norm{\nabla_\Sigma^2 h_1 - \nabla_\Sigma^2 h_2}_{L^\infty(0,T;H^{-1})} \norm{\bV_1}_{L^2(0,T;H^2)}
			+ C(R) \norm{\bV_1 - \bV_2}_{L^2(0,T;L^2)} \\
			\label{eq:KV}
			& \quad \leq C(R) T^\onehalf \norm{\cX_1 - \cX_2}_\ell.
		\end{align}
		Also, since $W_i,\cK_i \in \wtilde {\sX}_T^3$, it can be estimated that
		\begin{align*}
			& \norm{\mu (\bM(h_1) - \bM(h_2)) \nabla_\Sigma(W_1 \cK_1)
				+ \mu \bM(h_2) \nabla_\Sigma(W_1 \cK_1 - W_2 \cK_2)}_{L^2(0,T;H^{-1})} \\
			& \quad \leq C \norm{\bM(h_1) - \bM(h_2)}_{L^\infty(0,T;H^{-1})} \norm{\nabla_\Sigma(W_1 \cK_1)}_{L^2(0,T;H^2)}\\
			& \qquad + C \norm{\bM(h_2)}_{L^\infty(0,T;H^2)}
			\norm{\nabla_\Sigma(W_1 \cK_1 - W_2 \cK_2)}_{L^2(0,T;H^{-1})} \\
			& \quad \leq C(R) T^\onehalf \norm{\cX_1 - \cX_2}_\ell,
		\end{align*}
		and 
		\begin{align*}
			& \norm{2 \mu \big(\cK_1 \bP_{h_1} - \cK_2 \bP_{h_2}\big) (\bM(h_1) \nabla_\Sigma) W_1}_{L^2(0,T;H^{-1})} \\
			& \quad \leq C \norm{\cK_1 - \cK_2}_{L^2(0,T;L^2)}
			\norm{\bP_{h_1} (\bM(h_1) \nabla_\Sigma) W_1}_{L^\infty(0,T;L^\infty)}\\
			& \qquad
			+ C \norm{\bP_{h_1} - \bP_{h_2}}_{L^2(0,T;L^2)}
			\norm{\cK_2 (\bM(h_1) \nabla_\Sigma) W_1}_{L^\infty(0,T;L^\infty)}
			\leq C(R) T^\onehalf \norm{\cX_1 - \cX_2}_\ell.
		\end{align*}
		Via a similar argument as for \eqref{eq:KV}, one also derives easily
		\begin{align*}
			\norm{2 \mu \big(\bH_{\Gamma,h_1} - \bH_{\Gamma,h_2}\big) (\bM(h_1) \nabla_\Sigma) W_1}_{L^2(0,T;H^{-1})}
			\leq C(R) T^\onehalf \norm{\cX_1 - \cX_2}_\ell.
		\end{align*}
		We note that 
		\begin{align*}
			(\bM(h_1) \nabla_\Sigma) W_1 - (\bM(h_2) \nabla_\Sigma) W_2
			= ((\bM(h_1) - \bM(h_2)) \nabla_\Sigma) W_1
			+ (\bM(h_2) \nabla_\Sigma) (W_1 - W_2).
		\end{align*}
		By \eqref{eq:M1-M2-Linfty} and $\cX_i \in {\mathcal{M}^T_R}$, one infers
		\begin{align*}
			\norm{2 \mu (\cK_2 \bP_{h_2} - \bH_{\Gamma,h_2}) \big((\bM(h_1) \nabla_\Sigma) W_1 - (\bM(h_2) \nabla_\Sigma) W_2\big)}_{L^2(0,T;H^{-1})}
			\leq C(R) T^\onehalf \norm{\cX_1 - \cX_2}_\ell.
		\end{align*}
		Repeating the arguments above gives rise to 
		\begin{align*}
			& \norm{- 2 (W_1 - W_2) \bH_{\Gamma,h_1} \bV_1
				+ W_2 \big(\bH_{\Gamma,h_1} \bV_1 - \bH_{\Gamma,h_2} \bV_2\big)}_{L^2(0,T;H^{-1})} \\
			& \quad + \norm{(W_1 - W_2) \bM(h_1) \nabla_\Sigma W_1
				- W_2 \big(\bM(h_1) \nabla_\Sigma W_1 - \bM(h_2) \nabla_\Sigma W_2\big)}_{L^2(0,T;H^{-1})}\\
			& \qquad \leq C(R) T^\onehalf \norm{\cX_1 - \cX_2}_\ell.
		\end{align*}
		
		Collecting all the estimates above concludes the estimates for $F^1$, namely,
		\begin{equation}
			\label{eq:F1X12}
			\norm{F^1(\cX_1) - F^1(\cX_2)}_{\wtilde\sY_{T,\ell}^1} 
			\leq \big(C(R,T)
			+ C(R,\norm{h_0}_{H^4})\big) \norm{\cX_1 - \cX_2}_\ell,
		\end{equation}
		where $ C(R,T)\to 0 $ as $ T \to 0 $, and $ C(R,\norm{h_0}_{H^4}) \to 0 $ as $ \norm{h_0}_{H^4} \to 0 $.
		
		\medskip
		
		\noindent
		\textbf{Estimate for $ \normm{F^2(\cX_1) - F^2(\cX_2)}_{\wtilde\sY_{T,\ell}^2} $.}
		Let us recall $ \wtilde\sY_{T,\ell}^2 \coloneqq L^2(0,T; L^2(\Sigma)) \cap H^1(0,T; H^{-2}(\Sigma)) $ and
		\begin{align*}
			F^2(\cX_1) - F^2(\cX_2) & = 
			- (\bM(h_1) - \bM(h_2)) : \nabla_\Sigma \bV_1
			+ (\bM(h_2)-\bP_\Sigma) : (\nabla_\Sigma \bV_1 - \nabla_\Sigma \bV_2) \\
			& \quad - (W_1 - W_2) (\cK_1 - \cK_0\gamma(h_0)) 
			- W_2 (\cK_1 - \cK_2).
		\end{align*}
		First, by Lemma \ref{lem:Composition}, $h_2\in \wtilde \sX_{T}^5$, one gets
		\begin{align*}
			& \norm{(\bM(h_2)-\bP_\Sigma) : (\nabla_\Sigma \bV_1 - \nabla_\Sigma \bV_2)}_{L^2(0,T;L^2)} \\
			& \quad \leq \norm{\bM(h_2)-\bP_\Sigma}_{L^\infty(0,T;L^\infty)} \norm{\nabla_\Sigma \bV_1 - \nabla_\Sigma \bV_2}_{L^2(0,T;L^2)} 
			\leq \big(C(R,T)+ C(R,\norm{h_0}_{H^3})\big) \norm{\cX_1 - \cX_2}_\ell,
		\end{align*}
		since $H^3\Sig\hookrightarrow W^{1,\infty}\Sig$.
		
		Moreover, since $ \wtilde{\cX}_{T,\ell}^i\hookrightarrow L^\infty(0,T;L^2(\Sigma)) $, $i=3,4$, we know
		\begin{align*}
			& \norm{(W_1 - W_2) (\cK_1 - \cK_0 \gamma(h_0)) 
				+ W_2 (\cK_1 - \cK_2)}_{L^2(0,T;L^2)} \\
			& \quad \leq \norm{W_1 - W_2}_{L^2(0,T;L^2)} \norm{\cK_1 - \cK_0 \gamma(h_0)}_{L^\infty(0,T;L^\infty)}
			+ \norm{W_2}_{L^\infty(0,T;L^\infty)} \norm{\cK_1 - \cK_2}_{L^2(0,T;L^2)} \\&
			\quad \leq \norm{W_1 - W_2}_{L^2(0,T;L^2)} \left(\norm{\cK_1 - \cK_0}_{ L^\infty}+\norm{{\cK_0}{\gamma(h_0)} - \cK_0}_{L^\infty(0,T;L^\infty)}\right)\\
			&\qquad + \norm{W_2}_{L^\infty(0,T;L^\infty)} \norm{\cK_1 - \cK_2}_{L^2(0,T;L^2)} 
			\\
			& \quad \leq \left(C(R) T^\onehalf +C(R,\norm{h_0}_{H^3}\right)\norm{\cX_1 - \cX_2}_\ell,
		\end{align*}
		where we have exploited Lemma \ref{lem:multiplication} and \ref{lem:Composition} to derive
		\begin{align}
			\label{eq:gamma-1}
			\norm{1 - \gamma(h_0)}_{H^k}
			\leq C_k \norm{h_0}_{H^{k+1}} \quad\text{if } k > d/2.
		\end{align}
		Concerning the space $H^1(0,T; H^{-2}(\Sigma))$, we only need to estimate
		$\normm{\pt F^2(\cX_1) - \pt F^2(\cX_2)}_{L^2(0,T;H^{-2})}$ as $\normm{F^2(\cX_1) - F^2(\cX_2)}_{L^2(0,T;H^{-2})}$ can be controlled as above.
		Note that
		\begin{align*}
			&\pt F^2(\cX_1) - \pt F^2(\cX_2)  = 
			- \pt (\bM(h_1) - \bM(h_2)) : \nabla_\Sigma \bV_1
			- (\bM(h_1) - \bM(h_2)) : \pt \nabla_\Sigma \bV_1 \\
			& \qquad 
			+ \pt \bM(h_2) : (\nabla_\Sigma \bV_1 - \nabla_\Sigma \bV_2)
			+ \bM(h_2) : \pt (\nabla_\Sigma \bV_1 - \nabla_\Sigma \bV_2) \\
			& \qquad - \pt (W_1 - W_2) (\cK_1 - \cK_0 \gamma(h_0)) 
			- (W_1 - W_2) \pt \cK_1  
			+ \pt W_2 (\cK_1 - \cK_2)
			+ W_2 \pt (\cK_1 - \cK_2).
		\end{align*}
		Then it follows, by $ \wtilde\sX_{T,\ell}^5 \hookrightarrow W^{1,p}(0,T;L^2(\Sigma)) $ with $p > 2$ and $ \cX_i \in {{\mathcal{M}^T_R}}$, that
		\begin{align*}
			& \norm{\pt (\bM(h_1) - \bM(h_2)) : \nabla_\Sigma \bV_1}_{L^2(0,T;H^{-2})} \\
			& \quad \leq C \norm{\pt (\bM(h_1) - \bM(h_2))}_{L^2(0,T;H^{-1})} \norm{\nabla_\Sigma \bV_1}_{L^\infty(0,T;H^2)}
			\leq C(R) T^{\onehalf - \frac 1 p} \norm{\cX_1 - \cX_2}_\ell.
		\end{align*}
		Using Lemma~\ref{lem:Composition} and chain rule, we find by \eqref{eq:multiplication-negative} that
		\begin{align*}
			& \norm{\pt (\bM(h_1) - \bM(h_2))}_{L^2(0,T;H^{-1})} 
			\\&\quad \leq C(R) \norm{(\pt h_1-\pt h_2,\pt \ns h_1-\pt\ns h_2)}_{L^2(0,T;H^{-1})}
			\leq C(R) T^{\onehalf-\frac 1 p} \norm{\cX_1 - \cX_2}_\ell
		\end{align*}
		since $h_i \in L^\infty(0,T,H^5\Sig)\cap C([0,T];H^4\Sig)$ with $ \norm{h_i}_{\widetilde{\sX}_T^5} \leq R $, $ i=1,2 $.
		
		By \eqref{eq:M1-M2-Linfty}, we derive
		\begin{align*}
			& \norm{(\bM(h_1) - \bM(h_2)) : \pt \nabla_\Sigma \bV_1}_{L^2(0,T;H^{-2})} \\
			& \quad \leq C\norm{(\bM(h_1) - \bM(h_2))}_{L^\infty(0,T;H^{-1})} \norm{\pt \nabla_\Sigma \bV_1}_{L^2(0,T;H^2)}
			\leq C(R) T^\onehalf \norm{\cX_1 - \cX_2}_\ell.
		\end{align*}
		With $h_i \in W^{1,\infty}(0,T;H^3(\Sigma)) \hookrightarrow W^{1,\infty}(0,T;W^{1,\infty}(\Sigma))$ for $ \cX_i \in {{\mathcal{M}^T_R}}$
                , and $\wtilde{\sX}_{T,\ell}^1\hookrightarrow
		L^\infty(0,T;\bL^2(\Sigma)) \cap H^1(0,T;\bH^{-1}(\Sigma))$, one obtains
		\begin{align*}
			& \norm{\pt \bM(h_2) : (\nabla_\Sigma \bV_1 - \nabla_\Sigma \bV_2)
				+ \bM(h_2) : \pt (\nabla_\Sigma \bV_1 - \nabla_\Sigma \bV_2)}_{L^2(0,T;H^{-2})} \\
			& \quad \leq C\norm{\pt \bM(h_2)}_{L^\infty(0,T;H^2)} \norm{\nabla_\Sigma \bV_1 - \nabla_\Sigma \bV_2}_{L^2(0,T;H^{-1})}\\
			& \qquad + C\norm{\bM(h_2)}_{L^\infty(0,T;H^2)} \norm{\pt(\nabla_\Sigma \bV_1 - \nabla_\Sigma \bV_2)}_{L^2(0,T;H^{-2})} \\
			& \quad \leq \big(C(R) T^\onehalf + C(R, \norm{\nabla_\Sigma h_0}_{H^2})\big) \norm{\cX_1 - \cX_2}_\ell,
		\end{align*}
		where $C(R, \norm{h_0}_{H^3}) \to 0$ as $\norm{h_0}_{H^3} \to 0$. Similarly, we infer from \eqref{eq:multiplication-negative} that
		\begin{align*}
			& \norm{\pt (W_1 - W_2) (\cK_1 - \cK_0) 
				- (W_1 - W_2) \pt (\cK_1 - \cK_0)}_{L^2(0,T;H^{-2})} \\  
			& \quad \leq C \norm{\pt (W_1 - W_2)}_{L^2(0,T;H^{-2})} \norm{\cK_1 - \cK_0}_{L^\infty(0,T;H^2)}
			+ C\norm{W_1 - W_2}_{L^2(0,T;L^2)} \norm{\pt \cK_1}_{L^\infty(0,T;H^2)} \\
			& \quad \leq C(R) T^\onehalf \norm{\pt (W_1 - W_2)}_{L^2(0,T;L^2)}
			+ C(R) T^\onehalf \norm{W_1 - W_2}_{L^\infty(0,T;L^2)}
			\leq C(R) T^\onehalf \norm{\cX_1 - \cX_2}_\ell
		\end{align*}
		and, analogously,
		\begin{align*}
			\norm{\pt W_2 (\cK_1 - \cK_2)
				+ W_2 \pt (\cK_1 - \cK_2)}_{L^2(0,T;H^{-2})} 
			\leq C(R) T^\onehalf \norm{\cX_1 - \cX_2}_\ell.
		\end{align*}
		
		Therefore, gathering the estimates together yields
		\begin{equation}
			\label{eq:F2X12}
			\norm{F^2(\cX_1) - F^2(\cX_2)}_{\wtilde\sY_{T,\ell}^2}
			\leq \Big(C(R,T)
			+ C(R,\norm{h_0}_{H^3})\Big) \norm{\cX_1 - \cX_2}_\ell,
		\end{equation}
		where $ C(R,T)\to 0 $ as $ T \to 0 $, and $ C(R,\norm{h_0}_{H^3}) \to 0 $ as $ \norm{h_0}_{H^3} \to 0 $.
		
		\medskip
		
		\noindent
		\textbf{Estimate for $ \normm{F^3(\cX_1) - F^3(\cX_2)}_{\wtilde\sY_{T,\ell}^3} $.} Recall $ \wtilde\sY_{T,\ell}^3 = L^1(0,T; L^2(\Sigma)) \cap L^2(0,T;H^{-2}(\Sigma)) $ for $p > 2$. Now we define 
		\begin{align*}
			F_1^3 \coloneqq - 2 \mu \gamma(h) \bH_{\Gamma,h} : (\nabla_h \bV), \qquad
			F_2^3 \coloneqq F^3 - F_1^3,
		\end{align*}
		where $F_2^3$ contains only polynomials of $\cX$. Then it holds from Lemma \ref{lem:Lipschitz-L2} that
		\begin{align*}
			\norm{F_2^3(\cX_1) - F_2^3(\cX_2)}_{L^1(0,T; L^2)}
			\leq T^{\frac{1}{2}} 
			\norm{F_2^3(\cX_1) - F_2^3(\cX_2)}_{L^2(0,T; L^2)} 
			\leq C(R) T^{\frac{1}{2}} \norm{\cX_1 - \cX_2}_\ell.
		\end{align*}
		
		The critical term is $F_1^2$, for which we estimate
		\begin{align*}
			\norm{\mu (\bH_{\Gamma,h_1} - \bH_{\Gamma,h_2}) :
				(\gamma(h_1) \bM(h_1) \nabla_\Sigma \bV_1)}_{L^1(0,T; L^2)}
			\leq C(R) T^\onehalf \norm{h_1 - h_2}_{\wtilde\sX_{T,\ell}^5},
		\end{align*}
		while in view of $ \cX_i \in {{\mathcal{M}^T_R}}$ and $\wtilde\sX_{T,\ell}^1 \hookrightarrow L^2(0,T;\bH^1(\Sigma))$, it follows, recalling \eqref{eq:M-I-H21} and \eqref{eq:M1-M2-L2},
		\begin{align*}
			& \norm{\bM(h_1) \gamma(h_1) \nabla_\Sigma \bV_1 - \bM(h_2) \gamma(h_2) \nabla_\Sigma \bV_2}_{L^1(0,T; L^2)} \\
			& \quad \leq 
			\norm{(\bM(h_1) - \bM(h_2)) \nabla_\Sigma \bV_1}_{L^1(0,T; L^2)}
			+ \norm{\bM(h_2) (\nabla_\Sigma \bV_1 - \nabla_\Sigma \bV_2)}_{L^1(0,T; L^2)} \\
			& \quad \leq \norm{(\bM(h_1) - \bM(h_2))}_{L^2(0,T;L^2)} \norm{\nabla_\Sigma \bV_1}_{L^\infty(0,T;L^\infty)}T^{\frac12}
			\\&\qquad
			+ (\norm{\bM(h_2) - \bM(h_0)}_{L^\infty(0,T;L^\infty)}
			+ \norm{\bM(h_0)}_{L^\infty(0,T;L^\infty)}) \norm{\nabla_\Sigma \bV_1 - \nabla_\Sigma \bV_2}_{L^1(0,T; L^2)} \\
			& \quad \leq C(R) T^\onehalf \norm{h_1 - h_2}_{\wtilde\sX_{T,\ell}^5}
			+ (C(R) T + C(R) T^\onehalf) \norm{\bV_1 - \bV_2}_{\wtilde\sX_{T,\ell}^1}.
		\end{align*}
		The estimate in $ L^2(0,T;H^{-2}(\Sigma)) $ follows directly from the $ L^2(0,T;L^2(\Sigma)) $-estimate.
		Then we conclude that
		\begin{equation}
			\label{eq:F3X12}
			\norm{F^3(\cX_1) - F^3(\cX_2)}_{\wtilde\sY_{T,\ell}^3}
			\leq \big(C(R,T) + C(R,\norm{h_0}_{H^3})\big) \norm{\cX_1 - \cX_2}_\ell,
		\end{equation}
		where $ C(R,T) \to 0 $ as $ T \to 0 $ and $ C(R,\norm{h_0}_{H^3}) \to 0 $ as $ \norm{h_0}_{H^3} \to 0 $.
		
		\medskip
		
		\noindent
		\textbf{Estimate for $ \normm{F^4(\cX_1) - F^4(\cX_2)}_{\wtilde\sY_{T,\ell}^4} $.}
		Note that $ \wtilde\sY_{T,\ell}^4 = L^1(0,T; L^2(\Sigma)) \cap L^p(0,T;H^{-2}(\Sigma)) $ for $p > 2$, and 
		$	F^4 = - \gamma (h) W \bH_{\Gamma,h} : \bH_{\Gamma,h}^\top$.
		A direct computation yields
		\begin{align*}
			F^4(\cX_1) - F^4(\cX_2) 
			& = (\gamma (h_1) - \gamma (h_2)) W_1 (\bH_{\Gamma,h_1}) : \bH_{\Gamma,h_1}^\top
			+ \gamma (h_2) (W_1 - W_2) (\bH_{\Gamma,h_1}) : \bH_{\Gamma,h_1}^\top \\
			& \quad + \gamma (h_2) W_2 \big((\bH_{\Gamma,h_1}) : \bH_{\Gamma,h_1}^\top
			- (\bH_{\Gamma,h_2}) : \bH_{\Gamma,h_2}^\top\big).
		\end{align*}
		With the analogous procedure as above and Lemma \ref{lem:Lipschitz-L2} we find
		\begin{equation}
			\label{eq:F4X12}
			\norm{F^4(\cX_1) - F^4(\cX_2)}_{\wtilde\sY_{T,\ell}^4} 
			\leq C(R) T^{\frac{1}{p}} \big(
			\norm{W_1 - W_2}_{\wtilde\sX_{T,\ell}^3}
			+ \norm{h_1 - h_2}_{\wtilde\sX_{T,\ell}^5}
			\big) 
			\leq C(R,T) \norm{\cX_1 - \cX_2}_\ell,
		\end{equation}
		where $ C(R,T) \to 0 $ as $ T \to 0 $.
		
		\medskip
		
		\noindent
		\textbf{Estimate for $ \normm{F^5(\cX_1) - F^5(\cX_2)}_{\wtilde\sY_{T,\ell}^5} $.} It is noted that
		$ \wtilde\sY_{T,\ell}^5 = L^\infty(0,T; L^2(\Sigma))\cap W^{1,p}(0,T;H^{-2}(\Sigma)) $,
		and
		\begin{align*}
			&F^5(\cX_1) - F^5(\cX_2)
			= (\bc(h_1,\nabla_\Sigma h_1) - \bc(h_2,\nabla_\Sigma h_2)): \nabla_\Sigma^2 h_1 \\
			& \quad + (\bc(h_2,\nabla_\Sigma h_2) - \bc(h_0,\nabla_\Sigma h_0)) : (\nabla_\Sigma^2 h_1 - \nabla_\Sigma^2 h_2)
			+ g(h_1, \nabla_\Sigma h_1) - g(h_2, \nabla_\Sigma h_2)\\
			& \quad - (D_{h,\nabla_\Sigma h}g(h_0,\nabla_\Sigma h_0)\cdot (h_1 -h_2,\nabla_\Sigma h_1-\nabla_\Sigma h_2)  -\lambda\int_0^t\tfrac{W_1}{\beta(h_1)}-\tfrac{W_2}{\beta(h_2)}\d s.
		\end{align*}
		Then direct estimates yield
		\begin{align*}
			& \norm{(\bc(h_1,\nabla_\Sigma h_1) - \bc(h_2,\nabla_\Sigma h_2)): \nabla_\Sigma^2 h_1}_{L^\infty(0,T;L^2)} \\
			& \quad\leq \norm{\bc(h_1,\nabla_\Sigma h_1) - \bc(h_2,\nabla_\Sigma h_2)}_{L^\infty(0,T;L^2)}
			\norm{\nabla_\Sigma^2 h_1}_{L^\infty(0,T;L^\infty)}
			\leq C(R,T) \norm{h_1 - h_2}_{\wtilde\sX_{T,\ell}^5},
		\end{align*}
		and
		\begin{align*}
			& \norm{(\bc(h_2,\nabla_\Sigma h_2) - \bc(h_0,\nabla_\Sigma h_0)) : (\nabla_\Sigma^2 h_1 - \nabla_\Sigma^2 h_2)}_{L^\infty(0,T;L^2)} \\
			& \quad \leq \norm{\bc(h_2,\nabla_\Sigma h_2) - \bc(h_0,\nabla_\Sigma h_0)}_{L^\infty(0,T;L^\infty)}
			\norm{\nabla_\Sigma^2 h_1 - \nabla_\Sigma^2 h_2}_{L^\infty(0,T;L^2)} \\
			& \quad \leq C(R) \norm{h_2 - h_0}_{L^\infty(0,T;H^3)} \norm{\nabla_\Sigma^2 h_1 - \nabla_\Sigma^2 h_2}_{L^\infty(0,T;L^2)}
			\leq C(R) T^\onehalf \norm{h_1 - h_2}_{\wtilde\sX_{T,\ell}^5},
		\end{align*}
		where we exploited Lemma \ref{lem:Composition} and
		\begin{equation}
			\label{eq:h-interpolation-H4}
			\norm{h_i(t) - h_0}_{H^3}
			\leq \int_0^t \norm{\pt h_i(\tau)}_{H^3}\sd \tau \leq t \norm{\pt h_i}_{L^\infty(0,T;H^3)} \leq RT\quad \text{for all }t\in [0,T].
		\end{equation} 
		Observe now that 
		\begin{align*}
			& g(h_1,\nabla_\Sigma h_1)-g(h_2,\nabla_\Sigma h_2)
			= \int_0^1 D_{h,\nabla_\Sigma h}g(\vartheta_s,\zeta_s)\cdot (h_1-h_2,\nabla_\Sigma h_1-\nabla_\Sigma h_2)\sd s,
		\end{align*}
		with $\vartheta_s= s h_1+(1-s)h_2$ and $\zeta_s=s\nabla_\Sigma h_1+(1-s)\nabla_\Sigma h_2$ for all $s\in[0,1]$. 
		Then it holds
		\begin{align*}
			& g(h_1, \nabla_\Sigma h_1) - g(h_2, \nabla_\Sigma h_2)
			- D_{h,\nabla_\Sigma h}g(h_0,\nabla_\Sigma h_0)\cdot (h_1-h_2,\nabla_\Sigma h_1-\nabla_\Sigma h_2)\\
			& \quad = \int_0^1\big(D_{h,\nabla_\Sigma h}g(\vartheta_s,\zeta_S) 
			- D_{h,\nabla_\Sigma h}g(h_0,\nabla_\Sigma h_0)\big)\sd s
			\cdot (h_1-h_2,\nabla_\Sigma h_1-\nabla_\Sigma h_2)\\
			& \quad = \onehalf\int_0^1 D^{2}_{h,\nabla_\Sigma h}g(\vartheta'_s,\zeta'_s)\cdot(\xi_s,\nabla\xi_s)\sd s\cdot (h_1-h_2,\nabla_\Sigma h_1-\nabla_\Sigma h_2),
		\end{align*}
		with $\vartheta'_s= s \vartheta+(1-s)h_0$, $\zeta'_s=s\nabla_\Sigma \vartheta+(1-s)\nabla_\Sigma h_0$, and $ \xi_s = s(h_1-h_0)+(1-s)(h_2-h_0) $, $s\in[0,1]$. Then it follows 
		\begin{align*}
			& \norm{g(h_1, \nabla_\Sigma h_1) - g(h_2, \nabla_\Sigma h_2)
				- D_{h,\nabla_\Sigma h}g(h_0,\nabla_\Sigma h_0)\cdot (h_1-h_2,\nabla_\Sigma h_1-\nabla_\Sigma h_2)}_{L^\infty(0,T;L^2)} \\
			& \quad \leq C(R) 
			\norm{(h_1-h_2,\nabla_\Sigma h_1-\nabla_\Sigma h_2)}_{L^\infty(0,T;L^2)} \leq  C(R) T^{1/2-1/2p} \norm{h_1 - h_2}_{L^\infty(0,T;H^1)},
		\end{align*}
		where we used the embedding
		\begin{align*}
			h_i \in L^\infty(0,T;H^2) \cap W^{1,p}(0,T;L^2)
			\hookrightarrow C^{\gamma}([0,T];H^{2\theta}), \quad i = 1,2, \quad \gamma = (1-\theta)(1-\tfrac 1 p),
		\end{align*}
		with $ \theta = \onehalf $.
		Finally, we have 
		\begin{align*}
			\norm{\lambda\int_0^t\big(\tfrac{W_1}{\beta(h_1)}-\tfrac{W_2}{\beta(h_2)}\big)\d s}_{L^\infty(0,T;L^2)}&\leq  C(R)T\left(\norm{W_1-W_2}_{L^\infty(0,T;L^2)}+\norm{h_1-h_2}_{L^\infty(0,T;H^1)}\right)\\&\leq C(R)T\left(\norm{W_1 - W_2}_{\wtilde\sX_{T,\ell}^4}+\norm{h_1 - h_2}_{\wtilde\sX_{T,\ell}^5}\right).
		\end{align*}
		Now we turn to the estimates in $ W^{1,p}(0,T; H^{-2}(\Sigma)) $ for some $p > 2$. Since the $L^p(0,T;H^{-2}\Sig)$ norm can be bounded by the $L^p(0,T;L^2\Sig)$-norm, we only take care of the $L^p(0,T;H^{-2}\Sig)$-norm of the time derivatives. Namely, again by means of \eqref{eq:h-interpolation-H4},
		\begin{align*}
			& \norm{\pt (\bc(h_1,\nabla_\Sigma h_1) - \bc(h_2,\nabla_\Sigma h_2)): \nabla_\Sigma^2 h_1}_{L^p(0,T;H^{-2})}\\
			& \qquad + \norm{(\bc(h_1,\nabla_\Sigma h_1) - \bc(h_2,\nabla_\Sigma h_2)): \pt \nabla_\Sigma^2 h_1}_{L^p(0,T;H^{-2})} \\
			& \quad \leq \norm{\pt (\bc(h_1,\nabla_\Sigma h_1) - \bc(h_2,\nabla_\Sigma h_2))}_{L^p(0,T;H^{-2})}
			\norm{\nabla_\Sigma^2 h_1}_{L^\infty(0,T;H^2)} \\
			& \qquad + \norm{\bc(h_1,\nabla_\Sigma h_1) - \bc(h_2,\nabla_\Sigma h_2)}_{L^p(0,T;H^{-2})} \norm{\pt \nabla_\Sigma^2 h_1}_{L^\infty(0,T;H^2)} \\
			& \quad \leq C(R) \norm{\pt \nabla_\Sigma h_1 - \pt \nabla_\Sigma h_2}_{L^p(0,T;H^{-1})} \norm{\nabla_\Sigma^2 h_1}_{L^\infty(0,T;H^2)}
			+ C(R) \norm{h_1 - h_2}_{L^p(0,T;L^2)} \\
			& \quad \leq C(R) \norm{h_1 - h_2}_{W^{1,p}(0,T;L^2)} (T + \norm{h_0}_{H^4})
			+ C(R) T^\frac 1 p \norm{h_1 - h_2}_{\wtilde\sX_{T,\ell}^5} \\
			& \quad \leq C(R) \left(T^\frac 1 p + \norm{h_0}_{H^4}\right) \norm{h_1 - h_2}_{\wtilde\sX_{T,\ell}^5}.
		\end{align*}
			Similarly,
			\begin{align*}
				&\norm{\pt \Big((\bc(h_2,\nabla_\Sigma h_2) - \bc(h_0,\nabla_\Sigma h_0)) : \nabla_\Sigma^2 (h_1 - h_2)\Big)}_{L^p(0,T;H^{-2})}  C(R) (T^\frac 1 p + \norm{h_0}_{H^4}) \norm{h_1 - h_2}_{\wtilde\sX_{T,\ell}^5}.
		\end{align*}
		Moreover,
		\begin{align*}
			&\pt g(h_1, \nabla_\Sigma h_1)  - \pt g(h_2, \nabla_\Sigma h_2) \\
			& \quad= D_{h,\nabla_\Sigma h}g(h_1,\nabla_\Sigma h_1) \cdot (\pt h_1, \pt \nabla_\Sigma h_1)
			- D_{h,\nabla_\Sigma h}g(h_2,\nabla_\Sigma h_2) \cdot (\pt h_2, \pt \nabla_\Sigma h_2) \\
			& \quad = (D_{h,\nabla_\Sigma h}g(h_1,\nabla_\Sigma h_1) - D_{h,\nabla_\Sigma h}g(h_2,\nabla_\Sigma h_2)) \cdot (\pt h_1, \pt \nabla_\Sigma h_1) \\
			& \qquad + D_{h,\nabla_\Sigma h}g(h_2,\nabla_\Sigma h_2) \cdot (\pt (h_1 - h_2), \pt \nabla_\Sigma (h_1 - h_2)).
		\end{align*}
		Then one obtains
		\begin{align*}
			& \norm{\pt g(h_1, \nabla_\Sigma h_1) - \pt g(h_2, \nabla_\Sigma h_2)
				- D_{h,\nabla_\Sigma h}g(h_0,\nabla_\Sigma h_0)\cdot (\pt h_1-\pt h_2,\pt \nabla_\Sigma h_1- \pt \nabla_\Sigma h_2)}_{L^p(0,T;H^{-2})} \\
			& \quad\leq \norm{(D_{h,\nabla_\Sigma h}g(h_1,\nabla_\Sigma h_1) - D_{h,\nabla_\Sigma h}g(h_2,\nabla_\Sigma h_2)) \cdot (\pt h_1, \pt \nabla_\Sigma h_1)}_{L^p(0,T;H^{-2})} \\
			& \qquad + \norm{(D_{h,\nabla_\Sigma h}g(h_2,\nabla_\Sigma h_2) - D_{h,\nabla_\Sigma h}g(h_0,\nabla_\Sigma h_0)) \cdot (\pt (h_1 - h_2), \pt \nabla_\Sigma (h_1 - h_2))}_{L^p(0,T;H^{-2})} \\
			& \quad \leq C(R) \norm{h_1 - h_2}_{L^p(0,T;L^2)}
			+ C(R) \norm{h_2 - h_0}_{L^\infty(0,T;H^2)} \norm{\pt h_1 - \pt h_2}_{L^p(0,T;L^2)} \\
			& \quad \leq C(R) (T^\frac 1 p + T) \norm{h_1 - h_2}_{\wtilde\sX_{T,\ell}^5},
		\end{align*}
		where we used the fact that $h_2\in W^{1,\infty}(0,T;H^3\Sig)$ and $h_2(0)=h_0$ to treat the term $h_2-h_0$.
		Finally, we have
		\begin{align*}
				\norm{\lambda\pt\int_0^t\tfrac{W_1}{\beta(h_1)}-\tfrac{W_2}{\beta(h_2)}\d s}_{L^p(0,T;H^{-2})}&\leq  C(R)T^\frac1p\big(\norm{W_1-W_2}_{L^\infty(0,T;L^2)}+\norm{h_1-h_2}_{L^\infty(0,T;H^1)}\big)\\&\leq C(R)T^\frac1p\Big(\norm{W_1 - W_2}_{\wtilde\sX_{T,\ell}^4}+\norm{h_1 - h_2}_{\wtilde\sX_{T,\ell}^5}\Big).
		\end{align*}
		Therefore, we derive\begin{equation}
			\label{eq:F5X12}
			\norm{F^5(\cX_1) - F^5(\cX_2)}_{\wtilde\sY_{T,\ell}^5}
			\leq \big(C(R,T) + C(R,\norm{h_0}_{H^4})\big) \norm{\cX_1 - \cX_2}_\ell,
		\end{equation}
		where $C(R,T)\to 0$ as $T\to 0$, and $C(R,\norm{h_0}_{H^4}) \to 0$ as $\norm{h_0}_{H^3} \to 0$.
		
		\medskip
		
		\noindent
		\textbf{Conclusion.} Now in view of \eqref{eq:F1X12}, \eqref{eq:F2X12}, \eqref{eq:F3X12}, \eqref{eq:F4X12}, \eqref{eq:F5X12}, we complete the proof of the desired Lipschitz estimate
		\begin{equation}
			\label{eq:F1-F2-rho}
			\norm{\cF(\cX_1) - \cF(\cX_2)}_{\sY_{T,\ell}}
			\leq \big(C(R,T) + C(R,\norm{h_0}_{H^4})\big) \norm{\cX_1 - \cX_2}_\ell,
		\end{equation}
		where $C(R,T)\to 0$ as $T\to 0$, and $C(R,\norm{h_0}_{H^4}) \to 0$ as $\norm{h_0}_{H^4} \to 0$.

				\begin{proof}[Proof of Theorem \ref{thm:Contraction}]
			We first observe that 
			\begin{align}
				\label{estim}
				(\sA_{\cX_1}-\sA_{\cX_2})\cX
				= (0,0,L_3,L_4,0,0,0,0)^\top,
			\end{align}
			where 
			\begin{align*}
				L_3 & \coloneqq \gamma({h}_1)(\pt W + 2 {\bV_1} \cdot \bM({h}_1) \nabla_\Sigma W) - \gamma({h}_2)(\pt W + 2 {\bV_2} \cdot \bM({h}_2) \nabla_\Sigma W)
                - (\Delta_{{h}_1} - \Delta_{{h}_2}) \cK, \\
				L_4 & \coloneqq \left(\gamma({h}_1)-\gamma({h}_2)\right) \pt \cK - (\Delta_{{h}_1}-\Delta_{{h}_2}) W.
			\end{align*}
			with $\cX_i:=(\bV_i,\Pi_i,W_i,K_i,h_i)\in {\mathcal{M}^T_R}$, $i=1,2$, $\cX:=(\bV,\Pi,W,K,h)\in \sX_T$.
			We now need to estimate $L_3$, $L_4$ in the corresponding $\sY^3_{T,\ell}$-, $\sY^4_{T,\ell}$-norm, as the estimates for other components are trivial. Concerning $L_3$, we need to control the $L^2(0,T;L^2)$ norm:
			\begin{align}
				\nonumber
				\norm{L_3}_{L^2(0,T;L^2)}
				&\leq \norm{ \left(\gamma(h_1)-\gamma(h_2)\right)(\pt W + 2 {\bV_1} \cdot \bM({h}_1) \nabla_\Sigma W)+ (\Delta_{{h}_1}-\Delta_{h_2}) \cK}_{L^2(0,T;L^2)}
				\\&
				+2\norm{\gamma(h_2)((\bV_1-\bV_2)\cdot\bM(h_1)\ns W+\bV_2\cdot(\bM(h_1)-\bM(h_2))\ns W)}_{L^2(0,T;L^2)}.\label{L3}
			\end{align}
			Then by the multiplication property of Sobolev functions in Lemma \ref{lem:Composition} and the definition of the norm $\norm{\cdot}_\ell$ in \eqref{norminduced},
			\begin{align}
				\norm{\gamma(h_1)-\gamma(h_2)}_{L^\infty(0,T;L^4)}
				\leq C(R)\norm{h_1-h_2}_{L^\infty(0,T;W^{1,4})}
				\leq C(R)T^\alpha\norm{\cX_1-\cX_2}_{\ell},\label{a1}
			\end{align}
			where we have employed the interpolation
			\begin{align*}
				L^\infty(0,T;H^2(\Sigma)) \cap W^{1,p}(0,T;L^2(\Sigma)) 
				\hookrightarrow C^{\alpha}([0,T];W^{1,4}(\Sigma)) \quad \text{ for } \alpha=(\tfrac12-\tfrac d8)(1-\tfrac1p).
			\end{align*}
			By Lemma \ref{lem:Composition},
			\begin{align*}
				\norm{\bM(h_1)-\bM(h_2)}_{L^2(0,T;L^4)}\leq C(R)T^{\onehalf}\norm{h_1-h_2}_{L^\infty(0,T;H^2)}\leq C(R)T^\onehalf\norm{\cX_1-\cX_2}_{\ell}.
			\end{align*}
			
			Recalling now the definition of $\Delta_h$ in \eqref{eq:Delta_h}, we can decompose the operator as 
			\begin{align*}
				\Delta_h f=H_1(h,\ns h, \ns^2h)\ns f+H_2(h,\ns h)\ns^2 f.
			\end{align*}
                        Hence
			\begin{align}
                          \nonumber & \norm{(\Delta_{h_1}-\Delta_{h_2})f}_{L^r(0,T;L^2)} \\\nonumber
                                    &\quad \leq  \norm{(H_1(h_1,\ns h_1, \ns^2h_1)-H_1(h_2,\ns h_2, \ns^2h_2))\nabla_\Sigma f}_{L^r(0,T;L^2)}\\\nonumber
                          &\qquad +\norm{(H_2(h_1,\ns h_1, \ns^2h_1)-H_2(h_2,\ns h_2, \ns^2h_2))\nabla_\Sigma^2 f}_{L^r(0,T;L^2)}\\\nonumber
				&\quad \leq C(R)\big(\norm{h_1-h_2}_{L^{2r}(0,T;H^2)}\norm{f}_{L^{2r}(0,T;W^{1,\infty})} +\norm{h_1-h_2}_{L^{2r}(0,T;W^{1,4})}\norm{f}_{L^{2r}(0,T;W^{2,4})}\big)\\& 
				\quad \leq C(R)T^{\frac1r} \norm{h_1-h_2}_{L^\infty(0,T;H^2)}\norm{f}_{L^\infty(0,T;H^3)}
				\leq C(R)T^{\frac1r}\norm{\cX_1-\cX_2}_{\ell}\norm{f}_{L^\infty(0,T;H^3)} \label{a3}
			\end{align}
			since $h_i\in L^\infty(0,T;H^5(\Sigma))\cap W^{1,\infty}(0,T;H^3(\Sigma))\hookrightarrow C^\onehalf([0,T];H^4(\Sigma))\hookrightarrow C^\onehalf([0,T];C^2(\Sigma))$. Let us now perform all the estimates in \eqref{L3}, recalling \eqref{a1}-\eqref{a3}. We have, recalling that $\bV_i\in L^\infty(0,T;\bH^3(\Sigma))$ and the embeddings $H^1\Sig\hookrightarrow L^4\Sig$ and $H^3\Sig\hookrightarrow W^{1,\infty}\Sig$,
			\begin{align*}
				&\norm{L_3}_{L^2(0,T;L^2)}
				\leq  C(R,T)\norm{\cX_1-\cX_2}_{\ell}\norm{\cX}_{\sX_T},
			\end{align*}
			where $C(R,T)\to 0$ as $T\to 0$.
			Analogously, we have, for the fourth line of \eqref{estim}, say $L_4$, that, for some $p>2$, recalling \eqref{a1} and \eqref{a3} with $r=p$, 
			\begin{align*}
				&\norm{\left(\gamma({h}_1)-\gamma({h}_2)\right) \pt \cK - (\Delta_{{h}_1}-\Delta_{{h}_2}) W}_{L^p(0,T;L^2)}\\&
				\quad\leq  \norm{\gamma({h}_1)-\gamma({h}_2)}_{L^p(0,T;L^4)}\norm{\pt \cK}_{L^\infty(0,T;L^4)}+\norm{(\Delta_{h_1}-\Delta_{h_2})W}_{L^p(0,T;L^2)}\\&
				\quad \leq C(R)T^{\frac1r}\norm{\cX_1-\cX_2}_{\ell}(\norm{\pt \cK}_{L^\infty(0,T;H^1)}+\norm{W}_{L^\infty(0,T;H^3)})
				\leq C(R)T^{\frac1r}\norm{\cX_1-\cX_2}_{\ell}\norm{\cX}_{\sX_T}.
			\end{align*}
			Therefore, since the other rows of \eqref{estim} are trivially zero, we have concluded that 
			\begin{align*}
				\norm{(\sA_{\cX_1}-\sA_{\cX_2})\cX}_{\sY_{T,\ell}}\leq C(R,T)\norm{\cX_1-\cX_2}_{\ell}\norm{\cX}_{\sX_T},
			\end{align*}
			where $C(R,T)\to 0$ as $T\to 0$, entailing 
			\begin{align*}
				\norm{\sA_{\cX_1}-\sA_{\cX_2}}_{\mathcal L(\sX_T,\sY_{T,\ell})}\leq C(R,T)\norm{\cX_1-\cX_2}_{\ell},
			\end{align*}
			which, combined with Theorems \ref{weakex} and \ref{strongex}, implies
			\begin{align}
				\nonumber
				\norm{\sA_{\cX_1}^{-1}-\sA_{\cX_2}^{-1}}_{\mathcal L(\sY_{T},\sX_{T,\ell})}&\nonumber\leq \norm{\sA_{\cX_1}^{-1}}_{\mathcal L(\sY_{T,\ell},\sX_{T,\ell})}\norm{\sA_{\cX_2}-\sA_{\cX_1}}_{\mathcal L(\sX_{T},\sY_{T,\ell})}\norm{\sA_{\cX_2}^{-1}}_{\mathcal L(\sY_{T},\sX_{T})}\\&
				\leq  C(R,T) \norm{\cX_1-\cX_2}_{\ell}.
				\label{second_revised}
			\end{align}
			
			Since $\sY_{T}\hookrightarrow \sY_{T,\ell}$, we already know from \eqref{finale} and the choice of $R$ that, for $T<T_0$, 
			\begin{align}
				\norm{\cF(\cX_i)}_{\sY_{T,\ell}}\leq C(R,T_0),\quad \forall\, \cX_i\in {\mathcal{M}^T_R}.\label{Fest}
			\end{align}
			Furthermore, by Theorem \ref{weakex}, we verify 
			\begin{align*}
				\sA_{\cX_i}^{-1}: \sY_{T,\ell}\to \sX_{T,\ell}
			\end{align*}
			is linear, well-defined and bounded uniformly, for $T<T_0$. Namely, we have
			\begin{align}
				\norm{\sA_{\cX_i}^{-1}}_{\mathcal L(\sY_{T,\ell},\sX_{T,\ell})}\leq C(R',T_0),\quad i=1,2,\label{Amu}
			\end{align}
			where $R'>0$ is fixed (see the proof of Theorem \ref{thm:Boundedness}). We can assume for simplicity $R'<R$, so that the constant can be assumed to depend only on $R,T_0$.
			Also, recall from Theorem \ref{strongex} that
			\begin{align}
				\norm{\sA_{\cX_i}^{-1}}_{\mathcal L(\sY_{T,},\sX_{T})}\leq C(R,T_0),\quad i=1,2.\label{Amu0}
			\end{align}
			Observe now that $\cT(\cX_i)$, for $\cX_i\in {\mathcal{M}^T_R}$, $i=1,2$, are such that 
			\begin{align*}
				\cT(\cX_i)=\sA_{\cX_i}^{-1} \circ \sF(\cX_i),
			\end{align*}
			Since $\sA^{-1}_{\cX_i}$ is a linear operator, for $\cX_1,\cX_2\in {\mathcal{M}^T_R}$, one shall derive, for any $0<T<T_0$,
			\begin{align}
				\nonumber
				&\norm{\cT(\cX_1)-\cT(\cX_2)}_{\sX_{T,\ell}}\leq \norm{\sA_{\cX_1}^{-1}(\sF(\cX_1)-\sF(\cX_2))}_{\sX_{T,\ell}}+\norm{(\sA_{\cX_1}^{-1}-\sA_{\cX_2}^{-1})\sF(\cX_2)}_{\sX_{T,\ell}}\\
				\nonumber&\quad
				\leq \norm{\sA_{\cX_1}^{-1}}_{\mathcal L(\sY_{T,\ell},\sX_{T,\ell})}\norm{\sF(\cX_1)-\sF(\cX_2)}_{\sY_{T,\ell}}
				+\norm{\sA_{\cX_1}^{-1}-\sA_{\cX_2}^{-1}}_{\mathcal L(\sY_{T},\sX_{T,\ell})}\norm{\sF(\cX_2)}_{\sY_{T}}\\
				\label{eq:T1-T2}&\quad
				\leq 
				C(R,T)\norm{\sF(\cX_1)-\sF(\cX_2)}_{\sY_{T,\ell}}+C(R,T)\norm{\sA_{\cX_1}^{-1}-\sA_{\cX_2}^{-1}}_{\mathcal L(\sY_{T},\sX_{T,\ell})},
			\end{align}
			where we exploited \eqref{Fest} and \eqref{Amu}, which combined with \eqref{eq:F1-F2-rho} and \eqref{second_revised} yields directly
			\begin{align}
				\norm{\cT(\cX_1)-\cT(\cX_2)}_\ell
				\leq 
				\big(C(R,T) + C(R,\norm{h_0}_{H^4})\big) \norm{\cX_1-\cX_2}_{\ell},
			\end{align}
			where $C(R,T) \to 0$ as $T \to 0$ and $C(R,\norm{h_0}_{H^4}) \to 0$ as $\norm{h_0}_{H^4} \to 0$. This finishes the proof of Theorem \ref{thm:Contraction}.
		\end{proof}

		\section*{Compliance with Ethical Standards}
		\subsection*{Date availability}
		Data sharing not applicable to this article as no datasets were generated during the current study.
		\subsection*{Conflict of interest}
		The authors declare that there are no conflicts of interest.
		
		\subsection*{Acknowledgments}
		Part of this contribution was completed while YL and AP were visiting HA at the Department of Mathematics of the University of Regensburg, whose hospitality is kindly acknowledged. AP is a member of Gruppo Nazionale per l’Analisi Matematica, la Probabilità e le loro Applicazioni (GNAMPA) of
		Istituto Nazionale per l’Alta Matematica (INdAM). AP also gratefully aknowledges support from the Alexander von Humboldt Foundation.
        
		\subsection*{Funding}
		 AP research was funded in part by the Austrian Science Fund (FWF) \href{https://doi.org/10.55776/ESP552}{10.55776/ESP552}.
		
		YL is partially supported by the NSF of China under Grant No.~12601426, the Natural Science Foundation of Jiangsu Province under Grant No.~BK20240572, and the China Postdoctoral Science Foundation under Grant No.~2025M773078. The support is gratefully acknowledged.



	\end{document}